\documentclass[11pt,letterpaper,reqno]{amsart}

\usepackage{amsfonts, amssymb, mathtools, amsmath, amsthm}
\usepackage{graphicx}
\usepackage[font=small,labelfont=bf]{caption}
\usepackage{epstopdf}
\usepackage{xcolor}
\usepackage{float}
\usepackage{listings}
\usepackage{longtable}
\usepackage{mathrsfs}
\usepackage{enumerate}
\usepackage{enumitem}
\usepackage{bm}
\usepackage[pdfpagelabels,hyperindex]{hyperref}

\DeclareFontFamily{U}{mathx}{}
\DeclareFontShape{U}{mathx}{m}{n}{<-> mathx10}{}
\DeclareSymbolFont{mathx}{U}{mathx}{m}{n}
\DeclareMathAccent{\widehat}{0}{mathx}{"70}
\DeclareMathAccent{\widecheck}{0}{mathx}{"71}

\newtheorem{thm}{Theorem}[section]
\newtheorem{cor}[thm]{Corollary}
\newtheorem{prop}[thm]{Proposition}
\newtheorem{lem}[thm]{Lemma}

\newtheorem{asump}[thm]{Assumption}
\newtheorem*{rem}{Remark}

\theoremstyle{definition}
\newtheorem{defn}[thm]{Definition}

\numberwithin{equation}{section}

\newcommand{\C}{\mathbb{C}}

\newcommand{\N}{\mathbb{N}}
\newcommand{\R}{\mathbb{R}}

\newcommand{\hA}{\widehat{A}}
\newcommand{\hmu}{\widehat{\mu}}
\newcommand{\bF}{\mathbf{F}}
\newcommand{\boldf}{\mathbf{f}}

\newcommand{\bg}{\mathbf{g}}
\newcommand{\cH}{\mathcal{H}}
\newcommand{\bh}{\mathbf{h}}
\renewcommand{\Im}{\operatorname{Im}}
\newcommand{\cK}{\mathcal{K}}
\newcommand{\cL}{\mathcal{L}}

\newcommand{\boldm}{\mathbf{m}}

\newcommand{\bmu}{\boldsymbol{\mu}}
\newcommand{\bhmu}{\widehat{\boldsymbol{\mu}}}
\newcommand{\bM}{\mathbf{M}}

\newcommand{\bpi}{\bm{\pi}}
\newcommand{\bR}{\mathbf{R}}
\newcommand{\cR}{\mathcal{R}}
\renewcommand{\Re}{\operatorname{Re}}

\newcommand{\sgn}{\operatorname{sgn}}
\newcommand{\sech}{\operatorname{sech}}
\newcommand{\cS}{\mathcal{S}}

\newcommand{\bv}{\mathbf{v}}
\newcommand{\bV}{\mathbf{V}}
\newcommand{\bw}{\mathbf{w}}
\newcommand{\bW}{\mathbf{W}}
\newcommand{\by}{\mathbf{y}}
\newcommand{\bY}{\mathbf{Y}}
\newcommand{\bz}{\mathbf{z}}

\newcommand{\p}{\partial}

\newcommand{\pb}[1]{\left( #1 \right)}
\newcommand{\bpb}[1]{\big( #1 \big)}
\newcommand{\vb}[1]{\left| #1 \right|}
\newcommand{\bb}[1]{\left[ #1 \right]}
\newcommand{\vv}[1]{\left\| #1 \right\|}
\newcommand{\jb}[1]{\left\langle #1 \right\rangle}
\newcommand{\ch}[1]{\check{ #1 }}

\hypersetup{hidelinks,
	colorlinks=true,
	allcolors=black,
	pdfstartview=Fit,
	breaklinks=true
}

\newif\ifdispersionsmoothing
\dispersionsmoothingfalse
\newif\ifdispersionweighteddecay
\dispersionweighteddecayfalse

\begin{document}

\author[S. Miao]{Shuang Miao}
\address{School of Mathematics and Statistics, Wuhan University, 430072, Wuhan, P. R. China}
\email{shuang.m@whu.edu.cn}

\author[S. Yang]{Senyu Yang}
\address{School of Mathematical Sciences, Peking University, 100871, Beijing, P. R. China}
\email{syyang25@stu.pku.edu.cn}

\author[Z. Zhang]{Zhifei Zhang}
\address{School of Mathematical Sciences, Peking University, 100871, Beijing, P. R. China}
\email{zfzhang@math.pku.edu.cn}

\title[Linear asymptotic stability of solitary waves]{Asymptotic stability of the ionic Euler--Poisson system around solitary waves: linear theory and dispersive estimates}

\begin{abstract}
We prove linear asymptotic stability of small-amplitude solitary waves for the one-dimensional isothermal ionic Euler–Poisson system. The linearized operator has a zero eigenvalue embedded in the essential spectrum. After separating the contribution of the generalized eigenmodes, we develop a distorted Fourier theory for the remaining evolution, which admits an expansion into Airy and Gaussian profiles of orders $t^{-1/3}$ and $t^{-1/2}$, respectively, with an $O(t^{-2/3})$ remainder in $L^\infty(\R)$. These dispersive estimates involve only polynomially weighted Sobolev norms of the initial data.
\end{abstract}
\maketitle

\tableofcontents

\section{Introduction}

We study the linear asymptotic stability of small-amplitude solitary waves
for the one-dimensional ionic Euler--Poisson system
\begin{equation}\label{eq:1d-EP}
 \begin{cases}
  \p_t n+\p_y(\rho u)=0,\\
  \p_t u+u\p_y u=-\dfrac K\rho\p_y\rho-\p_y\phi,\\
  -\p_y^2\phi=\rho-e^\phi,
 \end{cases}
 \qquad \rho:=1+n,\quad y\in\R,\quad t\ge0.
\end{equation}
Here $\rho$, $u$ and $\phi$ denote the ion density, ion velocity and
electric potential, respectively. The ions are isothermal with pressure
$K\rho$, where $K>0$ is the ratio of the ion temperature to the electron
temperature. The electron density is given by the Boltzmann relation
$e^\phi$.

The ion-sound speed at the constant state $(n,u,\phi)=(0,0,0)$ is
$V:=\sqrt{1+K}$. Set $c:=V+\epsilon$. For $\epsilon>0$ sufficiently
small, \eqref{eq:1d-EP} admits solitary waves of the form
\[
 (n,u,\phi)(t,y)=(n_c,u_c,\phi_c)(y-ct),\qquad
 \lim_{|x|\to\infty}(n_c,u_c,\phi_c)(x)=(0,0,0).
\]
In the moving coordinate $x:=y-ct$, the solitary wave is stationary
and both families of linear ion-acoustic waves propagate to the left.
This paper determines the asymptotic behavior of the linearized solutions near the small-amplitude solitary waves. In details, we prove the dispersive estimates for the linearized solutions, involving only polynomially weighted Sobolev norms of the initial data. 

\subsection{Solitary waves}\label{sec:solitary-waves}

The profile $(n_c,u_c,\phi_c)$ is a stationary solution of
\begin{equation}\label{eq:1d-EP-moving}
 \begin{cases}
  \p_t n-c\p_x n+\p_x(\rho u)=0,\\
  \p_t u-c\p_x u+u\p_x u=-\p_x(K\log\rho+\phi),\\
  -\p_x^2\phi=\rho-e^\phi.
 \end{cases}
\end{equation}
The velocity and electric potential are determined by $n_c$ through
\[
 u_c=\frac{cn_c}{1+n_c},\qquad \phi_c=H_c(n_c),\qquad
 H_c(n):=\frac{c^2}{2}\big[1-(1+n)^{-2}\big]-K\log(1+n).
\]
Hence $n_c$ and $\psi_c:=\p_x\phi_c$ satisfy
\begin{equation}\label{eq:stat-system}
 \begin{cases}
  H_c'(n_c)\p_x n_c=\psi_c,\\
  \p_x\psi_c=e^{H_c(n_c)}-1-n_c.
 \end{cases}
\end{equation}
For cold ions $(K=0)$, Sagdeev~\cite{Sagdeev1966} used a first
integral for the electric potential to study ion-acoustic solitary
waves. For $K>0$, Cordier, Degond, Markowich and Schmeiser~\cite{CDMS1996}
analyzed the traveling waves of \eqref{eq:1d-EP} in the phase plane.
For $c$ close to $V$, Bae and Kwon proved existence and uniqueness
of the solitary wave up to translation.

\begin{prop}[{\cite[Theorem~1.1]{Bae-Kwon2019}}]\label{thm-existence-of-solitary-waves}
For each $K>0$ there exists $\epsilon_K>0$ such that, for
$c=V+\epsilon$ with $0<\epsilon<\epsilon_K$, \eqref{eq:1d-EP-moving}
has a nontrivial smooth stationary solution tending to zero at both
infinities. It is unique up to translation. With the maximum of $n_c$ at
$x=0$, the functions $n_c,u_c,\phi_c$ are even and satisfy
\[
 n_c,u_c,\phi_c>0\quad\text{on }\R,\qquad
 n_c',u_c',\phi_c'<0\quad\text{on }(0,\infty).
\]
Moreover,
\begin{equation}\label{eq:determinant-J}
 J(x):=(c-u_c(x))^2-K>0,\quad x\in\R.
\end{equation}
\end{prop}

We take $n_c,u_c,\phi_c$ to be even throughout and decrease
$\epsilon_K$ when necessary. We write $\N:=\{0,1,2,\ldots\}$.

Washimi and Taniuti~\cite{WashimiTaniuti1966} formally derived the
Korteweg--de Vries (KdV) equation for small-amplitude long waves
in the cold-ion model. Guo and Pu~\cite{GuoPu2014} justified the KdV
limit for the Cauchy problem. For solitary waves, Bae and
Kwon~\cite{Bae-Kwon2019} proved convergence to the KdV solitary wave
after the rescaling
\[
 X:=\sqrt\epsilon\,x,\qquad
 (\ch n_\epsilon,\ch u_\epsilon,\ch\phi_\epsilon)(X):=\epsilon^{-1}(n_c,u_c,\phi_c)(x).
\]

\begin{prop}[{\cite[Theorem~1.2]{Bae-Kwon2019}}]
Let $\Psi_{KdV}(X):=\frac3V\sech^2(\sqrt{V/2}\,X)$.
Under the assumptions of Proposition~\ref{thm-existence-of-solitary-waves},
there exists $C_*>0$ such that for every $j\in\N$,
\begin{equation}\label{eq:KdV-limit}
 \left|\p_X^j\left[(\ch n_\epsilon,\ch u_\epsilon,\ch\phi_\epsilon)
            -(1,V,1)\Psi_{KdV}\right](X)\right|
 \le C_j\epsilon e^{-C_*|X|}.
\end{equation}
In particular,
\begin{equation}\label{eq:localized-solitary-wave}
 |\p_x^j n_c(x)|+|\p_x^j u_c(x)|+|\p_x^j\phi_c(x)|
 \le C_j\epsilon^{1+j/2}e^{-C_*\sqrt\epsilon|x|}.
\end{equation}
The constants $C_*$ and $C_j$ are independent of $\epsilon$.
\end{prop}

The KdV approximation \eqref{eq:KdV-limit} gives the amplitude
$n_c(0)=3\epsilon/V+O(\epsilon^2)$ and a full width at half maximum
of order $\epsilon^{-1/2}$. Ikezi, Taylor and Baker~\cite{IkeziTaylorBaker1970}
observed the formation of ion-acoustic solitary waves and compared
their shapes and speeds with the KdV predictions. Pierre, Bonhomme,
Cussenot and Leclert~\cite{PierreEtAl1983} measured the dependence of
the speed and width on the amplitude.

At finite amplitudes, Sakanaka~\cite{Sakanaka1972} found that solitary
waves in a warm-ion fluid model are narrower and faster than KdV
waves of the same amplitude. In double-plasma experiments, Nakamura
and Sugai~\cite{NakamuraSugai1996} found that the product of the
amplitude and the square of the width decreases with increasing
amplitude. For isothermal ions and Maxwellian electrons, the numerical
profiles in~\cite[Fig.~2]{JaoHau2022} show a decrease in amplitude
as $K$ increases at fixed $c$.

To study stability under changes in wave speed, we need estimates on
$\p_c(n_c,u_c,\phi_c)$. In particular, the sign of
$\p_c\int_\R n_cu_c\,dx$ will be used to normalize the adjoint
eigenfunction at zero. We give the proof in
Appendix~\ref{app:profile-c-derivatives}.

\begin{prop}\label{prop:profile-c-derivatives}
The centered profiles are $C^1$ in $c$. Let
$\Psi_1(X):=\Psi_{KdV}(X)+\frac X2\Psi_{KdV}'(X)$.
With $\p_c$ taken at fixed $x$, there exists $b>0$ such that
for all $j\in\N$,
\begin{equation}\label{eq:profile-c-derivative-limit}
 \left|\p_c(n_c,u_c,\phi_c)(x)-(1,V,1)\Psi_1(\sqrt\epsilon x)\right|
 \le C\epsilon e^{-b\sqrt\epsilon|x|},
\end{equation}
\begin{equation}\label{eq:profile-c-derivative-bound}
 |\p_x^j\p_c(n_c,u_c,\phi_c)(x)|
 \le C_j\epsilon^{j/2}e^{-b\sqrt\epsilon|x|},
\end{equation}
where $b,C,C_j$ are independent of $\epsilon$. In particular,
\begin{equation}\label{eq:profile-momentum-derivative}
 \p_c\int_\R n_cu_c\,dx
 =\frac{3V}{2}\epsilon^{1/2}\int_\R\Psi_{KdV}^2\,dX
   +O(\epsilon^{3/2})>0.
\end{equation}
\end{prop}

\subsection{Main results}

Throughout this paper, $\langle\cdot,\cdot\rangle$ denotes the $L^2$ inner product.
Let $(n,u,\phi)$ now denote the perturbation of $(n_c,u_c,\phi_c)$
in the moving frame. Set $\rho_c:=1+n_c$ and $B_c:=-\p_x^2+e^{\phi_c}$.
The linearized Poisson equation gives $\phi=B_c^{-1}n$.
The density and velocity perturbations $\bv:=(n,u)^T$ solve
\begin{equation}\label{eq:linearized-evolution}
 \p_t\bv=\cL_c\bv,\qquad
 \cL_c\bv:=\p_x(L_c\bv-\bv_\phi),\qquad \bv|_{t=0}=F,
\end{equation}
where
\[
 L_c:=\begin{pmatrix}
 c-u_c&-\rho_c\\
 -K/\rho_c&c-u_c
 \end{pmatrix},\qquad
 \bv_\phi:=\binom{0}{B_c^{-1}n}.
\]
The adjoint is given by
\[
 \cL_c^*\bv=-L_c^T\p_x\bv+\binom{B_c^{-1}\p_xu}{0}.
\]

For $\epsilon>0$ sufficiently small, Bae and
Kwon~\cite[Proposition~1.1]{Bae-Kwon2022} proved that on $L^2(\R)^2$,
\[
 \sigma(\cL_c)=\sigma_{\mathrm{ess}}(\cL_c)=i\R.
\]
Bae, Cuccagna and Maeda~\cite[Proposition~3.4]{BCM2026} proved that
zero is the only $L^2$ eigenvalue. Since it is embedded in the
essential spectrum, there is no Riesz projection at zero on $L^2(\R)^2$.

Let $U_c:=(n_c,u_c)^T$. Differentiating the stationary equations in
\eqref{eq:1d-EP-moving} with respect to $x$ and $c$ gives
\[
 \cL_c U_c'=0,\qquad \cL_c\p_c U_c=-U_c'.
\]
We use the normalized modes
\begin{equation}\label{eq:internal_modes}
 \bY_0:=\epsilon^{-5/4}U_c',\qquad
 \bY_1:=\epsilon^{1/4}\p_cU_c,\qquad
 \cL_c\bY_0=0,\qquad \cL_c\bY_1=-\epsilon^{3/2}\bY_0.
\end{equation}
Let $\bY_1^*$ and $\bY_{0,\pm}^*$ denote the adjoint eigenfunction
and the bounded generalized eigenfunctions defined below
(see \eqref{eq:dual_internal_modes}). We use
\eqref{eq:profile-momentum-derivative} to normalize them.
For $F\in\cS(\R)^2$, define
\begin{equation}\label{eq:root-projections-stone}
 \begin{aligned}
 P_\pm F&:=\bY_0\langle F,\bY_{0,\pm}^*\rangle+\bY_1\langle F,\bY_1^*\rangle,\\
 P_0F&:=-\epsilon^{3/2}\bY_0\langle F,\bY_1^*\rangle .
 \end{aligned}
\end{equation}
As we shall prove later (see \eqref{eq:dual-jordan-biorthogonality}
and \eqref{eq:dft-projection-commutator}), $P_\pm$ are projections onto
$\operatorname{span}\{U_c',\p_cU_c\}$ and
\[
 e^{t\cL_c}P_\pm F=(P_\pm+tP_0)F.
\]
For positive times we use $P_+$. The following theorem describes
the radiation $e^{t\cL_c}(I-P_+)F$ on the whole line.

\begin{thm}[Linear asymptotic stability]\label{thm:main}
Let $K>0$ and $c=V+\epsilon$ with $\epsilon>0$ sufficiently small.
For $F\in\cS(\R)^2$ and $t\ge1$, we have
\[
 e^{t\cL_c}F=(P_++tP_0)F+\mathsf A(t)F+\mathsf G(t)F+\mathsf R(t)F.
\]
The Airy profile $\mathsf A(t)F$ and the Gaussian profile $\mathsf G(t)F$
are defined below (see \eqref{disp:eq:airy-profile} and
\eqref{disp:eq:gaussian-profile}, respectively). With
$\langle x\rangle:=(1+x^2)^{1/2}$, we have
\[
 \begin{aligned}
 &t^{1/3}\|\mathsf A(t)F\|_\infty+t^{1/2}\|\mathsf G(t)F\|_\infty
       +t^{2/3}\|\mathsf R(t)F\|_\infty\\
 &\qquad\lesssim_\epsilon
 \|\langle x\rangle F\|_{H^2}+\|\langle x\rangle^2F\|_2 .
 \end{aligned}
\]
In particular, if $P_+F=0$, then
$\|e^{t\cL_c}F\|_\infty=O_{\epsilon,F}(t^{-1/3})$.
\end{thm}

Theorem~\ref{thm:main} gives an unweighted $L^\infty(\R)$ estimate
for the radiation using only polynomially weighted Sobolev norms
of the initial data. Removing the exponential weight $e^{\beta x}$
($\beta>0$) leaves the zero eigenvalue embedded in the essential
spectrum. To separate the
position and speed modes in this setting, we expand the resolvent
at zero from both sides of the imaginary axis. The residues $P_+$
and $P_-$ differ, so the resolvent jump can retain a simple pole
even on $\ker P_+$. By isolating this pole we obtain a distorted
Fourier representation of the radiation. Stationary phase then gives
the Airy and Gaussian profiles of orders $t^{-1/3}$ and $t^{-1/2}$,
respectively, with an $O(t^{-2/3})$ remainder uniform in $x$.

\subsection{Related results}
\leavevmode\par\nobreak
\noindent\emph{Spatial weights and propagation of radiation.}
For KdV solitary waves, Pego and Weinstein~\cite{Pego-Weinstein1994}
isolated the eigenvalue at zero by an exponential weight and proved
asymptotic stability by modulating the speed and position. For small
ion-acoustic solitary waves, the weight $e^{\beta x}$ with a suitable
$\beta>0$ shifts the essential spectrum into the open left half-plane
and leaves zero as an isolated eigenvalue of algebraic multiplicity
two. Haragus and Scheel~\cite[Theorem~2]{HaragusScheel2002} proved
this for $K=0$ by an Evans function argument. For $K>0$, Bae and
Kwon~\cite[Proposition~1.2 and Theorem~1.3]{Bae-Kwon2022} also proved
exponential decay in the weighted $L^2$ norm on the kernel of the
Riesz projection at zero, using uniform resolvent bounds and the
Gearhart--Pr\"uss theorem.

For the linearized KdV equation, Miller~\cite[Theorem~1.1]{Miller1997}
obtained algebraic decay by estimating the resolvent between weighted
Sobolev spaces and inverting the Laplace transform. In his estimate
with polynomial weights, the weight on the solution decays faster
at $-\infty$ than the weight on the data. In our problem, a weight
on the solution that vanishes at $-\infty$ weakens the estimate
precisely along the rays on which the ion-acoustic waves propagate.

To see this, let $s(\xi):=\sqrt{K+(1+\xi^2)^{-1}}$. The two dispersion
relations for \eqref{eq:1d-EP-moving} linearized at $(0,0,0)$ and
their derivatives are
\begin{equation}\label{eq:dft-acoustic-branches}
 \omega_j(\xi):=\xi(c+js(\xi)),\qquad
 v_j(\xi):=\omega_j'(\xi)=c+j\frac{K+(1+\xi^2)^{-2}}{s(\xi)},\quad j=\pm1.
\end{equation}
Each map $\xi\mapsto i\omega_j(\xi)$ is a bijection onto $i\R$,
with $\omega_j(0)=0$.
The phase $t\omega_j(\xi)+x\xi$ in \eqref{disp:eq:projected-inversion}
is stationary when
\[
 \frac xt=-v_j(\xi),\qquad v_j(\xi)\ge c-s(\xi)\ge\epsilon.
\]
Along these rays the weight $e^{\beta x}$ is at most
$e^{-\beta\epsilon t}$, whereas the expansion in Theorem~\ref{thm:main}
remains uniform.
By \eqref{disp:eq:curvature}, the second-order stationary points occur on the rays
\begin{equation}\label{eq:coalescing-rays}
 x=-tv_j(\xi_0),\qquad \xi_0\in\{0,\pm\xi_*\},\quad
 \xi_*:=\sqrt{1+\sqrt{4+3/K}}.
\end{equation}
The Airy profiles describe the solution near these rays.
The Gaussian profiles arise at first-order stationary points.

The rate $t^{-1/3}$ is sharp on the ray $y=Vt$, where $x=-\epsilon t$
and $\xi=0$ is a second-order stationary point of $t\omega_-(\xi)+x\xi$.
Let $\tilde{F}:=\mathcal F_c F$ be the distorted Fourier transform defined in
\eqref{eq:dft-transform}. For $P_+F=0$, \eqref{eq:dft-dual-zero-value} and
\eqref{disp:eq:airy-profile}--\eqref{disp:eq:gaussian-profile} give
\[
 (e^{t\cL_c}F)(-\epsilon t)
 =\left(\frac{2V}{3t}\right)^{1/3}\operatorname{Ai}(0)
   \binom{1}{V}\tilde{F}_-(0)+O_{\epsilon,F}(t^{-2/3}).
\]
Here $\tilde{F}_-(0)=\frac12\int_\R(F_1+V^{-1}F_2)\,dx$ can be nonzero on
$\ker P_+$ by Proposition~\ref{prop:dft-mapping}.

For the three-dimensional
system linearized at the constant equilibrium with $K=1$, Guo and
Pausader~\cite[Section~2]{GuoPausader2011} obtained $t^{-4/3}$ decay
near the frequency sphere of radius $\xi_*=\sqrt{1+\sqrt7}$.
The radial integral gives $t^{-1/3}$ and angular integration gives
another factor $t^{-1}$. They used these estimates and a normal form
transformation to prove global existence for small irrotational
perturbations. For small line solitary waves, Rousset and
Sun~\cite{RoussetSun2025} proved transverse asymptotic stability
under small localized irrotational perturbations, using an exponential
weight in the direction of propagation and decay estimates for the
transverse modulation of the wave.

\medskip
\noindent\emph{The embedded eigenvalue at zero.}
The term $tP_0F$ in Theorem~\ref{thm:main} comes from the generalized
eigenfunction $\p_cU_c\in L^2$ in \eqref{eq:internal_modes}.
For comparison, the three-dimensional critical wave equation
linearized about the ground state has a zero resonance. Krieger and
Schlag~\cite{KriegerSchlag2007wave} subtracted its time-independent
rank-one contribution to the sine propagator and proved $t^{-1}$
decay for the remainder on the continuous spectral subspace.
For equivariant perturbations of the degree-one Gross--Pitaevskii
vortex, L\"uhrmann, Schlag and Shahshahani~\cite{LuhrmannSchlagShahshahani2026}
proved a linear lower bound on the $L^2$ operator norm and a matching
upper bound at low frequencies, where zero is an embedded resonance.

To extract the coefficients of $U_c'$ and $\p_cU_c-tU_c'$ we use
the adjoint modes in \eqref{eq:root-projections-stone}.
The functions $\bY_{0,+}^*$ and $\bY_{0,-}^*$ tend to zero at
$-\infty$ and $+\infty$, respectively. Thus the two projections
impose different orthogonality conditions. Both are bounded on the
polynomially weighted spaces $L^2_\sigma$ of Section~\ref{sec:dft}
for $\sigma>1/2$. On smooth compactly supported data, $P_+$ agrees
with the projection in~\cite[(8.1)]{BCM2026}.

Bae, Cuccagna and Maeda~\cite[Theorem~1.1]{BCM2026} proved local
$L^2$ convergence to a solitary wave in a moving frame, assuming
that the solution of \eqref{eq:1d-EP} stays close in $H^1$ to the
translates of a small solitary wave for all $t\ge0$. As in the work
of Cuccagna and Maeda~\cite{CuccagnaMaeda2025gKdV} on generalized
KdV equations, they combined virial inequalities with Kato smoothing.
For the latter they used Jost solutions to bound the resolvent
after projection off the generalized eigenspace at zero
\cite[Propositions~8.2 and~8.3]{BCM2026}.

As in \eqref{eq:internal_modes}, the position and velocity derivatives
of a moving Ginzburg--Landau kink form a Jordan chain of length two
at zero.
Kopylova and Komech~\cite{KopylovaKomech2011moving} required the
radiation to be symplectically orthogonal to both derivatives.
Since zero lies in a spectral gap, the resolvent restricted to this
symplectic complement is regular at zero.

For the sine-Gordon kink, the oddness assumption of L\"uhrmann and
Schlag~\cite{LuhrmannSchlag2023} excludes the even translation mode.
For general perturbations, Chen and L\"uhrmann~\cite{ChenLuhrmann2024}
used the Riesz projection at zero to isolate the generalized eigenspace
and constructed a distorted Fourier transform from the resolvent jump.
Their two resonances occur at the edges of the continuous spectrum,
away from the isolated eigenvalue at zero.

To obtain pointwise decay on the whole line, we likewise start from
the resolvent jump. In our problem zero lies on the contour of
integration, and the resolvent has different residues on the two
sides of the imaginary axis.
By \eqref{eq:zero-Laurent-resolvent}, for $\sigma>3/2$
and $\sigma'>1/2$, we have in $\mathcal L(L^2_\sigma,L^2_{-\sigma'})$
\[
 (\lambda-\cL_c)^{-1}
 =\frac{P_0}{\lambda^2}+\frac{P_\pm}{\lambda}+O(1),
 \qquad \lambda\to0,\quad \pm\Re\lambda>0.
\]
The condition $P_+F=0$ removes both singular terms from the expansion
in the right half-plane. In the jump at $\lambda=i\eta$, the double
poles cancel, but the simple pole $(P_+-P_-)F/(i\eta)$ can persist
even for such $F$ by \eqref{eq:Stone-jump-sign}--\eqref{eq:dft-jump-moment}.
In the inversion formula \eqref{eq:dft-semigroup-representation}
we subtract this pole near $\eta=0$ and evaluate its contribution
separately. The remaining spectral integral converges absolutely
in $L^2_{-\sigma'}$ for $F\in\cS(\R)^2$.

For the Rayleigh equation, Stepin~\cite{Stepin1996} derived an
eigenfunction expansion by contour integration of the resolvent.
For the shear flow $(\tanh y,0)$, Ren and
Zhang~\cite[Theorem~1.1]{RenZhang2025} isolated the contribution
of the embedded eigenvalue in the first Fourier mode of the stream
function. A principal value integral gives an additional slowly
decaying rank-one term. For \eqref{eq:linearized-evolution}, the
residue $(P_+-P_-)F$ is a multiple of $U_c'$. The corresponding
term in the inversion formula decays rapidly as $t\to+\infty$.

\medskip
\noindent\emph{Distorted Fourier representation.}
After subtracting the pole from the resolvent jump, we obtain two
oscillatory integrals, one for each branch in \eqref{eq:dft-acoustic-branches}.
For $\tilde{F}=\mathcal F_c F$, the diagonalization formula \eqref{eq:dft-diagonalization}
gives
\[
 \mathcal F_c(I-P_+)F=\tilde{F},\qquad
 \big(\mathcal F_ce^{t\cL_c}F\big)_j(\xi)=e^{it\omega_j(\xi)}\tilde{F}_j(\xi).
\]
The correction to the two oscillatory integrals in
\eqref{eq:dft-combined-channel-inversion} is $h_{\tilde{F}}(t)U_c'$. By
\eqref{eq:dft-data-correction}, $h_{\tilde{F}}(t)=O_{N,\epsilon,F}(t^{-N})$
as $t\to+\infty$ for every $N\in\N$.

For nonlinear Schr\"odinger equations, Soffer and
Weinstein~\cite{SofferWeinstein1990} and Buslaev and
Perelman~\cite{BuslaevPerelman1992} combined modulation with decay
estimates for the radiation near bound states and solitary waves,
respectively. See~\cite{KowalczykMartelMunoz2017survey} for a survey
of dispersive and virial methods. In one dimension, Krieger and
Schlag~\cite[Propositions~6.9, 7.1 and~8.1]{Krieger-Schlag2006}
constructed a distorted Fourier basis for matrix Schr\"odinger
operators without embedded eigenvalues or threshold resonances.
On the continuous spectral subspace they proved $L^1$ to $L^\infty$
decay of order $t^{-1/2}$ and obtained $t^{-3/2}$ decay with weights
$\langle x\rangle$ on the data and $\langle x\rangle^{-1}$ on the
solution. Collot and Germain~\cite{CollotGermain2025} used distorted
Fourier analysis and modulation to prove asymptotic stability and
modified scattering for solitary waves with no internal modes or
threshold resonances. In both linearizations zero lies in a spectral gap.

In Theorem~\ref{thm:main} the two weights on $F$ control different
derivatives of its distorted Fourier transform. By
\eqref{eq:dft-forward-mapping}, $\|\langle x\rangle F\|_{H^2}$
controls $\|\langle\xi\rangle^2 \tilde{F}_j\|_{H^1}$, while
$\|\langle x\rangle^2F\|_2$ controls $\|\tilde{F}_j\|_{H^2}$ near the
second-order stationary points. For one-dimensional Klein--Gordon
equations, Krieger, Nakanishi and Schlag~\cite{KriegerNakanishiSchlag2012}
used the absence of threshold resonances to prove weighted
$L^\infty_x L^2_t$ estimates. Germain and
Pusateri~\cite{GermainPusateri2022} estimated derivatives of the
distorted Fourier profile to prove $t^{-1/2}$ pointwise decay for
small solutions of a class of quadratic equations with a potential.

For the Euler equations linearized about a class of Coriolis-driven
columnar vortices, Miao, Ren and Zhang~\cite{MiaoRenZhang2026}
proved $t^{-1}$ decay of the velocity in $L^\infty$ for axisymmetric
perturbations. Their distorted Fourier basis diagonalizes a
self-adjoint radial operator with purely continuous spectrum.
Here $\mathcal F_c$ annihilates both $U_c'$ and $\p_cU_c$. By
Proposition~\ref{prop:dft-mapping}, its restriction to
$\ker P_+\cap\cS(\R)^2$ is a bijection onto $\cS(\R)^2$.

For the two-dimensional water wave equations, we use similar methods
to prove linear asymptotic stability of small solitary gravity waves
and then deduce their long-time dynamical stability from the resulting
linear estimates~\cite{MiaoYangZhangWaterWaves}.

\subsection{Outline of the proof}

In Sections~\ref{sec:linearized-operator} and~\ref{sec:asymptotic-matrices}
we reduce the resolvent equation to the first-order system
of~\cite{Bae-Kwon2022} and estimate its characteristic roots and
eigenvectors. In Section~\ref{sec:jost-low} we extend the Volterra
construction of~\cite[Section~10]{BCM2026} to both sides of the
imaginary axis at bounded frequencies. In Section~\ref{sec:jost-high}
we construct the high-frequency Jost solutions using the phases
\eqref{eq:high-phases}.

In Section~\ref{sec:dft} we compute the two resolvent expansions at
zero and express the jump on $i\R\setminus\{0\}$ as a sum of two
rank-one operators. We subtract the pole, derive the inversion
formula \eqref{eq:dft-combined-channel-inversion} and prove the
weighted Sobolev estimates for $\mathcal F_c$.

In Section~\ref{sec:dispersion} we derive the Gaussian profiles at
first-order stationary points. Near second-order stationary points
we use the change of variables of Chester, Friedman and
Ursell~\cite{ChesterFriedmanUrsell1957} to derive the Airy profiles.
The $O(t^{-2/3})$ remainder estimate is uniform in $x$, even as
$|\xi_s|\to\infty$.

\section{Linearized operator}\label{sec:linearized-operator}

Given a small $\epsilon>0$, we describe the spectrum of $\cL_c$ defined in \eqref{eq:linearized-evolution}, following~\cite{Bae-Kwon2022}. The eigenvalue problem associated with $\cL_c$ is
\begin{equation}\label{eq:eigenvalue-problem-with-cL_c}
    (\lambda-\cL_c) Y = 0,
\end{equation}
and the corresponding inhomogeneous problem is
\begin{equation}\label{eq:inhomogeneous-problem-with-cL_c}
    (\lambda-\cL_c) Y = F,
\end{equation}
for some $F$ in the appropriate function space.

Throughout the paper, we use the following narrow strips along the imaginary axis
\begin{equation*}
    S_\tau^\pm
    :=\{\lambda\in\C:0\leq\pm\Re\lambda<\tau\} \  \text{and} \ S_{\tau} := S_\tau^+ \cup S_\tau^-
\end{equation*}
for some $0<\tau<\epsilon^2$. The width $\tau$ may depend on $\epsilon$ and is decreased when necessary.

\subsection{Reformulation as an ODE system}\label{sec:reformulation}

\subsubsection{First-order system}

As in~\cite{Bae-Kwon2022}, we reformulate the eigenvalue problem~\eqref{eq:eigenvalue-problem-with-cL_c} as a first-order linear ODE system without a nonlocal term. The matrix $L_c$ is invertible because $J(x)>0$ by~\eqref{eq:determinant-J}. It follows from~\eqref{eq:eigenvalue-problem-with-cL_c} that
\begin{equation*}
    \p_x \begin{bmatrix}
        n\\ u
    \end{bmatrix}=L_c^{-1}\pb{(\lambda I_2-\p_xL_c) \begin{bmatrix}
        n\\ u
    \end{bmatrix}+\begin{bmatrix}
        0\\ \p_x \phi
    \end{bmatrix} }.
\end{equation*}
Introducing $\psi:=\partial_x\phi$, we rewrite the linearized Poisson equation as the first-order system
\begin{equation}\label{eq:defn-of-psi}
    \begin{cases}
        \p_x \phi =\psi, \\
        \p_x \psi = e^{\phi_c}\phi-n.
    \end{cases}
\end{equation}
For a given $n$, the pair $(\phi,\psi)$ is uniquely determined by this system together with the $L^2$ condition. Define
\[
    T(n,u)^T:=(n,u,\phi,\psi)^T,
    \qquad E(n,u)^T:=(n,u,0,0)^T.
\]
Then~\eqref{eq:inhomogeneous-problem-with-cL_c} is equivalent to
\begin{equation}\label{eq:inhomogeneous-first-order}
    \left[\frac{d}{dx}-A(x,\lambda)\right]TY
    =-E\bigl(L_c^{-1}F\bigr),
\end{equation}
with the coefficient matrix
\begin{equation*}
    A(x,\lambda):= \begin{bmatrix}
        L_c^{-1} & O\\ O &I_2 
    \end{bmatrix}  \left[\begin{array}{c|c}
     \lambda I_2 - \partial_xL_c & \begin{array}{cc}
						0 & 0 \\ 0 & 1 
					\end{array} \\
		\hline \begin{array}{cc}
        0 & 0 \\ -1 & 0
\end{array} & \begin{array}{cc}
0 & 1 \\ e^{\phi_c} & 0
\end{array} \end{array}\right].
\end{equation*}
Here $O$ denotes a zero matrix. Let $E^*(n,u,\phi,\psi)^T:=(n,u)^T$. Projecting back to the first two components gives the resolvent formula
\begin{equation*}
    (\lambda-\cL_c)^{-1}
    =-E^*\left(\frac{d}{dx}-A(\cdot,\lambda)\right)^{-1}E L_c^{-1}.
\end{equation*}
The matrix $A$ decomposes as
\begin{equation*}
    A(x,\lambda) = A_{0}(x) + \lambda A_{1}(x)
\end{equation*}
where
\begin{equation*}
    A_{0} := \begin{bmatrix}
        \frac{(c-u_c)\partial_xu_c}{J} - \frac{K\partial_x n_c}{J\rho_c} & \frac{(c-u_c)\partial_xn_c}{J} + \frac{\rho_c\partial_xu_c}{J} & 0 & \frac{\rho_c}{J} \\
        \frac{K\partial_x u_c}{J\rho_c} -\frac{K(c-u_c)\partial_xn_c}{J\rho_c^2} & \frac{K\partial_xn_c}{J\rho_c} + \frac{(c-u_c)\partial_xu_c}{J} & 0 & \frac{c-u_c}{J} \\
        0 & 0 & 0 & 1 \\
        -1 & 0 & e^{\phi_c} & 0
    \end{bmatrix},
\end{equation*}
\begin{equation*}
    A_{1} := \bb{\begin{array}{c|c}
L_c^{-1} & O \\
\hline
O & O
\end{array} } = \frac{1}{J} \bb{
\begin{array}{c|c}
\begin{array}{cc}
c-u_c & \rho_c \\ 
\dfrac{K}{\rho_c} & c-u_c
\end{array} & O \\
\hline
O & O
\end{array}}.
\end{equation*}

It is straightforward to check that the extension map $T$, determined by~\eqref{eq:defn-of-psi} for $n\in L^2$, restricts to an isomorphism
\[
    \ker(\lambda-\mathcal L_c)\subset(L^2)^2
    \longrightarrow
    \ker\left(\frac{d}{dx}-A(x,\lambda)\right)\subset(L^2)^4.
\]
Likewise, for $\eta=(\eta_1,\eta_2)^T\in C_b^1(\R;\C^2)$, define the adjoint extension
\begin{equation}\label{eq:adjoint-lift-map}
    T^*\eta
    :=\pb{-\eta^T L_c,\ \widetilde\phi_\eta,\ \widetilde\psi_\eta}^T,
\end{equation}
where
\begin{equation}\label{eq:adjoint-elliptic-lift}
    \widetilde\phi_\eta:=-\p_x\widetilde\psi_\eta+\eta_2,
    \qquad
    (e^{\phi_c}-\p_x^2)\widetilde\psi_\eta=-\p_x\eta_2,
\end{equation}
and $\widetilde\psi_\eta$ is the unique bounded solution. Since  the operator $e^{\phi_c}-\p_x^2$ is elliptic, $T^*\eta$ is bounded.
Direct substitution gives
\begin{equation}\label{eq:adjoint-lift-identities}
    (\p_x+A_0^T)T^*\eta=E\cL_c^*\eta,
    \qquad A_1^TT^*\eta=-E\eta.
\end{equation}
On the $L^2$ eigenspaces, this map is an isomorphism
\[
    \ker(\lambda-\mathcal L_c^*)\subset(L^2)^2
    \longrightarrow
    \ker\left(\frac{d}{dx}+A(x,\lambda)^T\right)\subset(L^2)^4.
\]


\subsubsection{Constant-coefficient asymptotic matrix}\label{sec:asymptotic-matrix}

As $|x|\to\infty$, the matrix $A(x,\lambda)$ converges exponentially fast to the constant matrix
\begin{equation*}
    A^\infty(\lambda) := \begin{bmatrix}
    \dfrac{c\lambda}{c^2-K} & \dfrac{\lambda}{c^2-K} & 0 & \dfrac{1}{c^2-K} \\  
    \dfrac{K \lambda}{c^2-K} & \dfrac{c\lambda}{c^2-K} & 0 & \dfrac{c}{c^2-K} \\
    0 & 0 & 0 & 1 \\
    -1 & 0 & 1 & 0
    \end{bmatrix}.
\end{equation*}
Write $A^\infty(\lambda)=A_0^\infty+\lambda A_1^\infty$ and set
\[
 Q(x,\lambda):=A(x,\lambda)-A^\infty(\lambda)
 =Q_0^\infty(x)-\lambda Q_1^\infty(x).
\]
The matrices $Q_0^\infty(x):=A_0(x)-A_0^\infty$ and
$Q_1^\infty(x):=A_1^\infty-A_1(x)$ are given, respectively, by
\begin{equation*}
    \begin{bmatrix}
        \dfrac{(c-u_c)\partial_xu_c}{J} - \dfrac{K\partial_x n_c}{J\rho_c} & \dfrac{(c-u_c)\partial_xn_c}{J} + \dfrac{\rho_c\partial_xu_c}{J} & 0 & \dfrac{\rho_c}{J}-\dfrac{1}{c^2-K} \\[4pt]
        \dfrac{K\partial_x u_c}{J\rho_c} -\dfrac{K(c-u_c)\partial_xn_c}{J\rho_c^2} & \dfrac{K\partial_xn_c}{J\rho_c} + \dfrac{(c-u_c)\partial_xu_c}{J} & 0 & \dfrac{c-u_c}{J}-\dfrac{c}{c^2-K} \\[4pt]
        0 & 0 & 0 & 0 \\[2pt]
        0 & 0 & e^{\phi_c}-1 & 0
   \end{bmatrix}
\end{equation*}
and
\begin{equation*}
    \begin{bmatrix}
        \dfrac{c}{c^2-K} - \dfrac{c-u_c}{J} & \dfrac{1}{c^2-K} - \dfrac{\rho_c}{J} & 0 & 0 \\[4pt]
        \dfrac{K}{c^2-K} - \dfrac{K}{J\rho_c} & \dfrac{c}{c^2-K} - \dfrac{c-u_c}{J} & 0 & 0 \\[2pt]
        0 & 0 & 0 & 0 \\[2pt]
        0 & 0 & 0 & 0
   \end{bmatrix}.
\end{equation*}
These matrices satisfy
\begin{equation}\label{eq:Q-bounds}
    |\p_x^n Q_{0}^\infty(x)|+|\p_x^n Q_{1}^\infty(x)|\lesssim_n \epsilon^{1+\frac{n}{2}} e^{-C_* \epsilon^{\frac{1}{2}} |x|}
\end{equation}
for every integer $n\geq0$ and every $x\in\R$.

The characteristic polynomial of $A^\infty$ is
\begin{equation}\label{eq:char-poly-of-A-infty}
    d_\lambda(\mu):= \det(\mu I_4-A^\infty) = \frac{1}{c^2-K} \pb{(\mu^2-1)\bpb{\lambda^2-2c\lambda\mu+ (c^2-K)\mu^2}+\mu^2}.
\end{equation}
Since $d_{\lambda}(\pm1)\neq0$ for every $\lambda$ and $c^2-K>0$, $d_\lambda(\mu)=0$ if and only if $\mu$ satisfies one of the equations
\begin{equation}\label{eq:constant-dispersion}
    d^\pm(\mu)=\lambda, \qquad d^\pm(\mu):=\mu\pb{c\pm\sqrt{\frac{1}{1-\mu^2}+K}}.
\end{equation}
The square-root branches can be chosen consistently to make $d^{\pm}(\mu)$ analytic around the imaginary axis. For each $\epsilon>0$ and $\lambda\in\C$, the polynomial $d_\lambda(\mu)$ has four zeros $\mu_j$, $1\leq j\leq4$, counted with multiplicity. They satisfy
\begin{equation}\label{eq:Vieta-mu}
    \sum_{j=1}^4 \mu_j = \frac{2c\lambda}{c^2-K},\qquad \prod_{j=1}^4 \mu_j = -\frac{\lambda^2}{c^2-K}.
\end{equation}
For $\lambda\in(S_\tau^+\cup S_\tau^-)\setminus\{0\}$, as we will see in Section \ref{sec:asymptotic-matrices}, all four roots are nonzero and simple.

For such nonzero $\lambda$ in the strips, we choose right and left eigenvectors $\bv_j$ and $\bpi_j$
of $A^\infty$ corresponding to $\mu_j$. Writing both as columns, we set
\begin{equation}\label{eq:eigenvector-formula-Ainfty}
    \bv_j:=\pb{1, \frac{c\mu_j-\lambda}{\mu_j}, \frac{1}{1-\mu_j^2}, \frac{\mu_j}{1-\mu_j^2}}^T
\end{equation}
and
\begin{equation}\label{eq:left-eigenvector-Ainfty}
    \bpi_j := \pb{\bpb{\,\frac{c\lambda }{\mu_j} -c^2+K }(1-\mu_j^2), -\frac{1-\mu_j^2}{\mu_j}\lambda, 1, \mu_j}^T.
\end{equation}
Their bilinear pairing is
\begin{equation*}
    \bpi_j^T\bv_j = \frac{\lambda^2(1-\mu_j^2)}{\mu_j^2}-(c^2-K)(1-\mu_j^2)+\frac{1+\mu_j^2}{1-\mu_j^2}.
\end{equation*}

On these punctured strips, define the normalized dual vectors
\[
    \bw_j:=\frac{\bpi_j}{\bpi_j^T\bv_j},\qquad j=1,\ldots,4,
\]
and the matrices
\begin{equation*}
\begin{aligned}
    &\bV(\lambda) := (\bv_1, \bv_2, \bv_3, \bv_4)(\lambda),\\
    & \bW(\lambda) :=(\bw_1,\bw_2,\bw_3,\bw_4)(\lambda),\\
    & \bmu(\lambda) := \operatorname{diag} \{\mu_1, \mu_2, \mu_3,\mu_4\}.
\end{aligned}
\end{equation*}
Then
\begin{equation}\label{eq:diag-A-infty}
    \bW^T \bV = I_4, \qquad \bW^T A^\infty \bV= \bmu.
\end{equation}

\subsubsection{Variable-coefficient asymptotic matrix}

The perturbation $Q(x,\lambda)$ contains a term that grows linearly
in $\lambda$. For the high-frequency analysis, we retain the full
coefficient of $\lambda$ and define the varying asymptotic matrix
\begin{equation}\label{eq:tAinf-form}
    \hA^\infty(x,\lambda):=
    \begin{bmatrix}
    \dfrac{\lambda(c-u_c)}{J}&\dfrac{\lambda\rho_c}{J}&0&\dfrac1J\\[4pt]
    \dfrac{\lambda K}{\rho_c J}&\dfrac{\lambda(c-u_c)}{J}&0&
        \dfrac{c-u_c}{\rho_c J}\\[4pt]
    0&0&0&1\\
    -1&0&1&0
    \end{bmatrix}.
\end{equation}
Thus, with $\hA_0^\infty(x):=\hA^\infty(x,0)$,
\begin{equation*}
    A=\hA^\infty+Q_0,\qquad
    \hA^\infty=\hA_0^\infty+\lambda A_1,\qquad
    Q_0:=A_0-\hA_0^\infty.
\end{equation*}
In particular, $Q_0$ is independent of $\lambda$. If
$G:=-L_c^{-1}\partial_xL_c$, then
\begin{equation}\label{eq:tAinf-remainder}
    Q_0(x)=
    \begin{bmatrix}
        G_{11}&G_{12}&0&\dfrac{n_c}{J}\\[4pt]
        G_{21}&G_{22}&0&\dfrac{(c-u_c)n_c}{\rho_c J}\\[4pt]
        0&0&0&0\\
        0&0&e^{\phi_c}-1&0
    \end{bmatrix}.
\end{equation}
The entries of $G$ contain one derivative of the profile, whereas
the remaining nonzero entries of $Q_0$ depend only on
$n_c$ and $e^{\phi_c}-1$. Since $J$ and $\rho_c$ are bounded
away from zero, differentiation of these expressions gives
\begin{equation}\label{eq:tAinf-remainder-bound}
    |\partial_x^nG|
    \lesssim_n\epsilon^{3/2+n/2}e^{-C_*\epsilon^{1/2}|x|},
    \qquad |\partial_x^nQ_0(x)|
    \lesssim_n\epsilon^{1+n/2}e^{-C_*\epsilon^{1/2}|x|},
    \qquad n\ge0.
\end{equation}
Moreover, $\hA^\infty(x,\lambda)\to A^\infty(\lambda)$ as
$|x|\to\infty$.

The two matrices satisfy
\begin{equation}\label{eq:tAinf-similarity}
    S(x):=\operatorname{diag}(1,\rho_c^{-1},1,1),\qquad
    \hA^\infty(x,\lambda)
    =S(x)\left.A^\infty(\lambda)\right|_{c\mapsto c-u_c(x)}S(x)^{-1}.
\end{equation}
For sufficiently small $\epsilon$, the values $c-u_c(x)$ lie in
a fixed compact subset of $(\sqrt K,\infty)$, uniformly in $x$.

By~\eqref{eq:tAinf-similarity}, the characteristic polynomial is
\begin{equation}\label{eq:char-poly-tAinf}
    \widehat d_{x,\lambda}(\hmu)
    :=\det(\hmu I_4-\hA^\infty)
    =\frac1J\left\{(\hmu^2-1)
       \bpb{\lambda^2-2(c-u_c)\lambda\hmu+J\hmu^2}
       +\hmu^2\right\}.
\end{equation}
Since $\widehat d_{x,\lambda}(\pm1)=1/J\ne0$, every
characteristic root satisfies one of the dispersion relations
\begin{equation}\label{eq:tAinf-dispersion}
    \widehat d_x^\pm(\hmu)
    :=\hmu\pb{(c-u_c)\pm\sqrt{K+\frac1{1-\hmu^2}}}
    =\lambda,
\end{equation}
with the square-root branches chosen consistently on the domain in
question. The four roots $\hmu_j(x,\lambda)$, counted with
multiplicity, satisfy
\begin{equation*}
    \sum_{j=1}^4\hmu_j=\frac{2(c-u_c)\lambda}{J},\qquad
    \prod_{j=1}^4\hmu_j=-\frac{\lambda^2}{J}.
\end{equation*}

For high frequencies, label the roots as in
Lemma~\ref{lem:tAinf-roots-high}. As $|\lambda|\to\infty$, $\hmu_1$ and $\hmu_4$ tend to $-1$ and $1$, respectively,
while $\hmu_j/\lambda\to(c-u_c+(-1)^j\sqrt K)^{-1}$ for $j=2,3$.
To normalize all four columns in one formula, set
\begin{equation}\label{eq:high-normalization-factors}
    s_j(x,\lambda):=
    \begin{cases}
        1,&j=1,4,\\
        1-\hmu_j^2,&j=2,3.
    \end{cases}
\end{equation}
The eigenvectors are
\begin{equation}\label{eq:tAinf-hybrid-basis}
    \widehat{\bv}_j(x,\lambda)
    :=\frac1{s_j}\pb{1-\hmu_j^2,
       \frac{(c-u_c)\hmu_j-\lambda}{\rho_c\hmu_j}
            (1-\hmu_j^2),1,\hmu_j}^T.
\end{equation}
Thus the bounded-root columns have third component $1$, and the
large-root columns have first component $1$. Corresponding left
eigenvectors, also viewed as columns, are
\begin{equation}\label{eq:left-eigenvector-tAinf}
    \widehat{\bpi}_j(x,\lambda)
    :=\pb{\pb{\frac{(c-u_c)\lambda}{\hmu_j}-J}(1-\hmu_j^2),
       -\frac{\rho_c\lambda(1-\hmu_j^2)}{\hmu_j},1,\hmu_j}^T.
\end{equation}
Differentiating the characteristic polynomial in \eqref{eq:char-poly-tAinf} with respect to $\hmu$
and using $\widehat d_{x,\lambda}(\hmu_j)=0$, we obtain
\begin{equation}\label{eq:tAinf-dual-pairing}
    \begin{aligned}
    \widehat{\bpi}_j^T\widehat{\bv}_j
    &=\frac1{s_j}\bb{(1-\hmu_j^2)^2
            \pb{\frac{\lambda^2}{\hmu_j^2}-J}+1+\hmu_j^2}\\
    &=\frac{J(1-\hmu_j^2)}{s_j\hmu_j}
        \partial_\mu\widehat d_{x,\lambda}(\hmu_j).
    \end{aligned}
\end{equation}
The roots are nonzero, distinct, and different from $\pm1$ for
sufficiently large $|\lambda|$, so these pairings do not vanish.
Define the normalized dual vectors by
\begin{equation}\label{eq:tAinf-hybrid-duals}
    \widehat{\bw}_j
    :=\frac{\widehat{\bpi}_j}{\widehat{\bpi}_j^T\widehat{\bv}_j}
    =\frac{s_j\hmu_j\,\widehat{\bpi}_j}
       {J(1-\hmu_j^2)\partial_\mu\widehat d_{x,\lambda}(\hmu_j)}.
\end{equation}
The eigenvalue equations imply
$\widehat{\bw}_j^T\widehat{\bv}_k=\delta_{jk}$. Hence the matrices
\begin{equation}\label{eq:tAinf-hybrid-dual-definition}
    \begin{aligned}
    \widehat{\bV}&:=(\widehat{\bv}_1,\ldots,\widehat{\bv}_4),\\
    \widehat{\bW}&:=(\widehat{\bw}_1,\ldots,\widehat{\bw}_4)
       =(\widehat{\bV}^{-1})^T,\\
    \bhmu&:=\operatorname{diag}(\hmu_1,\ldots,\hmu_4)
    \end{aligned}
\end{equation}
satisfy
\begin{equation}\label{eq:diag-tAinf}
    \widehat{\bW}^{\,T}\widehat{\bV}=I_4,\qquad
    \widehat{\bW}^{\,T}\hA^\infty\widehat{\bV}=\bhmu.
\end{equation}

At spatial infinity, the columns converge to the corresponding
constant-coefficient vectors with the same high-frequency normalization:
\begin{equation}\label{eq:tAinf-basis-limits}
    \begin{aligned}
    \widehat{\bv}_j^\infty(\lambda)
        &:=\lim_{|x|\to\infty}\widehat{\bv}_j(x,\lambda)
          =\begin{cases}
              (1-\mu_j^2)\bv_j,&j=1,4,\\
              \bv_j,&j=2,3,
           \end{cases}\\
    \widehat{\bw}_j^\infty(\lambda)
        &:=\lim_{|x|\to\infty}\widehat{\bw}_j(x,\lambda)
          =\begin{cases}
              (1-\mu_j^2)^{-1}\bw_j,&j=1,4,\\
              \bw_j,&j=2,3.
           \end{cases}
    \end{aligned}
\end{equation}
We write $\widehat{\bV}^\infty:=(\widehat{\bv}_1^\infty,\ldots,
\widehat{\bv}_4^\infty)$ and
$\widehat{\bW}^\infty:=(\widehat{\bw}_1^\infty,\ldots,
\widehat{\bw}_4^\infty)=(\widehat{\bV}^\infty)^{-T}$.
The uniform bounds and spatial localization of these bases are
proved in Lemmas~\ref{lem:tAinf-eigenvectors-high}
and~\ref{lem:tAinf-duals-high}.

\subsection{Zero-frequency modes}\label{sec:zero-frequency-modes}

By \eqref{eq:KdV-limit} and Proposition~\ref{prop:profile-c-derivatives},
the functions $\bY_0$ and $\bY_1$ in \eqref{eq:internal_modes} satisfy
\begin{equation*}
    \|\bY_0\|_{L^2}\asymp1,
    \qquad \|\bY_1\|_{L^2}\asymp1.
\end{equation*}

For later use, we introduce the dual zero-frequency modes. For all sufficiently small $\epsilon>0$, \eqref{eq:profile-momentum-derivative} makes the following normalization constant well defined:
\begin{equation*}
    \vartheta:=\pb{\p_c\int_{\R}n_c(x)u_c(x)\,dx}^{-1},
\end{equation*}
and we set
\begin{equation}\label{eq:dual_internal_modes}
    \begin{aligned}
    \bY_1^*(x)&:=\epsilon^{-1/4}\vartheta\,(u_c,n_c)^T(x),\\
    \bY_{0,+}^*(x)&:=\epsilon^{5/4}\left[-\vartheta\int_{-\infty}^{x}\p_c(u_c,n_c)^T(y)\,dy
       +\vartheta_0(u_c,n_c)^T(x)\right], \ \text{and}\\
    \bY_{0,-}^*(x)&:=\epsilon^{5/4}\left[\vartheta\int_x^{+\infty}\p_c(u_c,n_c)^T(y)\,dy
       -\vartheta_0(u_c,n_c)^T(x)\right],
    \end{aligned}
\end{equation}
where the correction coefficient is
\[
    \vartheta_0:=\vartheta^2
       \pb{\int_{\R}\p_c n_c\,dx}
       \pb{\int_{\R}\p_c u_c\,dx}.
\]
These dual modes satisfy the dual (generalized) zero-frequency eigenvalue equations
\begin{equation}\label{eq:dual_internal_modes_equations}
    \cL_c^*\bY_1^*=0,\qquad
    \cL_c^*\bY_{0,\pm}^*=-\epsilon^{3/2}\bY_1^*.
\end{equation}
The bounded modes $\bY_{0,\pm}^*$ need not belong to $L^2(\R)$.
The zero-frequency modes
$\bY_0,\bY_1$ and the dual mode $\bY_1^*$ are exponentially localized. Since $n_c$ and $u_c$ are even,
\begin{equation}\label{eq:dual-mode-reflection}
 \bY_{0,-}^*(x)=-\bY_{0,+}^*(-x),\qquad
 \lim_{x\to-\infty}\bY_{0,+}^*(x)
 =\lim_{x\to+\infty}\bY_{0,-}^*(x)=0.
\end{equation}
Proposition~\ref{prop:profile-c-derivatives} and rescaling give
$\vartheta\asymp\epsilon^{-1/2}$,
$\vartheta_0=O(\epsilon^{-2})$, and
\begin{equation*}
 \|\bY_1^*\|_{L^2}\asymp1,\qquad
 \|\bY_{0,\pm}^*\|_{L^\infty}+\|\bY_1^*\|_{L^\infty}
       \lesssim\epsilon^{1/4}.
\end{equation*}

\begin{prop}\label{prop:dual-jordan-biorthogonality}
For every sufficiently small $\epsilon>0$, the zero-frequency modes $\bY_0,\bY_1$ and their dual modes $\bY_1^*,\bY_{0,\pm}^*$ satisfy the biorthogonality relations
\begin{equation}\label{eq:dual-jordan-biorthogonality}
\begin{aligned}
    \jb{\bY_0,\bY_{0,\pm}^*}_{L^2}
    =\jb{\bY_1,\bY_1^*}_{L^2}&=1,\\
    \jb{\bY_1,\bY_{0,\pm}^*}_{L^2}
    =\jb{\bY_0,\bY_1^*}_{L^2}&=0.
\end{aligned}
\end{equation}
\end{prop}

\begin{proof}
The integrals defining the pairings in \eqref{eq:dual-jordan-biorthogonality} converge absolutely because $\bY_0$ and $\bY_1$ decay exponentially and the dual modes are bounded. We compute
\[
\begin{aligned}
    \int_{\R}\p_c(n_c,u_c)^T\cdot(u_c,n_c)^T\,dx
      &=\p_c\int_{\R}n_cu_c\,dx=\vartheta^{-1},\\
    \int_{\R}\p_x(n_c,u_c)^T\cdot(u_c,n_c)^T\,dx
      &=\int_{\R}\p_x(n_cu_c)\,dx=0.
\end{aligned}
\]
\[
\begin{aligned}
    \int_{\R}\p_x(n_c,u_c)^T\cdot
       \left(\int_{-\infty}^x\p_c(u_c,n_c)^T(y)\,dy\right)dx
       &=-\p_c\int_{\R}n_cu_c\,dx,\\
    \int_{\R}\p_x(n_c,u_c)^T\cdot
       \left(\int_x^{+\infty}\p_c(u_c,n_c)^T(y)\,dy\right)dx
       &=\p_c\int_{\R}n_cu_c\,dx.
\end{aligned}
\]

\[
    \int_{\R}\p_c(n_c,u_c)^T\cdot
       \left(\int_{-\infty}^x\p_c(u_c,n_c)^T(y)\,dy\right)dx
    =\left(\int_{\R}\p_cn_c\,dx\right)
       \left(\int_{\R}\p_cu_c\,dx\right).
\]
These identities follow by integration by parts.
\end{proof}

For the first-order system, define
\begin{equation*}
    \Xi_0(x):=
       \begin{pmatrix}\bY_0(x)\\ \epsilon^{-5/4}\p_x\phi_c(x)\\ \epsilon^{-5/4}\p_x\psi_c(x)\end{pmatrix},
    \ \text{and} \
    \Xi_1(x):=
       \begin{pmatrix}\bY_1(x)\\ \epsilon^{1/4}\p_c\phi_c(x)\\ \epsilon^{1/4}\p_c\psi_c(x)\end{pmatrix}.
\end{equation*}
Equivalently, $\Xi_j=T\bY_j$, $j=0,1$. The first-order reformulation
and \eqref{eq:internal_modes} give
\begin{equation}\label{eq:Xi-chain}
    (\p_x-A_0)\Xi_0=0,
    \qquad
    (\p_x-A_0)\Xi_1=-\epsilon^{3/2}A_1\Xi_0.
\end{equation}

\begin{lem}[Dual zero-frequency modes]\label{lem:internal-mode-lifts}
With $T^*$ defined by
\eqref{eq:adjoint-lift-map}--\eqref{eq:adjoint-elliptic-lift}, set
\begin{equation*}
    \Xi_0^*:=T^*\bY_1^*,
    \qquad
    \Xi_{1,\pm}^*:=T^*\bY_{0,\pm}^*.
\end{equation*}
These four-component modes satisfy
\begin{equation}\label{eq:Theta-chain}
    (\p_x+A_0^T)\Xi_0^*=0,
    \qquad
    (\p_x+A_0^T)\Xi_{1,\pm}^*=\epsilon^{3/2}A_1^T\Xi_0^*.
\end{equation}
Here $\Xi_0^*$ is exponentially localized, while $\Xi_{1,\pm}^*$
are bounded and need not lie in $L^2$. Moreover,
\begin{equation}\label{eq:Theta-one-sided}
    \Xi_{1,-}^*(x)=-D_{3,1}\Xi_{1,+}^*(-x),\qquad
    \lim_{x\to-\infty}\Xi_{1,+}^*(x)
    =\lim_{x\to+\infty}\Xi_{1,-}^*(x)=0,
\end{equation}
where $D_{3,1}$ is the reflection matrix in \eqref{eq:symmetry-A}.
\end{lem}

\begin{proof}
Equations \eqref{eq:adjoint-lift-identities} and
\eqref{eq:dual_internal_modes_equations} give \eqref{eq:Theta-chain},
including its sign. Elliptic estimates for \eqref{eq:adjoint-elliptic-lift},
together with the decay of $\bY_1^*$ and $\p_x\bY_{0,\pm}^*$ and the limits
in \eqref{eq:dual-mode-reflection}, give the stated localization and
endpoint limits. Finally, reflection in
\eqref{eq:adjoint-elliptic-lift}, uniqueness of the bounded solution,
and \eqref{eq:dual-mode-reflection} give the reflection identity.
\end{proof}

\subsection{Evans functions and spectrum}

In this subsection we classify the spectrum of $\cL_c$. We begin with the essential spectrum.

\begin{lem}[\cite{Bae-Kwon2022}, Lemma 3.9]
    For every integer $k\geq0$, the operator
    \[
        \lambda-\cL_c:(H^1)^2\subset(L^2)^2\longrightarrow(L^2)^2
    \]
    is Fredholm with index $k$ if and only if
    \[
        \frac{d}{dx}-A(x,\lambda):(H^1)^4\subset(L^2)^4
        \longrightarrow(L^2)^4
    \]
    is Fredholm with index $k$.
\end{lem}
\begin{prop}[\cite{Bae-Kwon2022}, Proposition 3.10(a)]
    For all sufficiently small $\epsilon>0$, the essential spectrum satisfies
    \[
        \sigma_{\mathrm{ess}}(\cL_c)=i\R.
    \]
\end{prop}


We next consider the eigenvalues of $\cL_c$. By Lemma~\ref{lem:symmetry-A} below, if $\lambda$ is an eigenvalue on $(L^2)^2$, then so is $-\lambda$. Since the coefficients are real, $\bar\lambda$ is also an eigenvalue. It therefore suffices to analyze $\Re\lambda\geq0$. Before proceeding, we recall the definition and basic properties of the Evans function, introduced in~\cite{Pego-Weinstein1992}. We consider the first-order ODE system
\begin{equation}\label{eq:1st-order-ODE}
    \frac{d\by}{dx} = A(x,\lambda) \by
\end{equation}
for $x\in\R$ and $\lambda\in\C$. The dependence of $A$ and the associated spectral data on $\epsilon$ will be suppressed. The Evans function $D(\lambda)$ is defined on a simply connected domain $\Omega\subset\C$ on which the following assumptions hold:

\begin{asump}
    \label{asump-matrix-A}
    \begin{enumerate}
        \item[\textbf{H1}] $A(x,\lambda)$ is continuous on $\R\times\Omega$. Moreover, for each fixed $x$, $A(x,\cdot)$ is analytic on $\Omega$.
        \item[\textbf{H2}] $A(x,\lambda)$ converges to some $A^\infty(\lambda)$ as $|x|\to \infty$, uniformly in $\lambda$ on any compact subset of $\Omega$.
        \item[\textbf{H3}] The integral $\int_{-\infty}^{+\infty} |A(x,\lambda)-A^\infty(\lambda)| \, dx$ converges for all $\lambda$, uniformly on any compact subset of $\Omega$.
        \item[\textbf{H4}] For every $\lambda\in\Omega$, the eigenvalues $\mu_j=\mu_j(\lambda)$ of $A^\infty(\lambda)$ can be labeled so that
        \[
            \Re\mu_1<a_*(\lambda):=\min\{\Re\mu_j:j\geq2\}.
        \]
        In particular, $\mu_1$ is simple.
    \end{enumerate}
\end{asump}

Under \textbf{H4}, we can choose an eigenvector $\bv_1=\bv_1(\lambda)$ and a left eigenvector $\bw_1=\bw_1(\lambda)$ of $A^\infty(\lambda)$ associated with $\mu_1$, viewed as column vectors, such that they are analytic on $\Omega$ and satisfy the normalization $\bw_1^T\bv_1=1$. Assumptions \textbf{H1}--\textbf{H4} imply that~\eqref{eq:1st-order-ODE} has a unique solution $\by^+=\by^+(x,\lambda)$ satisfying
\begin{equation}\label{eq:asymp-of-y+}
    \lim_{x\to +\infty} e^{-\mu_1 x} \by^+ = \bv_{1},
\end{equation}
and the transposed system
\begin{equation}\label{eq:1st-order-ODE-transposed}
    \frac{d \bz}{dx} = -A^T(x,\lambda)\bz
\end{equation}
has a unique solution $\bz^{-}=\bz^-(x,\lambda)$ satisfying
\begin{equation}\label{eq:asymp-of-z-}
    \lim_{x\to -\infty} e^{\mu_1 x} \bz^- = \bw_{1}.
\end{equation}
Moreover, these solutions are analytic on $\Omega$ for fixed $x\in \R$.

\begin{defn}
    The \emph{Evans function} $D(\lambda)$ for \eqref{eq:1st-order-ODE} is given by
    \begin{equation}\label{eq:def-of-evans}
        D(\lambda):=\bigl(\bz^-(x,\lambda)\bigr)^T\by^+(x,\lambda).
    \end{equation}
Here the pairing is bilinear, without complex conjugation. The function $D$ is analytic for $\lambda\in\Omega$ and is independent of $x$.
\end{defn}

The Evans function plays a key role in describing the asymptotic behavior of solutions through the following scattering relation.
\begin{lem}[{\cite[(3.6)]{Bae-Kwon2022}}]\label{lem:asymp-of-y-}
    The solution $\by^+$ of \eqref{eq:1st-order-ODE} defined by \eqref{eq:asymp-of-y+} satisfies
\begin{equation*}
    \lim_{x\to -\infty} e^{-\mu_1 x}\by^+ = D(\lambda) \bv_{1}. 
\end{equation*}
\end{lem}

There exists a constant $C>0$ such that $D(\lambda)$ of \eqref{eq:1st-order-ODE} is analytic in $\{\lambda: \Re \lambda>-C \epsilon^{\frac 32}\}$ and extends continuously to the boundary; see \cite{Bae-Kwon2022}. The zeros of $D(\lambda)$ are closely related to the eigenvalues of $\cL_c$. See \cite[Proposition~3.6(a)]{Bae-Kwon2022} and \cite[Claim~10.10]{BCM2026}. We now state the spectral results used below.

\begin{prop}[\cite{Bae-Kwon2022}, Proposition 3.8]\label{prop-evans-zero}
    There exists $\epsilon_0>0$ such that, for every $\epsilon\in(0,\epsilon_0]$, the origin is the only zero of $D(\lambda)$ in $\Omega$. Moreover,
    \begin{equation*}
        D(0)=D'(0)=0,
        \qquad
        D''(0)\neq0.
    \end{equation*}
\end{prop}

\begin{prop}[{\cite{Bae-Kwon2022}, Proposition~3.10(a), and \cite{BCM2026}, Proposition~3.4}]
\label{prop:linearized-spectrum}
    For every sufficiently small $\epsilon>0$, the only $L^2$ eigenvalue of $\cL_c$ is the embedded eigenvalue $\lambda=0$. Furthermore,
    \[
        \sigma(\cL_c)=\sigma_{\mathrm{ess}}(\cL_c)=i\R.
    \]
\end{prop}

The evenness of $n_c$, $u_c$, and $\phi_c$ gives the following reflection symmetry under $(x,\lambda)\mapsto(-x,-\lambda)$.

\begin{lem}\label{lem:symmetry-A}
    The coefficient matrix $A(x,\lambda)$ satisfies
    \begin{equation}\label{eq:symmetry-A}
        A(x,\lambda) = -D_{3,1}\,A(-x,-\lambda)\,D_{3,1},\qquad
        D_{3,1}:=\operatorname{diag}\{1,\,1,\,1,\,-1\}.
    \end{equation}
    Consequently, the following hold for every $\lambda\in\C$:
    \begin{enumerate}[left=0em]
        \item If $\by(\cdot,-\lambda)$ solves the system at $-\lambda$, then
            \[
                \widetilde{\by}(x,\lambda):=D_{3,1}\by(-x,-\lambda)
            \]
            solves $\widetilde{\by}'=A(x,\lambda)\widetilde{\by}$ on $\R$.
        \item If the column vector $\bz(\cdot,-\lambda)$ solves the transposed system at $-\lambda$, then
            \[
                \widetilde{\bz}(x,\lambda):=D_{3,1}\bz(-x,-\lambda)
            \]
            solves $\widetilde{\bz}'=-A(x,\lambda)^T\widetilde{\bz}$ on $\R$.
    \end{enumerate}
\end{lem}

\begin{proof}
    Recall $A(x,\lambda)=A_0(x)+\lambda A_1(x)$.
    Since $n_c$, $u_c$, and $\phi_c$ are even, their derivatives are odd. Tracing through
    the formulas for $A_0$ and $A_1$ shows that each matrix entry belongs to one of two
    parity classes
    \[
        A_{ij}(-x,-\lambda) = \begin{cases}
            -A_{ij}(x,\lambda), & i,j\in\{1,2,3\}\ \text{or}\ i=j=4,\\[2pt]
            \phantom{-}A_{ij}(x,\lambda), & \text{otherwise}.
        \end{cases}
    \]
    This is precisely the entrywise content of~\eqref{eq:symmetry-A}. The two transformation laws follow by differentiation and the identity $D_{3,1}^2=I_4$.
\end{proof}

As we will see later, if $\by^+(x,\lambda)$ is a Jost solution at $+\infty$, then $D_{3,1}\by^+(-x,-\lambda)$ has the corresponding asymptotics at $-\infty$ and provides a Jost solution at the opposite end. Similarly, the reflected dual solution relates $\bz^-(\cdot,\lambda)$ to $\bz^+(\cdot,-\lambda)$.

\section{Behavior of the asymptotic matrices}\label{sec:asymptotic-matrices}

We estimate the characteristic roots $\mu_j,\hmu_j$ and the corresponding right and left eigenvectors.
The reflection symmetry in Lemma~\ref{lem:symmetry-A} relates $S_\tau^+$ to $S_\tau^-$.
Corollaries~\ref{cor:root-reflection} and~\ref{cor:high-root-reflection}
give the corresponding identities at bounded and high frequencies, respectively.

Throughout the paper, $N\gg1$ denotes a sufficiently large frequency threshold, chosen independently of $\epsilon$ and increased when necessary. The bounded-frequency constructions extend to $2N$ to overlap with the estimates for $|\lambda|\ge N$. The implicit constants in the estimates below are independent of $\lambda$, $\epsilon$, and $\tau$, unless otherwise stated.

\subsection{Constant-coefficient case} 
We use the following root labels for $\mu_j$.

\begin{lem}[{\cite[Lemma~3.3]{Bae-Kwon2022}}]\label{lem-splitting-roots-of-d(mu)}
    Let $\epsilon>0$ and $\Re\lambda\ge0$. The zeros $\mu_j$ of
    $d_\lambda(\mu)$ can be labeled so that
    \begin{equation*}
        \begin{cases}
            \Re \mu_1 < 0= \Re \mu_2= \Re \mu_3 < \Re \mu_4,
            &\text{when }\Re \lambda =0, \\
            \Re \mu_1 <0 <\Re \mu_j,\quad j=2,3,4,
            &\text{when }\Re \lambda >0.
        \end{cases}
    \end{equation*}
\end{lem}

At $\lambda=0$, the roots are
\[
    \mu_1(0)=-\mu_*,\qquad \mu_2(0)=\mu_3(0)=0,\qquad
    \mu_4(0)=\mu_*,
\]
where
\begin{equation*}
    \mu_*:=\sqrt{1-\frac{1}{c^2-K}}
         =\sqrt{2V}\,\epsilon^{1/2}(1+O(\epsilon)).
\end{equation*}

Write $S_{\tau,2N}^{\pm}:=S_\tau^{\pm}\cap\{|\lambda|\le2N\}$. We first consider the root of $d^+(\mu)=\lambda$.

\begin{lem}\label{lem:roots_d_plus_free}
  For $N$ sufficiently large and every $\lambda\in S_{\tau,2N}^{+}$,
  the equation $d^+(\mu)=\lambda$ has a root, denoted by
  $\mu_2(\lambda)$. This branch satisfies the following estimates:
  \begin{enumerate}[left=0em]
    \item There exists a sufficiently small constant $\gamma\in(0,1)$, independent of $\epsilon$, such that for all $|\lambda|<\gamma$, the root $\mu_2$ satisfies
  \begin{equation}\label{eq:asymp_of_mu2_low}
    \mu_2(\lambda)= \frac{\lambda}{c+V}\pb{1+O(|\lambda|^2)}.
  \end{equation}
    \item For $\gamma\leq|\lambda|\leq2N$,
    the root $\mu_2$ satisfies
    \begin{equation}\label{eq:mu2-intermediate}
        |\mu_2(\lambda)|\lesssim|\lambda|.
    \end{equation}
  \end{enumerate}
\end{lem}

\begin{proof}
    On a fixed neighborhood of $\mu=0$,
    \begin{equation}\label{eq:D_plus_expansion}
        d^+(\mu)=(c+V)\mu+R^+(\mu)\mu^3,
    \end{equation}
    where $R^+$ and its derivatives are uniformly bounded independently
    of $\epsilon$. Since $(d^+)'(0)=c+V\ge2V$, the analytic inverse
    function theorem gives $\mu_2$ for $|\lambda|<\gamma$,
    with $|\mu_2|\lesssim|\lambda|$. Substitution in
    \eqref{eq:D_plus_expansion} proves \eqref{eq:asymp_of_mu2_low}.

    The map $d^+:i\R\to i\R$ is an increasing bijection and
    \begin{equation}\label{eq:D_plus_derivative}
        (d^+)'(ik)=c+\frac{K+(1+k^2)^{-2}}
            {\sqrt{K+(1+k^2)^{-1}}}\ge V>1.
    \end{equation}
    Applying the implicit function theorem uniformly for $|\xi|\le2N+1$ and using
    $|\mu_2(i\xi)|\le|\xi|/V$, we obtain \eqref{eq:mu2-intermediate}.
    This continuation agrees with the local inverse near $0$.
\end{proof}

We use the expansion at $\mu=0$ to analyze the three roots of $d^-(\mu)=\lambda$ near zero.

\begin{lem}\label{lem:roots_d_minus_free}
    There exist sufficiently small constants $\gamma,\gamma'>0$, independent
    of $\epsilon$, such that the following statements hold for
    $\lambda\in S_\tau^+$ with $|\lambda|\le\gamma$.
\begin{enumerate}[left=0em]
    \item For $|\lambda|\leq \gamma'\epsilon^{3/2}$, the equation
    $d^{-}(\mu)=\lambda$ has exactly three roots, denoted by $\mu_1$,
    $\mu_3$, and $\mu_4$, and
    \begin{align*}
        \mu_{3}(\lambda) &= \frac{\lambda}{\epsilon}
        \left(1+O\bigl((\gamma')^2\bigr)\right),
        \\[4pt]
        \mu_{1}(\lambda) &=-\sqrt{2V}\,\epsilon^{1/2}
        \left(1+O(\gamma')\right),
        \\
        \mu_{4}(\lambda) &=\sqrt{2V}\,\epsilon^{1/2}
        \left(1+O(\gamma')\right).
    \end{align*}
    Moreover,
    \[
        \Re\mu_{1}(\lambda) \asymp -\epsilon^{\frac{1}{2}} < 0, \qquad
        \Re\mu_{4}(\lambda) \asymp \epsilon^{\frac{1}{2}} > 0.
    \]
    \item For $\gamma'\epsilon^{\frac{3}{2}}\leq |\lambda|\leq \gamma^{-1}\epsilon^{\frac{3}{2}}$, the roots $\mu_1$, $\mu_3$, and $\mu_4$ satisfy
    \begin{align*}
        |\mu_j|&\asymp\epsilon^{\frac12},
        \qquad j=1,3,4,\\
        -\Re\mu_1,\ \Re\mu_4&\gtrsim \epsilon^{\frac12}.
    \end{align*}
    \item For $\gamma^{-1}\epsilon^{3/2}\le|\lambda|\le\gamma$ and
    $\Im\lambda>0$, the roots $\mu_j$, $j=1,3,4$, satisfy
    \begin{equation}\label{eq:D_-_free_root1}
        \mu_j(\lambda)=i e^{\frac{2\pi i}{3}\sgn(3-j)}
        \bigl(2V(-i\lambda)\bigr)^{1/3}
        \bigl(1+O(\gamma^{2/3})\bigr),\qquad j=1,3,4.
    \end{equation}
    The formula for $\Im\lambda<0$ follows by complex conjugation.
    In particular,
    $\Re\mu_1\sim-|\lambda|^{1/3}$ and
    $\Re\mu_4\sim|\lambda|^{1/3}$.
\end{enumerate}
\end{lem}
\begin{proof}
    Expanding $d^-$ at $\mu=0$ gives
    \begin{equation}\label{eq:D_expansion_cubic}
        d^{-}(\mu)
        =\epsilon\mu-\frac{\mu^3}{2V}+R^{-}(\mu)\mu^{5},
    \end{equation}
    where $R^{-}$ is analytic and uniformly bounded in a fixed
    neighborhood of $\mu=0$, independently of $\epsilon$.

    \smallskip
    \noindent\emph{(1)--(2)}
    Set $w:=\epsilon^{-1/2}\mu$ and $s:=\epsilon^{-3/2}\lambda$.
    Then \eqref{eq:D_expansion_cubic} becomes
    \begin{equation}\label{eq:scaled_eq}
        w-\frac{w^3}{2V}+\epsilon R^-(\epsilon^{1/2}w)w^5=s.
    \end{equation}
    We first analyze the cubic obtained by omitting the perturbation.
For $s\in i\R$, set $\sigma:=-is$ and let $y_0$ be the unique real
    solution of $y_0+y_0^3/(2V)=\sigma$.
    Then $|y_0|\asymp_\gamma|\sigma|$ for $|\sigma|\le2\gamma^{-1}$.
Factoring the cubic, we label its three roots by
    \begin{equation}\label{eq:cardano}
        w_0:=i y_0,\qquad
        w_1:=-\frac{i y_0}{2}-\sqrt{2V+\frac34y_0^2},\qquad
        w_2:=-\frac{i y_0}{2}+\sqrt{2V+\frac34y_0^2}.
    \end{equation}
    These roots are uniformly separated and bounded for
    $|\sigma|\le2\gamma^{-1}$ and hence extend analytically to
    $\{s\in\C:0\le\Re s<\epsilon^{-3/2}\tau,\ |s|\le\gamma^{-1}\}$.
    We label the perturbed roots $\mu_3,\mu_1,\mu_4$ for
    $j=0,1,2$, respectively.
    With the ansatz ${w=w_j(s)(1-m_j)}$, it suffices to solve
    \[
        m_j=
        \frac{2V\epsilon w_j(s)^4
          R^-\pb{\epsilon^{1/2}w_j(s)(1-m_j)}(1-m_j)^5}
             {2V-w_j(s)^2(3-3m_j+m_j^2)},\qquad j=0,1,2.
    \]
    By \eqref{eq:cardano},
    \[
        |w_j(s)|\lesssim_\gamma1,\qquad
        |2V-3w_j(s)^2|\gtrsim_\gamma1.
    \]
    If we choose $\epsilon>0$ sufficiently small, independently
    of $s$, the right-hand side is a contraction on a fixed disk
    about $0$. It has a unique analytic fixed point with
    ${m_j=O_\gamma\pb{\epsilon|w_j(s)|^4}}$, which proves
    the expansions and modulus bounds in (1)--(2) by
    \eqref{eq:cardano} after scaling back.
    The stated real-part bounds follow from these expansions.
    Differentiating \eqref{eq:scaled_eq} at $s=0$ gives
    $\mu_3'(0)=\epsilon^{-1}$.
    Together with $\mu_2$, these three roots account for all four roots of the quartic
    \eqref{eq:char-poly-of-A-infty}, since the two dispersion relations
    have no nonzero common root near $0$.

    \smallskip
    \noindent\emph{(3)} By conjugation, assume
    $\Im\lambda>0$. Set
    \[
        \nu_j:=i e^{\frac{2\pi i}{3}\sgn(3-j)}
        \bigl(2V(-i\lambda)\bigr)^{1/3},
        \qquad j=1,3,4,
    \]
    so that $-\nu_j^3/(2V)=\lambda$ (the cube root is continued from the
    principal branch). With the ansatz
    $\mu_j=\nu_j(1-m_j)^{1/3}$, the equation
    $d^-(\mu_j)=\lambda$ becomes
    \[
        m_j=\frac{1}{\lambda}\left\{
        \epsilon\nu_j(1-m_j)^{1/3}
        +R^-\pb{\nu_j(1-m_j)^{1/3}}
        \nu_j^5(1-m_j)^{5/3}\right\}.
    \]
    If $\gamma^{-1}\epsilon^{3/2}\le|\lambda|\le\gamma$, then
    \[
        |\nu_j|\le (2V)^{1/3}\gamma^{1/3},\qquad
        \frac{\epsilon|\nu_j|}{|\lambda|}
        \le (2V)^{1/3}\gamma^{2/3},\qquad
        \frac{|\nu_j|^5}{|\lambda|}
        \le (2V)^{5/3}\gamma^{2/3}.
    \]
    If we choose $\gamma>0$ sufficiently small, independently
    of $\epsilon$, the right-hand side is a contraction on a fixed disk
    about $0$. It has a unique fixed point with
    $m_j=O(\gamma^{2/3})$, which proves~\eqref{eq:D_-_free_root1}.
    The stated real-part bounds follow from these expansions.\qedhere
\end{proof}

\begin{lem}\label{lem:roots_bounded_free}
    Take $0<\gamma<1$ as in Lemma~\ref{lem:roots_d_minus_free}. There exist constants
    $\epsilon_0>0$ and $r\in(0,\tfrac12)$, depending only on
    $\gamma$, $N$, and $K$, such that the following assertions hold for
    $0<\epsilon\leq\epsilon_0$, $0<\tau<\epsilon^2$, and
    $\lambda\in S_{\tau,2N}^+$ with
    $\gamma<|\lambda|$.

    \begin{equation}\label{eq:bounded-root-real-parts}
        \Re\mu_1(\lambda)\leq-2r,\qquad
        \Re\mu_4(\lambda)\geq2r.
    \end{equation}
    With the square root chosen positive on $i\R$, the equation
    $d^-(\mu)=\lambda$ has exactly one root in
    $\{|\Re\mu|<r\}$, namely $\mu_3(\lambda)$.
\end{lem}

\begin{proof}
    Recall the imaginary-axis root structure from
    Section~\ref{sec:asymptotic-matrix}. For $\mu\in i\R$,
    \begin{equation}\label{eq:bounded-axis-derivatives}
        (d^-)'(\mu)
        =c-\frac{K+(1-\mu^2)^{-2}}
                    {\sqrt{K+(1-\mu^2)^{-1}}}.
    \end{equation}
    The increasing bijection $d^-:i\R\to i\R$ gives
    \begin{equation*}
        d^-(\mu_3(i\xi))=i\xi,\qquad \mu_3(i\xi)\in i\R.
    \end{equation*}
    Uniformly for $0\le\epsilon\le\epsilon_0$ and
    $\gamma/2\le|\xi|\le2N+1$,
    \[
        |\mu_3(i\xi)|\asymp_{\gamma,N}1,
    \]
    since $|d^-(\mu)|\le(c+V)|\mu|$ on $i\R$ and
    $d^-(\mu)/\mu\to c-\sqrt K>0$ as $|\mu|\to\infty$.
    Consequently,
    \begin{equation*}
        (d^-)'(\mu_3(i\xi))
        \ge V-\sqrt{K+\frac1{1-\mu_3(i\xi)^2}}
        \gtrsim_{\gamma,N}1.
    \end{equation*}
    Together with Lemma~\ref{lem:roots_d_plus_free}, this shows that
    the two imaginary roots remain distinct and simple at
    $\epsilon=0$. The other two roots, $\mu$ and $-\overline\mu$, are simple
    and lie off the imaginary axis. Compactness on this set gives
    $r\in(0,\tfrac12)$ such that
    \[
        \Re\mu_1(i\xi)\le-4r,\qquad \Re\mu_4(i\xi)\ge4r.
    \]
    Applying the implicit function theorem uniformly gives \eqref{eq:bounded-root-real-parts}
    and $|\Re\mu_3|<r$ after decreasing $\epsilon_0$.
    The square root is analytic and nonzero on $\{|\Re\mu|<r\}$.
    The imaginary-axis uniqueness therefore persists under continuation.
\end{proof}

\begin{samepage}
\begin{cor}
    Let $\lambda\in S_\tau$ with $|\lambda|\le 2N$.\label{cor:root-reflection}
    \begin{enumerate}[left=0em]
        \item[(1)] \emph{Dispersion relations.} Choose the square root with positive
        real part in \eqref{eq:constant-dispersion}. Then
        \[
            d^+(\mu_2(\lambda))=\lambda,\qquad
            d^-(\mu_j(\lambda))=\lambda,\quad j=1,3,4.
        \]
        The equations $d^+(\mu)=\lambda$ and $d^-(\mu)=\lambda$ have a common
        root if and only if $\lambda=0$. The unique common root is $\mu_2(0)=\mu_3(0)=0$.

        \item[(2)] \emph{Reflection symmetry.} Let $\iota$ interchange $1$ and $4$
        and fix $2$ and $3$. For $j=1,\ldots,4$,
        \[
            \mu_j(-\lambda)=-\mu_{\iota(j)}(\lambda),\qquad
            \mu_j(\overline\lambda)=\overline{\mu_j(\lambda)}.
        \]
        In particular, on the imaginary axis,
        \[
            \mu_4(i\xi)=-\overline{\mu_1(i\xi)},\qquad
            \mu_2(i\xi),\,\mu_3(i\xi)\in i\R.
        \]
        With the normalizations in \eqref{eq:eigenvector-formula-Ainfty}
        and \eqref{eq:diag-A-infty},
        \[
            \bv_j(-\lambda)=D_{3,1}\bv_{\iota(j)}(\lambda),\qquad
            \bw_j(-\lambda)=D_{3,1}\bw_{\iota(j)}(\lambda),
        \]
        where the values at $\lambda=0$ are taken by continuity.
    \end{enumerate}
\end{cor}
\end{samepage}

\begin{figure}[H]
  \centering
  \includegraphics[trim=3pt 3pt 3pt 3pt]{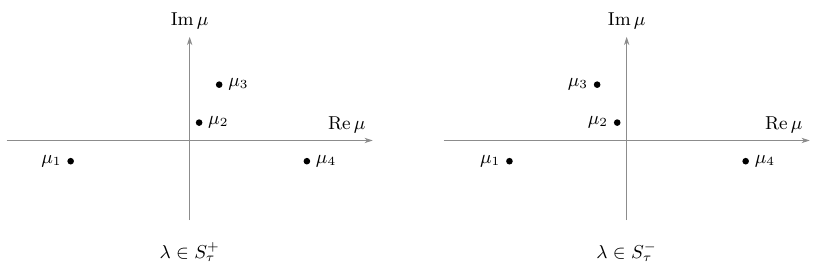}
  \caption{Distribution of the characteristic roots near $\lambda=0$.}
  \label{fig:characteristic-roots}
\end{figure}

Figure~\ref{fig:characteristic-roots} shows the roots for $\lambda=\pm\upsilon+i\xi$
with $0<\upsilon<\tau$, $\xi>0$, and $|\lambda|\ll\epsilon^{3/2}$.

We next estimate the derivatives in $\lambda$.

\begin{lem}\label{lem:drerivative-bounds}
    There exists $0<\epsilon_0<1$ such that, for $0<\epsilon\le\epsilon_0$,
    one can choose $0<\tau<\epsilon^2$ with the roots $\mu_j$ analytic
    near every $\lambda\in S_\tau^+$ with $|\lambda|<2N$.
    For $m=0,1,2,\ldots$,
    \[
        |\partial_\lambda^m\mu_j(\lambda)|\lesssim_{K,N,m}
        \begin{cases}
            1,&m=0,\\
            \epsilon^{3/2-3m},&m\ge1,\quad j=1,4,\\
            \epsilon^{1-2m},&m\ge1,\quad j=2,3.
        \end{cases}
    \]
    The choice of $\tau$ is independent of $m$.
\end{lem}

\begin{proof}
    For $\lambda\in i\R\setminus\{0\}$, all roots are simple by
    Section~\ref{sec:asymptotic-matrix}. At zero,
    \[
        (d^+)'(0)=c+V,\qquad (d^-)'(0)=\epsilon,\qquad
        \partial_\mu d_0(\pm\mu_*)=\pm2\mu_*^3\ne0.
    \]
    The implicit function theorem and compactness of $i[-2N,2N]$
    give analyticity. By \eqref{eq:char-poly-of-A-infty},
    \[
        |\mu_j|\lesssim_{K,N}1,\qquad
        |(\partial_\lambda^k\partial_\mu^m d_\lambda)(\mu_j)|
        \lesssim_{K,N}1,\qquad k,m\ge0.
    \]
    On the imaginary axis,
    \[
        (d^\pm)'(ik)
        =c\pm\frac{K+(1+k^2)^{-2}}{\sqrt{K+(1+k^2)^{-1}}}
        \ge\epsilon.
    \]
    Decreasing $\tau$ gives
    \[
    \begin{gathered}
        \Re(d^+)'(\mu_2),\ \Re(d^-)'(\mu_3)\ge\epsilon/2,\qquad
        \mu_2'=\frac1{(d^+)'(\mu_2)},\quad
        \mu_3'=\frac1{(d^-)'(\mu_3)},\\
        |\mu_2'|,\ |\mu_3'|\le2/\epsilon,\qquad
        |\Re\mu_2|+|\Re\mu_3|\le4\tau/\epsilon\le4\epsilon.
    \end{gathered}
    \]
    The real-part bound follows by integration from $\Re\lambda=0$.
    Lemmas~\ref{lem:roots_d_minus_free}--\ref{lem:roots_bounded_free}
    give, after decreasing $\epsilon_0$,
    \[
    \begin{gathered}
        -\Re\mu_1,\Re\mu_4\gtrsim_{K,N}\epsilon^{1/2},\\
        \min_{k\ne j}|\mu_j-\mu_k|\gtrsim_{K,N}\epsilon^{1/2},
        \qquad j=1,4,\\
        |\partial_\mu d_\lambda(\mu_j)|
        =\prod_{k\ne j}|\mu_j-\mu_k|
        \gtrsim_{K,N}\epsilon^{3/2},\qquad j=1,4.
    \end{gathered}
    \]
    \[
    \begin{gathered}
        \mu_j'=-\frac{(\partial_\lambda d_\lambda)(\mu_j)}
                          {(\partial_\mu d_\lambda)(\mu_j)},\qquad
        (\partial_\lambda d_\lambda)(\mu)
        =\frac{2(\mu^2-1)(\lambda-c\mu)}{c^2-K},\\
        |\mu_j'|\lesssim_{K,N}\epsilon^{-3/2},\qquad j=1,4.
    \end{gathered}
    \]
    For $m\ge2$, assume the bounds up to order $m-1$.
    For $j=1,4$,
    \[
    \begin{aligned}
        (\partial_\mu d_\lambda)(\mu_j)\partial_\lambda^m\mu_j
        ={}&-\partial_\lambda^{m-1}
                 \bigl[(\partial_\lambda d_\lambda)(\mu_j)\bigr]\\
        &-\sum_{k=1}^{m-1}\binom{m-1}{k}
            \partial_\lambda^k
                 \bigl[(\partial_\mu d_\lambda)(\mu_j)\bigr]
            \partial_\lambda^{m-k}\mu_j.
    \end{aligned}
    \]
    In each differentiated coefficient below, root derivatives
    appear in products with total order at most $k$.
    The induction hypothesis gives
    \[
    \begin{aligned}
        &\left|\partial_\lambda^k
            \bigl[(\partial_\lambda d_\lambda)(\mu_j)\bigr]\right|
        +\left|\partial_\lambda^k
            \bigl[(\partial_\mu d_\lambda)(\mu_j)\bigr]\right|
        \lesssim_{K,N,m}\epsilon^{3/2-3k},
        \qquad 1\le k<m,\\
        &|\partial_\lambda^m\mu_j|
        \lesssim_{K,N,m}\epsilon^{-3/2}
            \bigl(\epsilon^{9/2-3m}+\epsilon^{3-3m}\bigr)
        \lesssim_{K,N,m}\epsilon^{3/2-3m}.
    \end{aligned}
    \]
    For $j=2$ with $d^+$ and $j=3$ with $d^-$,
    \[
    \begin{gathered}
        |\Re\mu_j|\le4\epsilon\le1/4,\qquad
        \Re(1-\mu_j^2)\ge15/16,\qquad
        \Re\left(K+\frac1{1-\mu_j^2}\right)\ge K,\\
        |(d^\pm)^{(k)}(\mu_j)|\lesssim_{K,N,k}1,\qquad k\ge1,
    \end{gathered}
    \]
    \[
        (d^\pm)'(\mu_j)\partial_\lambda^m\mu_j
        =-\sum_{k=1}^{m-1}\binom{m-1}{k}
            \partial_\lambda^k\bigl[(d^\pm)'(\mu_j)\bigr]
            \partial_\lambda^{m-k}\mu_j,\qquad m\ge2.
    \]
    Thus, for $1\le k<m$,
    \[
    \begin{gathered}
        \left|\partial_\lambda^k
            \bigl[(d^\pm)'(\mu_j)\bigr]\right|
        \lesssim_{K,N,m}\epsilon^{1-2k},\\
        |\partial_\lambda^m\mu_j|
        \lesssim_{K,N,m}\epsilon^{-1}\epsilon^{2-2m}
        =\epsilon^{1-2m}.
    \end{gathered}
    \]
    The induction uses the same $\tau$ for every $m$.
\end{proof}

We now use the asymptotics of the characteristic roots to estimate the eigenvectors of $A^\infty(\lambda)$ and their duals.

\begin{lem}\label{lem-eigenvectors-of-Ainfty}
    Let $\bv_j$ be the eigenvectors in
    \eqref{eq:eigenvector-formula-Ainfty}.
    Quotients at $\lambda=0$ are defined by their limits along the labeled branches. The following estimates are componentwise.
    \begin{enumerate}[left=0em]
        \item[(1)] For $\lambda\in S_\tau^+$ with
        $|\lambda|\le\gamma'\epsilon^{3/2}$,
        \begin{equation}\label{eq:eigenvectors-low}
            \begin{aligned}
                \bv_j&=\pb{1,\ c,\ c^2-K,(-1)^j\mu_*(c^2-K)}^T +\pb{0,O(\epsilon),O(\epsilon),O(\epsilon^{1/2})}^T,
                    \quad j=1,4,\\
                \bv_2&=\pb{1,\ -V,\ 1,\frac{\lambda}{c+V}}^T
                    +O(\epsilon^3),\\
                \bv_3&=\pb{1,\ V,\ 1,\frac{\lambda}{\epsilon}}^T
                    +\pb{0,O(\epsilon),O(\epsilon),O(\epsilon^{1/2})}^T.
            \end{aligned}
        \end{equation}
        All leading vectors in
        \eqref{eq:eigenvectors-low} are exact at $\lambda=0$.
        \item[(2)] For $\lambda\in S_{\tau,2N}^+$ with
        $\gamma'\epsilon^{3/2}\le|\lambda|$, we have
        \begin{equation}\label{eq:eigenvectors-intermediate-expansion}
            \begin{aligned}
                \bv_2&=\pb{1,\ -V,\ 1,\frac{\lambda}{c+V}}^T
                    +\pb{0,\ O(|\lambda|^2),\ O(|\lambda|^2), O(|\lambda|^3)}^T,\\
                \bv_j&=\pb{1,\ c,\ 1,\mu_j}^T
                    +\pb{0,\ O(|\lambda|^{2/3}),\ O(|\lambda|^{2/3}), O(|\lambda|)}^T,
                    \qquad j=1,3,4.
            \end{aligned}
        \end{equation}
    \end{enumerate}
\end{lem}

\begin{proof}
    \smallskip\noindent\emph{(1) Near $\lambda=0$.}
    Substitution of Lemmas~\ref{lem:roots_d_plus_free}(1)
    and~\ref{lem:roots_d_minus_free}(1) into
    \eqref{eq:eigenvector-formula-Ainfty}, with
    $(1-\mu_*^2)^{-1}=c^2-K$, gives \eqref{eq:eigenvectors-low}.
    For $j=2$, the error is
    $\pb{0,O(|\lambda|^2),O(|\lambda|^2),O(|\lambda|^3)}^T=O(\epsilon^3)$.
    At $\lambda=0$, use $(d^\pm)'(0)=c\pm V$ and
    $(1-\mu_*^2)^{-1}=c^2-K$.

    \smallskip\noindent\emph{(2) Bounded frequencies.}
    For $j=1,3,4$, substitute the root estimates of
    Lemmas~\ref{lem:roots_d_plus_free}--\ref{lem:roots_bounded_free}
    into \eqref{eq:eigenvector-formula-Ainfty} to obtain
    \eqref{eq:eigenvectors-intermediate-expansion}.
    For $j=2$, Lemma~\ref{lem:roots_d_plus_free}(1) and compactness give the result.
\end{proof}

For $\lambda\neq0$ and simple roots, we can compute the determinant
explicitly as
    \begin{equation}\label{eq:detV-formula}
        \det\bV(\lambda)
        = -\lambda\,\frac{\prod_{1\le i<j\le 4}\bigl(\mu_j(\lambda)-\mu_i(\lambda)\bigr)}
                          {\prod_{j=1}^4\mu_j(\lambda)\,\prod_{j=1}^4\bigl(1-\mu_j(\lambda)^2\bigr)}.
    \end{equation}
The Vieta relations \eqref{eq:Vieta-mu} and the values of the
characteristic polynomial at $\pm1$ give
\[
    \prod_{j=1}^4\mu_j=-\frac{\lambda^2}{c^2-K},\qquad
    \prod_{j=1}^4(1-\mu_j^2)
    =d_\lambda(1)d_\lambda(-1)=\frac1{(c^2-K)^2}.
\]
Consequently, for $\lambda\ne0$,
\begin{equation}\label{eq:detV-root-gaps}
    \det\bV(\lambda)=\frac{(c^2-K)^3}{\lambda}
    \prod_{1\le i<j\le4}(\mu_j-\mu_i).
\end{equation}
At $\lambda=0$, \eqref{eq:detV-root-gaps} is understood by continuity.

\begin{lem}\label{lem:detV-asymp}
For the eigenvectors in Lemma~\ref{lem-eigenvectors-of-Ainfty},
the determinant of $\bV$ satisfies the following estimates.
    \begin{enumerate}[left=0em]
        \item[(1)] For $\lambda\in S_\tau^+$ with
        $|\lambda|\le\gamma'\epsilon^{3/2}$,
        \begin{equation}\label{eq:detV-zero}
            \det\bV(\lambda)
            =4V(2V)^{3/2}\epsilon^{3/2}\bigl(1+O(\gamma')\bigr).
        \end{equation}
        \item[(2)] For $\lambda\in S_{\tau,2N}^+$ with
        $\gamma'\epsilon^{3/2}\le|\lambda|$,
        \begin{equation*}
            |\det\bV(\lambda)|\asymp|\lambda|.
        \end{equation*}
    \end{enumerate}
\end{lem}

\begin{proof}
    Substitution of the root estimates in
    Lemmas~\ref{lem:roots_d_plus_free}--\ref{lem:roots_bounded_free}
    into \eqref{eq:detV-root-gaps} gives (1)--(2).
\end{proof}

\begin{lem}\label{lem:star-eigenvector-triples}
    Let $\bv_j$ and $\bw_j$ be the eigenvectors and their duals in
    \eqref{eq:diag-A-infty}. Let
    $\star$ denote the Hodge star on $\C^4$ associated with the complex
    bilinear extension of the Euclidean pairing, normalized by
    \begin{equation}\label{eq:star-normalization}
        \bigl(\star(\bv_{j_1}\wedge\bv_{j_2}\wedge\bv_{j_3})\bigr)^T\mathbf{w}
        :=\det(\bv_{j_1},\bv_{j_2},\bv_{j_3},\mathbf{w}),\qquad \mathbf{w}\in\C^4.
    \end{equation}
    Part (1) holds for any basis of $\C^4$ and its dual.
    \begin{enumerate}[left=0em]
        \item[(1)] For a triple $1\leq j_1<j_2<j_3\leq4$, let
    $j$ be the remaining index in $\{1,2,3,4\}$. Then
        \begin{equation}\label{eq:star-cofactor}
            \star(\bv_{j_1}\wedge\bv_{j_2}\wedge\bv_{j_3})
            =(-1)^{4-j}\det\bV(\lambda)\,\bw_j(\lambda).
        \end{equation}
        Any other ordering of the triple changes both sides by the sign of
        the corresponding permutation.
        \item[(2)] For $\lambda\in S_\tau^+$ with
        $|\lambda|\le\gamma'\epsilon^{3/2}$, the dual vectors satisfy
        \begin{equation}\label{eq:dual-low}
            \begin{aligned}
                \bw_j&=\frac{(-1,0,1,(-1)^j\mu_*)^T}{2(c^2-K-1)}
                    +\frac1\epsilon\pb{O(\gamma'),O(\epsilon),O(\gamma')
                        ,O(\epsilon^{1/2})}^T,\quad j=1,4,\\
                \bw_2&=\frac{(cV+K,-(c+V),1,\frac{\lambda}{c+V})^T}{2V(c+V)}
                    +O(\epsilon^3),\\
                \bw_3&=\frac{(c\epsilon-c^2+K,-\epsilon,1,\frac{\lambda}{\epsilon})^T}{-2V\epsilon}
                    +\frac1\epsilon\pb{O(\gamma'),O(\epsilon),O(\gamma')
                        ,O(\epsilon^{1/2})}^T.
            \end{aligned}
        \end{equation}
        At $\lambda=0$, all leading vectors in \eqref{eq:dual-low} are exact.
        In particular,
        \[
            |\bw_2|\asymp1,\qquad |\bw_j|\asymp\epsilon^{-1},
            \quad j=1,3,4.
        \]
        By (1) and \eqref{eq:detV-zero},
        \begin{equation*}
            |\star(\bv_{j_1}\wedge\bv_{j_2}\wedge\bv_{j_3})|
            \asymp
            \begin{cases}
                \epsilon^{3/2},&j=2,\\
                \epsilon^{1/2},&j=1,3,4.
            \end{cases}
        \end{equation*}
        \item[(3)] For $\lambda\in S_{\tau,2N}^+$ with
        $\gamma'\epsilon^{3/2}\le|\lambda|$,
        \begin{equation}\label{eq:star-intermediate}
            |\bw_2|\asymp1,\qquad
            |\bw_j|\asymp|\lambda|^{-2/3}, \quad j=1,3,4.
        \end{equation}
        Also, $|(\bw_j)_2|\lesssim1$ for $j=1,3,4$.
        The cofactor identity then gives
        \begin{equation}\label{eq:star-intermediate-stars}
            |\star(\bv_{j_1}\wedge\bv_{j_2}\wedge\bv_{j_3})|
            \asymp
            \begin{cases}
                |\lambda|,&j=2,\\
                |\lambda|^{1/3},&j=1,3,4.
            \end{cases}
        \end{equation}
    \end{enumerate}
\end{lem}

\begin{proof}
    \smallskip\noindent\emph{(1) Cofactor identity.}
    By \eqref{eq:star-normalization},
    \[
        \bigl(\star(\bv_{j_1}\wedge\bv_{j_2}\wedge\bv_{j_3})\bigr)^T\bv_k
        =(-1)^{4-j}\det\bV\,\delta_{jk},\qquad k=1,\dots,4.
    \]
    Biorthogonality \eqref{eq:diag-A-infty} gives \eqref{eq:star-cofactor};
    other orderings follow by antisymmetry.

We use the left eigenvectors $\bpi_j$ and their normalizations
$\bw_j$ from Section~\ref{sec:asymptotic-matrix}.
    Differentiating the characteristic polynomial and using
    $d_\lambda(\mu_j)=0$ gives
    \begin{equation}\label{eq:Dj-rearranged}
        \bpi_j^T\bv_j=\frac{c^2-K}{\mu_j}\,\partial_\mu d_\lambda(\mu_j)
        =\frac{c^2-K}{\mu_j}\prod_{k\ne j}(\mu_j-\mu_k).
    \end{equation}
    At $\lambda=0$, the quotients are understood by continuous extension.

    \smallskip\noindent\emph{(2) Near $\lambda=0$.}
    For $j=1,4$, Lemma~\ref{lem:roots_d_minus_free}(1) and
    \eqref{eq:Dj-rearranged} give
    \[
        \bpi_j^T\bv_j=2(c^2-K-1)(1+O(\gamma')),\qquad
        \bpi_3^T\bv_3=-2V\epsilon(1+O(\gamma')).
    \]
    For $j=2$, substituting the expansion from
    Lemma~\ref{lem:roots_d_plus_free}(1) into the pairing gives
    $\bpi_2^T\bv_2=2V(c+V)(1+O(\epsilon^3))$.
    The same root estimates give the following numerators:
    \[
        \begin{aligned}
            \bpi_j&=\pb{-1+O(\epsilon),O(\epsilon),1,
                (-1)^j\mu_*(1+O(\gamma'))}^T,\quad j=1,4,\\
            \bpi_2&=\pb{cV+K,-(c+V),1,\frac{\lambda}{c+V}}^T
                +O(\epsilon^3),\\
            \bpi_3&=\pb{c\epsilon-c^2+K,-\epsilon,1,\frac{\lambda}{\epsilon}}^T
                +\pb{O(\epsilon),O(\epsilon),0,O(\epsilon^{1/2})}^T.
        \end{aligned}
    \]
    Division by these pairings gives \eqref{eq:dual-low}. At $\lambda=0$, direct substitution gives
    the displayed leading vectors exactly. Their norm bounds follow from
    the third components. The bounds for the Hodge duals of the triple wedge products follow from the
    cofactor identity and Lemma~\ref{lem:detV-asymp}(1).

    \smallskip\noindent\emph{(3) Bounded frequencies.}
    Lemmas~\ref{lem:roots_d_plus_free}--\ref{lem:roots_bounded_free}
    and \eqref{eq:Dj-rearranged} give
    \[
        |\bpi_2^T\bv_2|\asymp1,\qquad
        |\bpi_j^T\bv_j|\asymp|\lambda|^{2/3}, \quad j=1,3,4.
    \]
    The numerator formula gives
    \[
        \begin{aligned}
            \bpi_2&=\pb{O(1),O(1),1,\mu_2}^T,
                \qquad |\mu_2|\asymp|\lambda|,\\
            \bpi_j&=\pb{O(1),O(|\lambda|^{2/3}),1,\mu_j}^T,
                \quad |\mu_j|\asymp|\lambda|^{1/3},\quad j=1,3,4.
        \end{aligned}
    \]
    Since $(\bpi_j)_3=1$, division by these pairings gives the norm
    bounds in \eqref{eq:star-intermediate}. Moreover,
    $|(\bw_j)_2|\lesssim|\lambda|^{2/3}/|\lambda|^{2/3}=1$ for
    $j=1,3,4$. The determinant bound in Lemma~\ref{lem:detV-asymp}(2)
    and \eqref{eq:star-cofactor} prove \eqref{eq:star-intermediate-stars}.\qedhere
\end{proof}

\subsection{Variable-coefficient case}

We now estimate the eigenvalues $\hmu_j(x,\lambda)$ of the variable-coefficient matrix $\hA^\infty(x,\lambda)$ in \eqref{eq:tAinf-form}.
\begin{lem}\label{lem:tAinf-roots-high}\label{lem-asymp-roots-of-tAinf}\label{lem:roots-high-parameter}
    Let $\hmu_j(x,\lambda)$ be the characteristic roots of
    $\hA^\infty(x,\lambda)$. For sufficiently large $N$ and sufficiently
    small $\epsilon_0$ and $\tau$, the following estimates hold uniformly for
    $x\in\R$, $0<\epsilon\le\epsilon_0$, and $\lambda\in S_\tau$ with
    $|\lambda|\ge N$.
    \begin{enumerate}[left=0em]
    \item The roots are simple, smooth in $x$, and analytic in $\lambda$.
    They can be labeled so that
    \begin{equation}\label{eq:tAinf-roots-high}
        \begin{aligned}
        \hmu_j&=(-1)^j\pb{1-\frac1{2\lambda^2}}
                  \bpb{1+O(|\lambda|^{-3})},
                  &&j=1,4,\\
        \hmu_j&=\frac{\lambda}{c-u_c(x)+(-1)^j\sqrt K}
                  \bpb{1+O(|\lambda|^{-2})},
                  &&j=2,3.
        \end{aligned}
    \end{equation}
    In particular,
    \begin{equation}\label{eq:tAinf-s14-factors}
        1-\hmu_j^2=\lambda^{-2}\bpb{1+O(|\lambda|^{-1})},\qquad j=1,4.
    \end{equation}
    \item For $\lambda=\upsilon+i\xi$, the real parts satisfy
    \begin{equation}\label{eq:high-strip-exponential-gaps}
        \Re(\hmu_k-\hmu_1)\ge\tfrac12, \quad k=2,3,4,\qquad
        \Re(\hmu_4-\hmu_k)\ge\tfrac12, \quad k=1,2,3.
    \end{equation}
    For $j=2,3$,
    \begin{equation}\label{eq:high-strip-center-signs}
        \sgn\Re\hmu_j(x,\lambda)=\sgn\upsilon,\qquad
        |\Re\hmu_j(x,\lambda)|\asymp|\upsilon|.
    \end{equation}
    We also have $|\Re(\hmu_3-\hmu_2)|\lesssim|\upsilon|$,
    with $\Re\hmu_2<\Re\hmu_3$ for $\upsilon>0$ and the reverse
    inequality for $\upsilon<0$. The same real-part estimates hold
    for $\mu_j$.
    \item For every $m,n\in\N$,
    \begin{equation}\label{eq:high-mu1-localization}
        |\partial_\lambda^m\partial_x^n(\hmu_j(x,\lambda)-\mu_j(\lambda))|
        \lesssim_{m,n}\epsilon^{1+n/2}e^{-C_*\epsilon^{1/2}|x|}
        \begin{cases}
            |\lambda|^{-3-m},&j=1,4,\\
            |\lambda|^{1-m},&j=2,3.
        \end{cases}
    \end{equation}
    \end{enumerate}
\end{lem}
\begin{proof}
By~\eqref{eq:char-poly-tAinf},
    \begin{equation}\label{eq:char-eq-of-tAinf}
        J\widehat d_{x,\lambda}(\hmu)=\widehat d(\hmu)+1,
        \qquad
        \widehat d(\hmu):=(\hmu^2-1)
        \bb{(\lambda-(c-u_c(x))\hmu)^2-K\hmu^2+1}.
    \end{equation}
    The four zeros of $\widehat d$ are
    \[
        \hmu_1^{(0)}:=-1,\qquad \hmu_4^{(0)}:=1,\qquad
        \hmu_j^{(0)}
        :=\frac{(c-u_c(x))\lambda-(-1)^j\sqrt{K\lambda^2-J}}{J},
        \quad j=2,3.
    \]
    The square root is chosen so that
    $\sqrt{K\lambda^2-J}/\lambda\to\sqrt K$ as $|\lambda|\to\infty$.
    The approximate roots satisfy
    \[
        |\hmu_j^{(0)}|\asymp|\lambda|,\qquad
        |\hmu_3^{(0)}-\hmu_2^{(0)}|\asymp|\lambda|,\qquad
        |\hmu_j^{(0)}-\hmu_k^{(0)}|\asymp|\lambda|,
        \quad j=2,3;\ k=1,4.
    \]
    Direct differentiation gives
    \[
        |\widehat d'(\hmu_j^{(0)})|
        \asymp
        \begin{cases}
            |\lambda|^2,&j=1,4,\\
            |\lambda|^3,&j=2,3,
        \end{cases}
        \qquad
        |\widehat d''(\hmu)|\lesssim|\lambda|^2
    \]
    on the corresponding disks of radii $M|\lambda|^{-2}$ and
    $M|\lambda|^{-3}$. On their boundaries, Taylor's formula gives
    $|\widehat d(\hmu)|\ge c_1M-CM^2|\lambda|^{-2}>1$
    after first choosing $M$ and then $N$ sufficiently large.
    Rouch\'e's theorem gives exactly one simple root in each disk:
    \[
        \hmu_j-\hmu_j^{(0)}
        =
        \begin{cases}
            O(|\lambda|^{-2}),&j=1,4,\\
            O(|\lambda|^{-3}),&j=2,3.
        \end{cases}
    \]

    For $j=1,4$, the characteristic equation gives
    \[
        1-\hmu_j^2
        =\frac1{(\lambda-(c-u_c(x))\hmu_j)^2-K\hmu_j^2+1}
        =\lambda^{-2}\bpb{1+O(|\lambda|^{-1})}.
    \]
    This proves \eqref{eq:tAinf-s14-factors} and, after division by
    $\hmu_j+(-1)^j$, the first line of \eqref{eq:tAinf-roots-high}.
    For $j=2,3$, expansion of
    $\sqrt{K\lambda^2-J}=\sqrt K\lambda\bpb{1+O(|\lambda|^{-2})}$
    gives the second line of \eqref{eq:tAinf-roots-high}.
    The derivative estimates above also imply
    \begin{equation}\label{eq:tAinf-char-derivative}
        |\partial_\mu\widehat d_{x,\lambda}(\hmu_j)|
        \asymp
        \begin{cases}
            |\lambda|^2,&j=1,4,\\
            |\lambda|^3,&j=2,3.
        \end{cases}
    \end{equation}

    By \eqref{eq:char-poly-tAinf},
    \[
    \begin{aligned}
    \lambda^{-2}J\widehat d_{x,\lambda}(\mu)
      &=(\mu^2-1)(1-2(c-u_c)\mu/\lambda+J\mu^2/\lambda^2)
          +\mu^2/\lambda^2,\\
    \lambda^{-4}J\widehat d_{x,\lambda}(\lambda\mu)
      &=(\mu^2-\lambda^{-2})(1-2(c-u_c)\mu+J\mu^2)
          +\mu^2/\lambda^2.
    \end{aligned}
    \]
    At $\lambda^{-1}=0$ the roots $\pm1$ in the first equation and
    $(c-u_c\pm\sqrt K)^{-1}$ in the second are simple.
    By the implicit function theorem, $\hmu_1,\hmu_4$ are smooth in
    $(u_c,\lambda^{-1})$ and $\hmu_2/\lambda,\hmu_3/\lambda$ are smooth in
    $(u_c,\lambda^{-2})$, with bounded derivatives of every order.
    The roots are analytic in $\lambda$ for $|\lambda|$ large.
    For $\lambda=i\xi$, reflection and uniqueness in the disks for
    $j=2,3$ give
    \begin{equation}\label{eq:tAinf-center-axis}
        \widehat d_{x,i\xi}(-\overline{\hmu})
        =\overline{\widehat d_{x,i\xi}(\hmu)},
        \qquad
        \hmu_j(x,i\xi)\in i\R,\quad j=2,3.
    \end{equation}
    By \eqref{eq:tAinf-roots-high}, $-\Re\hmu_1,\Re\hmu_4\ge3/4$
    for large $N$, and $\Re\hmu_j=O(|\upsilon|+|\lambda|^{-1})$ for
    $j=2,3$. Increasing $N$ and decreasing $\tau$ give
    \eqref{eq:high-strip-exponential-gaps}.

    For $j=2,3$, the chain rule gives
    \[
        \partial_\lambda\hmu_j
        =\frac{\hmu_j}{\lambda}+\lambda\partial_\lambda
           \left(\frac{\hmu_j}{\lambda}\right)
        =(c-u_c+(-1)^j\sqrt K)^{-1}+O(|\lambda|^{-2}).
    \]
    Using \eqref{eq:tAinf-center-axis} and integrating from $i\xi$ to
    $\lambda$ gives
    \[
        \Re\hmu_j(x,\lambda)
        =\upsilon\left[(c-u_c+(-1)^j\sqrt K)^{-1}
                       +O(|\lambda|^{-2})\right],\qquad j=2,3.
    \]
    The leading coefficients are positive and their difference
    (index $3$ minus index $2$) is $2\sqrt K/J$. This gives
    \eqref{eq:high-strip-center-signs} and the center-root comparison.
    These estimates pass to the limit at spatial infinity.

    For $j=1,4$, the terms through order $\lambda^{-2}$ in
    \eqref{eq:tAinf-roots-high} are independent of $u_c$.
    Thus $\partial_{u_c}^p\hmu_j$ vanishes to order at least three in
    $\lambda^{-1}$ for $p\ge1$. Differentiating in $\lambda$ gives,
    for $m\in\N$ and $p\ge1$,
    \begin{equation}\label{eq:tAinf-parameter-derivatives}
        |\partial_\lambda^m\partial_{u_c}^p\hmu_j(x,\lambda)|
        \lesssim_{m,p}
        \begin{cases}
            |\lambda|^{-3-m},&j=1,4,\\
            |\lambda|^{1-m},&j=2,3.
        \end{cases}
    \end{equation}
    For $u_c=0$ and $N\le|\xi|\le2N$,
    $\hmu_j(x,i\xi)=\mu_j(i\xi)$, $j=2,3$.
    The signs $\Re\hmu_1<0<\Re\hmu_4$ fix the remaining labels,
    which uniqueness preserves on $S_\tau^+\cup S_\tau^-$.
    Integrating \eqref{eq:tAinf-parameter-derivatives} in $u_c$ for $n=0$
    and applying the chain rule for $n\ge1$ gives
    \eqref{eq:high-mu1-localization} by \eqref{eq:localized-solitary-wave}.
\end{proof}

\begin{samepage}
\begin{cor}
    Let $x\in\R$ and $\lambda\in S_\tau$ with $|\lambda|\ge N$.\label{cor:high-root-reflection}
    \begin{enumerate}[left=0em]
        \item[(1)] \emph{Dispersion relations.} Choose the square root with positive
        real part in \eqref{eq:tAinf-dispersion}. Then
        \[
            \widehat d_x^+(\hmu_2(x,\lambda))=\lambda,\qquad
            \widehat d_x^-(\hmu_j(x,\lambda))=\lambda,\quad j=1,3,4.
        \]
        The equations $\widehat d_x^+(\hmu)=\lambda$ and
        $\widehat d_x^-(\hmu)=\lambda$ have no common root.

        \item[(2)] \emph{Reflection symmetry.} With $\iota$ as in
        Corollary~\ref{cor:root-reflection}(2), for $j=1,\ldots,4$,
        \[
            \hmu_j(-x,-\lambda)=\hmu_j(x,-\lambda)=-\hmu_{\iota(j)}(x,\lambda),
            \qquad
            \hmu_j(x,\overline\lambda)=\overline{\hmu_j(x,\lambda)}.
        \]
        In particular, on the imaginary axis,
        \[
            \hmu_4(x,i\xi)=-\overline{\hmu_1(x,i\xi)},\qquad
            \hmu_2(x,i\xi),\,\hmu_3(x,i\xi)\in i\R.
        \]
        With the normalizations in \eqref{eq:tAinf-hybrid-basis}
        and \eqref{eq:tAinf-hybrid-duals},
        \[
            \widehat{\bv}_j(-x,-\lambda)=D_{3,1}\widehat{\bv}_{\iota(j)}(x,\lambda),
            \qquad
            \widehat{\bw}_j(-x,-\lambda)=D_{3,1}\widehat{\bw}_{\iota(j)}(x,\lambda).
        \]
        The same identities hold at spatial infinity for $\mu_j$,
        $\widehat{\bv}_j^\infty$, and $\widehat{\bw}_j^\infty$.
    \end{enumerate}
\end{cor}
\end{samepage}

\begin{figure}[H]
  \centering
  \includegraphics[trim=3pt 3pt 3pt 3pt]{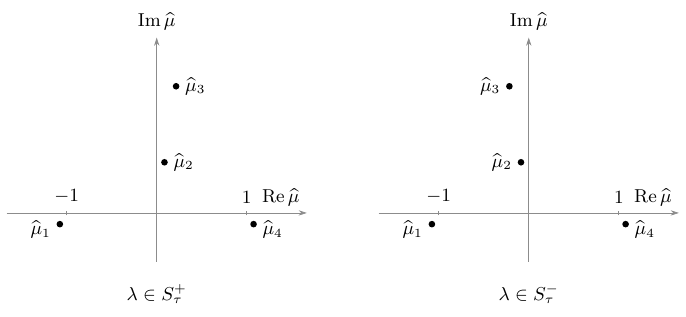}
  \caption{Distribution of the characteristic roots at high frequencies.}
  \label{fig:high-characteristic-roots}
\end{figure}

Figure~\ref{fig:high-characteristic-roots} shows the roots $\hmu_j(x,\lambda)$
for $\lambda=\pm\upsilon+i\xi$ with $0<\upsilon<\tau$ and $\xi\ge N$.

We next estimate the eigenvector basis and its dual defined in
\eqref{eq:tAinf-hybrid-basis}--\eqref{eq:tAinf-hybrid-dual-definition}.

\begin{lem}\label{lem:tAinf-eigenvectors-high}
    Under the hypotheses of Lemma~\ref{lem:tAinf-roots-high}, the
    vectors in~\eqref{eq:tAinf-hybrid-basis} satisfy, componentwise,
    \begin{equation}\label{eq:tAinf-eigenvectors-high}
        \begin{aligned}
        \widehat{\bv}_1
        &=\pb{1-\hmu_1^2,\frac1{\rho_c\lambda}+O(|\lambda|^{-2}),
                    1,-1+O(|\lambda|^{-2})}^T,\\
        \widehat{\bv}_4
        &=\pb{1-\hmu_4^2,-\frac1{\rho_c\lambda}+O(|\lambda|^{-2}),
                    1,1+O(|\lambda|^{-2})}^T,\\
        \widehat{\bv}_2
        &=\pb{1,-\frac{\sqrt K}{\rho_c}+O(|\lambda|^{-2}),
                    O(|\lambda|^{-2}),O(|\lambda|^{-1})}^T,\\
        \widehat{\bv}_3
        &=\pb{1,\frac{\sqrt K}{\rho_c}+O(|\lambda|^{-2}),
                    O(|\lambda|^{-2}),O(|\lambda|^{-1})}^T.
        \end{aligned}
    \end{equation}
    In particular, $\|\widehat{\bV}\|\lesssim1$. With $\widehat{\bV}^\infty$
    from~\eqref{eq:tAinf-basis-limits}, one has
    \begin{equation}\label{eq:tAinf-Vhat-localization}
        \left\|\partial_x^n
          \pb{\widehat{\bV}(x,\lambda)-\widehat{\bV}^\infty(\lambda)}
        \right\|
        \lesssim_n\epsilon^{1+n/2}e^{-C_*\epsilon^{1/2}|x|},
        \qquad n\ge0.
    \end{equation}
\end{lem}

\begin{proof}
    For $j=1,4$, substitute \eqref{eq:tAinf-roots-high} into the common formula
    \eqref{eq:tAinf-hybrid-basis}. The second components of $\widehat{\bv}_1$ and $\widehat{\bv}_4$ satisfy
    \begin{equation*}
        \frac{1-\hmu_j^2}{\rho_c}
            \pb{c-u_c-\frac{\lambda}{\hmu_j}}
            =\frac{(-1)^{j+1}}{\rho_c\lambda}
                +O(|\lambda|^{-2}),\qquad j=1,4.
    \end{equation*}
    For $j=2,3$, the same substitution gives
    \begin{equation*}
        \begin{aligned}
        \frac{\lambda}{\hmu_j}
            &=c-u_c+(-1)^j\sqrt K+O(|\lambda|^{-2}),\\
        \frac1{1-\hmu_j^2}
            &=-\frac{(c-u_c+(-1)^j\sqrt K)^2}{\lambda^2}
                +O(|\lambda|^{-4}),\\
        \frac{\hmu_j}{1-\hmu_j^2}
            &=-\frac{c-u_c+(-1)^j\sqrt K}{\lambda}
                +O(|\lambda|^{-3}).
        \end{aligned}
    \end{equation*}
    This proves \eqref{eq:tAinf-eigenvectors-high}.
    The formula \eqref{eq:tAinf-hybrid-basis} and
    \eqref{eq:tAinf-parameter-derivatives} give uniform bounds for all
    derivatives in $u_c$ and $\rho_c$, with $c-u_c(x),\rho_c(x)\asymp1$.
    Comparison with $(u_c,\rho_c)=(0,1)$ and the chain rule, using
    \eqref{eq:localized-solitary-wave}, prove
    \eqref{eq:tAinf-Vhat-localization}.\qedhere
\end{proof}

\begin{lem}\label{lem:tAinf-duals-high}
    Under the same hypotheses, the dual vectors defined
    in~\eqref{eq:tAinf-hybrid-duals} satisfy
    \begin{equation}\label{eq:tAinf-duals-high}
        \begin{aligned}
        \widehat{\bw}_1
            &=\pb{0,0,\tfrac12,-\tfrac12}^T+O(|\lambda|^{-1}),\\
        \widehat{\bw}_4
            &=\pb{0,0,\tfrac12,\tfrac12}^T+O(|\lambda|^{-1}),\\
        \widehat{\bw}_2
            &=\pb{\tfrac12,-\tfrac{\rho_c}{2\sqrt K},0,0}^T
                +O(|\lambda|^{-1}),\\
        \widehat{\bw}_3
            &=\pb{\tfrac12,\tfrac{\rho_c}{2\sqrt K},0,0}^T
                +O(|\lambda|^{-1}).
        \end{aligned}
    \end{equation}
    In particular, $\|\widehat{\bW}\|\lesssim1$. With $\widehat{\bW}^\infty$
    from~\eqref{eq:tAinf-basis-limits}, one has
    \begin{equation}\label{eq:tAinf-What-localization}
        \left\|\partial_x^n
          \pb{\widehat{\bW}(x,\lambda)-\widehat{\bW}^\infty(\lambda)}
        \right\|
        \lesssim_n\epsilon^{1+n/2}e^{-C_*\epsilon^{1/2}|x|},
        \qquad n\ge0.
    \end{equation}
\end{lem}

\begin{proof}
    By \eqref{eq:tAinf-eigenvectors-high},
    \[
        \widehat{\bV}
        =\begin{pmatrix}
            0&1&1&0\\
            0&-\sqrt K/\rho_c&\sqrt K/\rho_c&0\\
            1&0&0&1\\
            -1&0&0&1
        \end{pmatrix}+O(|\lambda|^{-1}).
    \]
    The inverse of the leading matrix has the transposes of the
    leading vectors in \eqref{eq:tAinf-duals-high} as its rows.
    Both matrices are uniformly bounded, so the inverse perturbation
    formula gives \eqref{eq:tAinf-duals-high} and
    $\|\widehat{\bW}\|\lesssim1$ for sufficiently large $N$.

    Moreover, \eqref{eq:tAinf-dual-pairing},
    \eqref{eq:high-normalization-factors}, and the root estimates
    \eqref{eq:tAinf-s14-factors}, \eqref{eq:tAinf-char-derivative} give
    \[
        |\widehat{\bpi}_j^T\widehat{\bv}_j|\asymp
        \begin{cases}
            1,&j=1,4,\\
            |\lambda|^2,&j=2,3.
        \end{cases}
    \]
    Thus the explicit dual normalization is well defined.

    Since $\widehat{\bW}=(\widehat{\bV}^{-1})^T$,
    \[
        \widehat{\bW}-\widehat{\bW}^\infty
        =-\widehat{\bW}^\infty
          (\widehat{\bV}-\widehat{\bV}^\infty)^T\widehat{\bW}.
    \]
    The uniform bounds and \eqref{eq:tAinf-Vhat-localization} give
    \eqref{eq:tAinf-What-localization} for $n=0$.
    Differentiating $\widehat{\bV}^T\widehat{\bW}=I$ in $x$ and using
    \eqref{eq:tAinf-Vhat-localization}, we obtain \eqref{eq:tAinf-What-localization} for $n\ge1$ by induction on $n$.
\end{proof}

\begin{lem}\label{lem:tAinf-detV-high}
    Under the same hypotheses, the moving basis satisfies
    \begin{equation}\label{eq:tAinf-detV-root-gaps}
        \det\widehat{\bV}(x,\lambda)
        =\frac{J}{\rho_c\lambda s_2s_3}
          \prod_{1\le i<j\le4}(\hmu_j-\hmu_i)
    \end{equation}
    and
    \begin{equation}\label{eq:tAinf-detV-high}
        \det\widehat{\bV}
        =\frac{4\sqrt K}{\rho_c}\bpb{1+O(|\lambda|^{-1})},
        \qquad |\det\widehat{\bV}|\asymp1.
    \end{equation}
    If $j_1<j_2<j_3$ and
    $\{j_1,j_2,j_3,j\}=\{1,2,3,4\}$, then
    \begin{equation}\label{eq:tAinf-star-high}
        \star(\widehat{\bv}_{j_1}\wedge
              \widehat{\bv}_{j_2}\wedge\widehat{\bv}_{j_3})
        =(-1)^{4-j}\det\widehat{\bV}\,\widehat{\bw}_j.
    \end{equation}
    Each of these Hodge duals has norm $\asymp1$.
\end{lem}

\begin{proof}
    The calculation leading to \eqref{eq:detV-formula}, applied to
    \eqref{eq:tAinf-hybrid-basis}, with
    $\prod_j\hmu_j=-\lambda^2/J$ and $s_1=s_4=1$, gives
    \eqref{eq:tAinf-detV-root-gaps}.
    Direct substitution of \eqref{eq:tAinf-roots-high} gives
    \[
        \begin{aligned}
        \prod_{i<j}(\hmu_j-\hmu_i)
        &=(\hmu_4-\hmu_1)(\hmu_3-\hmu_2)
          \prod_{j=2,3}(\hmu_j-\hmu_1)(\hmu_4-\hmu_j)\\
        &=\frac{4\sqrt K\,\lambda^5}{J^3}
            \bpb{1+O(|\lambda|^{-1})},\qquad
        s_2s_3=\frac{\lambda^4}{J^2}
            \bpb{1+O(|\lambda|^{-2})}.
        \end{aligned}
    \]
    Substitution in \eqref{eq:tAinf-detV-root-gaps} gives
    \eqref{eq:tAinf-detV-high}.
    Identity~\eqref{eq:tAinf-star-high} follows from
    Lemma~\ref{lem:star-eigenvector-triples}(1), and the norm bounds from
    \eqref{eq:tAinf-duals-high} and~\eqref{eq:tAinf-detV-high}.
\end{proof}

\section{Jost solutions for bounded frequencies}\label{sec:jost-low}

In this section, we construct Jost solutions of \eqref{eq:1st-order-ODE} for
$\lambda\in S_{\tau, 2N}:=S_\tau\cap\{|\lambda|\leq 2N\}$. We use these solutions in the distorted Fourier representation in Section~\ref{sec:dft}.

The fundamental solutions of the constant-coefficient system $(\partial_x-A^\infty(\lambda))\by=0$ are $e^{\mu_j(\lambda)x}\bv_j(\lambda)$,
$1\le j\le4$. Therefore, for the variable-coefficient system \eqref{eq:1st-order-ODE} and $\lambda \in S_{\tau, 2N}$, we seek the \emph{exponential modes} for $j=1,4$ in the form
$\boldf_j(x,\lambda)=e^{\mu_j(\lambda)x}\boldm_j(x,\lambda)$
and the \emph{center modes} for $j=2,3$ in the form $\boldf_j^\pm=e^{\mu_jx}\boldm_j^\pm$. These Jost solutions satisfy the following asymptotic normalizations
\begin{equation}\label{eq:bounded-jost-normalizations}
\begin{aligned}
 \lim_{x\to+\infty}\boldm_1(x,\lambda)&=\bv_1(\lambda),\qquad 
 \lim_{x\to-\infty}\boldm_4(x,\lambda)=\bv_4(\lambda),\\
 \lim_{x\to\mp\infty}\boldm_j^\pm(x,\lambda)&=\pm\lambda\bv_j(\lambda),
       \qquad j=2,3 .
\end{aligned}
\end{equation}
These distorted factors $\boldm_j$ associated with $\mu_j$ satisfy
\begin{equation}\label{eq:equations-distorted-factor}
    \partial_x\boldm
    =\bV(\bmu-\mu_j\operatorname{Id})\bW^T\boldm+Q\boldm .
\end{equation}
We extend the Volterra construction in \cite{BCM2026} to all of $S_{\tau,2N}^{\pm}$ and give explicit quantitative estimates. These estimates yield new scattering relations that we use below.

\subsection{The exponential modes}\label{sec:jost-low-exponential}

In this subsection we focus on the exponential modes $\boldf_1$ and $\boldf_4$. Variation of constants for \eqref{eq:equations-distorted-factor} gives the Volterra equations
\begin{equation}\label{eq:Volterra_m_1}
    \boldm_1(x,\lambda)= \bv_1(\lambda)-
    \bV(\lambda)\int_x^{+\infty}
    e^{(\bmu-\mu_1\operatorname{Id})(x-y)}
    \bW(\lambda)^TQ(y,\lambda)\boldm_1(y,\lambda)\,dy,
\end{equation}
and
\begin{equation*}
    \boldm_4(x,\lambda)=\bv_4(\lambda)+\bV(\lambda)
    \int_{-\infty}^x e^{(\bmu-\mu_4\operatorname{Id})(x-y)}
    \bW(\lambda)^TQ(y,\lambda)\boldm_4(y,\lambda)\,dy.
\end{equation*}
For the first equation, set the integral kernel
\[
    \mathbf K_1(x,y,\lambda):=
    \bV(\lambda)e^{(\bmu(\lambda)-\mu_1(\lambda)\operatorname{Id})(x-y)}
    \bW(\lambda)^TQ(y,\lambda).
\]

\begin{lem}\label{lem:jost_m1_low}
    Let
    \begin{equation}\label{eq:Theta+}
        \Theta^+(x):=\epsilon^{1/2}
        \int_x^\infty e^{-C\epsilon^{1/2}|y|}\,dy .
    \end{equation}
    For $\lambda\in S_{\tau,2N}$ there exists a unique solution
    $\boldf_1=e^{\mu_1x}\boldm_1$ to \eqref{eq:1st-order-ODE}
    with $\lim\limits_{x\to+\infty}\boldm_1(x,\lambda)=\bv_1(\lambda)$. For each fixed $x$, this solution is analytic in $\lambda$. Moreover, for $m,n\in \N$ and $x\in\R$,
    \begin{equation}\label{eq:bound_m_1}
        \vb{\p_\lambda^m\p_x^n(\boldm_1(x,\lambda)-\bv_1(\lambda))}\lesssim_{m,n,N,\epsilon}\Theta^+(x).
    \end{equation}
\end{lem}
\begin{proof}
    
    We begin with the zeroth-order case $m=n=0$. Iterating \eqref{eq:Volterra_m_1} gives the Born series
    \[
        \boldm_1=\sum_{k=0}^{\infty}\bh_k,
        \qquad \bh_0:=\bv_1,
        \qquad
        \bh_{k+1}(x):=-\int_x^{\infty}
        \mathbf K_1(x,y,\lambda)\bh_k(y)\,dy.
    \]
    For $2\leq k\leq 4$ we have
    $\Re(\mu_k-\mu_1)\gtrsim \epsilon^{1/2}$. Thus all exponential factors in $\mathbf K_1$ have modulus at most one for $x\le y$.
    The bounds for $\bV,\bW$ and \eqref{eq:Q-bounds} give
    \begin{equation}\label{eq:kernel-bound}
      \|\mathbf K_1(x,y,\lambda)\|\lesssim_{N,\epsilon}
      e^{-C_*\epsilon^{1/2}|y|}.
    \end{equation}
    Thus, with some constant $C_{N,\epsilon}$,
    \[
        |\bh_k(x,\lambda)|\lesssim
        \frac{C_{N,\epsilon}^k}{k!}\Theta^+(x)^k.
    \]
    Since $\Theta^+(x)=O(1)$, the series converges uniformly, yields \eqref{eq:bound_m_1} for $m=n=0$, and defines a function analytic in $\lambda$. Iterating the homogeneous equation proves uniqueness.

    For $(m,n)=(0,1)$, set $\mathbf U := \p_x \boldm_1$. Differentiating \eqref{eq:Volterra_m_1} in $x$ and integrating by parts give the Volterra equation
    \begin{equation}\label{eq:Volterra_dx}
        \mathbf U(x,\lambda)
        = \mathbf{S}_1(x,\lambda) - \int_x^{\infty} \mathbf K_1(x,y,\lambda)\,\mathbf U(y,\lambda)\,dy,
    \end{equation}
    where the source term is given by
    \begin{equation*}
        \mathbf{S}_1(x,\lambda):= -\bV(\lambda)\!
        \int_x^{\infty}e^{(\bmu(\lambda)-\mu_1(\lambda)\operatorname{Id})(x-y)}
        \bW(\lambda)^T\p_yQ(y,\lambda)\boldm_1(y,\lambda)\,dy .
    \end{equation*}
    Using the bounds on $\bV$, $\bW$, and $\boldm_1$ and the exponential decay of $\p_yQ$, we obtain
    \begin{equation}\label{eq:source-bound-S}
        |\mathbf{S}_1(x,\lambda)|\lesssim_{N, \epsilon} \Theta^+(x).
    \end{equation}
    By \eqref{eq:kernel-bound} and \eqref{eq:source-bound-S}, iterating \eqref{eq:Volterra_dx} as above proves \eqref{eq:bound_m_1} for $(m,n)=(0,1)$.

    For $(m,n)=(1,0)$, set $\mathbf{U}:=\p_\lambda(\boldm_1-\bv_1)$.  Differentiating \eqref{eq:Volterra_m_1} in $\lambda$ gives
    \begin{equation}\label{eq:Volterra_dlambda}
        \mathbf{U}(x,\lambda)
        = \mathbf{S}_2(x,\lambda) - \int_x^{\infty} \mathbf K_1(x,y,\lambda)\,\mathbf{U}(y,\lambda)\,dy,
    \end{equation}
    where the source term is
    \begin{equation*}
        \mathbf{S}_2(x,\lambda):=-\int_x^{\infty}
        \Bigl[(\p_\lambda\mathbf K_1)(x,y,\lambda)\,\boldm_1(y,\lambda) +\mathbf K_1(x,y,\lambda)\,\p_\lambda\bv_1(\lambda)\Bigr]dy.
    \end{equation*}
    Lemma \ref{lem:drerivative-bounds} and the zeroth-order estimate for $\boldm_1$ yield
    \begin{equation}\label{eq:source-bound-R}
        \|\mathbf{S}_2(x,\lambda)\|\lesssim_{N,\epsilon}\Theta^+(x).
    \end{equation}
    In $\p_\lambda \mathbf K_1$, the factor $|x-y|$ produced by $\p_\lambda (e^{(\mu_j-\mu_1)(x-y)})$ for $j\geq 2$ is absorbed by the exponential decay for $x\le y$.  Moreover, $\p_\lambda Q=-Q_1^\infty$ has the same spatial decay as $Q$. Hence,
    \[
        \|\mathbf K_1(x,y,\lambda)\|+\|(\p_\lambda\mathbf K_1)(x,y,\lambda)\|\lesssim_{N,\epsilon} e^{-C_*\epsilon^{\frac12}|y|}.
    \]
    By \eqref{eq:source-bound-R} and the preceding kernel bound, iterating \eqref{eq:Volterra_dlambda} as above proves \eqref{eq:bound_m_1} for $m=1$ and $n=0$.

    Finally, for arbitrary $m,n\in\N$, we differentiate the Volterra equation repeatedly. Induction on $m+n$ gives the same integral kernel form at every step, as we have shown above: spatial derivatives of $Q$ retain its exponential decay; the additional $|x-y|$ weights from spectral derivatives are absorbed by the exponential decay. Every new source term is consequently bounded by $\Theta^+(x)$. Then the desired bounds follow by iterating the Volterra equations.
\end{proof}

For $j=4$, the same argument applies with the direction of integration reversed.

\begin{lem}\label{lem:jost_m4_low}
    Let
    \begin{equation}\label{eq:Theta-}
        \Theta^-(x):=\epsilon^{1/2}
        \int_{-\infty}^x e^{-C\epsilon^{1/2}|y|}\,dy .
    \end{equation}
    For $\lambda\in S_{\tau,2N}$ there exists a unique solution $\boldf_4=e^{\mu_4x}\boldm_4$
    of \eqref{eq:1st-order-ODE} with $\lim\limits_{x\to-\infty}\boldm_4(x,\lambda)=\bv_4(\lambda)$. For each fixed $x$, this solution is analytic in $\lambda$. Moreover, for $m,n\in\N$ and $x\in\R$,
    \begin{equation}\label{eq:bound_m_4}
        \vb{\p_\lambda^m\p_x^n(\boldm_4(x,\lambda)-\bv_4(\lambda))}\lesssim_{m,n,N,\epsilon}\Theta^-(x).
    \end{equation}
\end{lem}

We next derive the scattering relations for the exponential modes.

\begin{lem}\label{lem:Reflection_scattering_exponential_modes}
For $x\in\R$ and $\lambda\in S_{\tau,2N}$, we have the identity
\begin{equation}\label{eq:reflection_exponential_modes}
  \boldf_4(x,\lambda)=D_{3,1}\boldf_1(-x,-\lambda),
  \qquad
  \boldm_4(x,\lambda)=D_{3,1}\boldm_1(-x,-\lambda).
\end{equation}
Moreover, for all $m,n\in\N$, $x\in\R$, and $\lambda\in S_{\tau,2N}$,
\begin{equation}\label{eq:asymp_bf_1+_-infty}
\begin{aligned}
 \big|\p_x^n\p_\lambda^m
    \big(\boldm_1(x,\lambda)-D(\lambda)\bv_1(\lambda)\big)\big|
 &\lesssim_{m,n,N,\epsilon}\Theta^-(x),\\
 \big|\p_x^n\p_\lambda^m
    \big(\boldm_4(x,\lambda)-D(-\lambda)\bv_4(\lambda)\big)\big|
 &\lesssim_{m,n,N,\epsilon}\Theta^+(x).
\end{aligned}
\end{equation}
\end{lem}

\begin{proof}
By Lemma~\ref{lem:symmetry-A}, $D_{3,1}\boldf_1(-x,-\lambda)$ is still a solution. Comparing the asymptotic behavior of the two solutions gives \eqref{eq:reflection_exponential_modes} by uniqueness of the normalized Jost solutions. Note that for $\tau \ll \epsilon^2$ the Evans function $D(\lambda)$ is well-defined on $S_\tau$. We focus on $\boldf_1$ and $x\le0$. For $k=2,3,4$, the uniform gap
$\Re(\mu_k-\mu_1)\gtrsim\epsilon^{1/2}$ in \eqref{eq:Volterra_m_1},
together with \eqref{eq:Q-bounds} and \eqref{eq:bound_m_1},
gives $\bw_k^T\boldm_1=O(\Theta^-(x))$ by exponential convolution. For the $\bw_1$ component, since $\boldf_1=\by^+$ in \eqref{eq:asymp-of-y+} by endpoint uniqueness, the Evans pairing \eqref{eq:def-of-evans} and the normalization \eqref{eq:asymp-of-z-} give
$\bw_1^T\boldm_1\to D(\lambda)$ as $x\to-\infty$. Thus, from \eqref{eq:equations-distorted-factor}, we have
\[
 \bw_1^T\boldm_1(x)-D(\lambda)
 =\int_{-\infty}^x \bw_1^TQ(y,\lambda)\boldm_1(y)\,dy
 =O(\Theta^-(x)).
\]
This proves $\boldm_1-D(\lambda)\bv_1=O(\Theta^-(x))$ on $x\le0$. The derivative bounds follow from the same argument as in the proof of Lemma \ref{lem:jost_m1_low}. The estimate for $\boldm_4$ follows by
\eqref{eq:reflection_exponential_modes}.
\end{proof}

We can also establish the corresponding results for the adjoint solution $\bg_1(x,\lambda):=\bz^-(x,\lambda)$ in \eqref{eq:asymp-of-z-}. Set
\[
 \bg_4(x,\lambda):=D_{3,1}\bg_1(-x,-\lambda).
\]
By Lemma~\ref{lem:symmetry-A} and endpoint uniqueness, these are the
solutions of \eqref{eq:1st-order-ODE-transposed} normalized by
$e^{\mu_1x}\bg_1\to\bw_1$ at $-\infty$ and $e^{\mu_4x}\bg_4\to\bw_4$ at $+\infty$, respectively.

\begin{cor}\label{cor:strip-extreme-dual}
For $\lambda\in S_{\tau,2N}$, $x\in\R$ and $m,n\in\N$,
\begin{equation}\label{eq:strip-extreme-dual-endpoints}
\begin{aligned}
 \big|\p_x^n\p_\lambda^m(e^{\mu_1x}\bg_1-\bw_1)\big|
   &\lesssim_{m,n,N,\epsilon}\Theta^-(x),\\
 \big|\p_x^n\p_\lambda^m(e^{\mu_1x}\bg_1-D(\lambda)\bw_1)\big|
   &\lesssim_{m,n,N,\epsilon}\Theta^+(x).
\end{aligned}
\end{equation}
\end{cor}
\begin{proof}
Repeat the proof of Lemma \ref{lem:jost_m1_low} and Lemma \ref{lem:Reflection_scattering_exponential_modes}.
\end{proof}

The next lemma relates the exponential modes at $\lambda =0$ to the zero-frequency modes introduced in Section \ref{sec:zero-frequency-modes}.

\begin{lem}\label{lem:internal-f14}
There exist constants $\alpha\ne0$ and $\beta$ such that, for $j=1,4$,
\begin{subequations}
\begin{align}
 \boldf_j(x,0)&=(-1)^j\alpha\Xi_0(x),\label{eq:internal-mode_f+}\\
 \p_\lambda\boldf_j(x,0)&=(-1)^{j+1}\epsilon^{-3/2}\alpha\Xi_1(x)
                                      +\beta\Xi_0(x).\label{eq:internal-mode_partial_lambda_f+}
\end{align}
\end{subequations}
\end{lem}

\begin{proof}
    For $\lambda=0$, \eqref{eq:internal-mode_f+} follows immediately by comparing the asymptotics at $x=\pm\infty$ and using the reflection symmetry in Lemma \ref{lem:symmetry-A}. Differentiating \eqref{eq:1st-order-ODE} and inserting the identity \eqref{eq:Xi-chain} prove \eqref{eq:internal-mode_partial_lambda_f+}. See the details in \cite{BCM2026}, Lemma 10.5. 
\end{proof}

As a consequence, we can construct exponential modes normalized at the opposite ends. We use these growing solutions to construct the center modes in Section~\ref{sec:jost-low-center}.

\begin{cor}\label{lem:F-forward}
For $\lambda \in S_{\tau,2N}$, there are solutions
\begin{equation*}
 \bF_j(x,\lambda)=e^{\mu_j(\lambda)x}\bM_j(x,\lambda),\qquad j=1,4,
\end{equation*}
of \eqref{eq:1st-order-ODE}, with the asymptotic normalizations
\begin{equation*}
 \lim_{x\to-\infty}\bM_1(x,\lambda)=\bv_1(\lambda),\qquad
 \lim_{x\to+\infty}\bM_4(x,\lambda)=\bv_4(\lambda).
\end{equation*}
Moreover, for all $m,n\in\N$,
\begin{equation}\label{eq:M_j-asymp-bound}
\begin{aligned}
 |\p_\lambda^m\p_x^n(\bM_1-\bv_1)|&\le C_{m,n,N,\epsilon}e^{C\epsilon^{1/2}x},&&x\le0,\\
 |\p_\lambda^m\p_x^n(\bM_4-\bv_4)|&\le C_{m,n,N,\epsilon}e^{-C\epsilon^{1/2}x},&&x\ge0 .
\end{aligned}
\end{equation}
\end{cor}

\begin{proof}
We first take
\begin{equation}\label{eq:complementary-endpoint-quotients}
 \bF_1:=\frac{\boldf_1+e^{-2\beta\lambda/\alpha}\boldf_4}{D(\lambda)}, \qquad \bF_4:=\frac{\boldf_4+e^{2\beta\lambda/\alpha}\boldf_1}{D(-\lambda)}
       = e^{2\beta\lambda/\alpha}\frac{D(\lambda)}{D(-\lambda)}\bF_1 .
\end{equation}
By \eqref{eq:internal-mode_f+}--\eqref{eq:internal-mode_partial_lambda_f+}, $\bF_1$ and $\bF_4$ have analytic extensions through $\lambda=0$. Lemma \ref{lem:Reflection_scattering_exponential_modes} gives $\bF_4(x,\lambda)=D_{3,1}\bF_1(-x,-\lambda)$.
Away from $\lambda=0$, \eqref{eq:M_j-asymp-bound} follows directly from
\eqref{eq:complementary-endpoint-quotients} and the preceding estimates, in particular \eqref{eq:asymp_bf_1+_-infty}.
Since the singularity at $\lambda=0$ is removable, the same bounds hold
near zero by the maximum modulus principle.
\end{proof}

\subsection{The center modes}\label{sec:jost-low-center}

To construct the center modes for $j=2,3$ and $\lambda\in S_{\tau,2N}$, we first construct the preliminary modes $\check{\boldf}_j^+$ at $-\infty$ and then remove the $j=4$ term at $+\infty$, as in
\cite{Krieger-Schlag2006,Schlag2009} and \cite{BCM2026}. In particular, for $\lambda\in i[-2N,2N]$ the corrected center modes are bounded on $\R$.

\begin{lem}\label{lem:check-mj}
    Decrease $\tau$ if necessary. There exists $x_L=x_L(N,\epsilon)<0$ such that, for $j=2,3$ and $\lambda\in S_{\tau,2N}$,
    \eqref{eq:1st-order-ODE} has solutions
    $\check{\boldf}_j^+(x,\lambda)=e^{\mu_j(\lambda)x}\check{\boldm}_j^+(x,\lambda)$ analytic in $\lambda$ for each fixed $x$. The factors $\check{\boldm}_j^+$ satisfy $\lim\limits_{x\to-\infty}\check{\boldm}_j^+(x,\lambda)=\bv_j(\lambda)$ and
    \begin{equation}\label{eq:check_m_bound}
        \sup_{\lambda\in S_{\tau,2N}}
        \vv{\check{\boldm}_j^+(\cdot,\lambda)}_{L^\infty(-\infty,x_L]}
        \lesssim_N1.
    \end{equation}
    Moreover, for all $m,n\in\N$ and $x\le x_L$, uniformly in $\lambda$,
    \begin{equation}\label{eq:check_m_asymp}
        \vb{\p_\lambda^m\p_x^n(\check{\boldm}_j^+(x,\lambda)-\bv_j(\lambda))}
        \lesssim_{m,n,N,\epsilon}\Theta^-(x).
    \end{equation}
\end{lem}
\begin{proof}
    For $x\le x_L<0$, \eqref{eq:1st-order-ODE} is equivalent to the Volterra equation
    \begin{equation}\label{eq:Volterra_m_j}
        \begin{aligned}
        \check{\boldm}_j^+(x,\lambda)
        &=\bv_j(\lambda)+L_j \check{\boldm}_j^+(x,\lambda), \ \text{where}\\
        L_j f(x,\lambda) & :=\sum_{k=1}^{3}\bv_k(\lambda)\int_{-\infty}^{x}
            e^{(\mu_k-\mu_j)(x-y)}
            \bw_k^T(\lambda)Q(y,\lambda)f(y,\lambda)\,dy\\
        &\qquad-\bv_4(\lambda)\int_x^{x_L}
            e^{(\mu_4-\mu_j)(x-y)}
            \bw_4^T(\lambda)Q(y,\lambda)f(y,\lambda)\,dy.
        \end{aligned}
    \end{equation}

    We begin with the zeroth-order case $m=n=0$. Iterating that equation gives the Born series
    \[
        \check{\boldm}_j^+=\sum_{k=0}^{\infty}\bh_k,
        \qquad \bh_0:=\bv_j,
        \qquad \bh_{k+1}:=L_j\bh_k.
    \]
    Lemmas~\ref{lem:roots_d_minus_free} and~\ref{lem:roots_bounded_free} and compactness allow us, after decreasing $\tau$, to choose $C<\frac 14 C_*$ in \eqref{eq:Theta-} so that, on $S_{\tau,2N}$, $\Re(\mu_k-\mu_j)\le C\epsilon^{1/2}$ for $k\le3$ and $\Re(\mu_4-\mu_j)\ge 2C\epsilon^{1/2}$. We have, for the first three terms in $L_jh(x)$, 
    \[
    e^{\Re(\mu_k-\mu_j)(x-y)} e^{C_*\epsilon^{1/2}y} \lesssim_{N,\epsilon} e^{C_*\epsilon^{1/2}x}e^{-(C_*-C)\epsilon^{1/2}(x-y)}
    \]
    for $y\le x\leq 0$, and, for $k=4$, 
    \[
        e^{\Re(\mu_4-\mu_j)(x-y)}e^{C_*\epsilon^{1/2}y}
        \lesssim_{N,\epsilon} e^{2C\epsilon^{1/2}x}e^{(C_*-2C)\epsilon^{1/2}y}
    \]
    for $x\le y\le x_L$. Since $\Theta^-(x)\asymp e^{C\epsilon^{1/2}x}$ for $x\le0$, this choice of $C$ gives
    \begin{equation}\label{eq:Lj-bound}
        |L_jh(x)|\lesssim_{N,\epsilon}
        \Theta^-(x)\,\|h\|_{L^\infty(-\infty,x_L]},
        \qquad x\le x_L .
    \end{equation}
    Therefore we can choose $x_L$ sufficiently negative so that, uniformly in $\lambda$,
    \[
        \|L_jh\|_{L^\infty(-\infty,x_L]}\le\frac 12\|h\|_{L^\infty(-\infty,x_L]}.
    \]
    Then $\|\bh_k\|_{L^\infty}\le 2^{-k}\|\bv_j\|$, so the Born series converges uniformly, solves \eqref{eq:Volterra_m_j} and yields analyticity in $\lambda$.  
    Summing the bounds on $\bh_k$ proves \eqref{eq:check_m_bound}. Thus $\check{\boldm}_j^+-\bv_j=L_j\check{\boldm}_j^+$ and \eqref{eq:Lj-bound} give \eqref{eq:check_m_asymp} for $m=n=0$. By standard linear ODE theory, the solution on $(-\infty,x_L]$ extends uniquely to all of $\R$.

    For $(m,n)=(0,1)$, set $\mathbf{U}:=\p_x\check{\boldm}_j^+$. Differentiate \eqref{eq:Volterra_m_j} in $x$ and integrate by parts to obtain the equation
    \begin{equation}\label{eq:Volterra_dx_check}
        \mathbf{U}=\mathbf{S}_1+L_j(\mathbf{U}),
    \end{equation}
    with source term
    \begin{equation*}
        \begin{aligned}
        \mathbf{S}_1(x,\lambda):={}&
          \sum_{k=1}^{3}\bv_k(\lambda)\int_{-\infty}^{x}
            e^{(\mu_k-\mu_j)(x-y)}\bw_k^T(\lambda)\p_yQ(y,\lambda)\check{\boldm}_j^+(y,\lambda)\,dy\\
        &-\bv_4(\lambda)\int_{x}^{x_L}
            e^{(\mu_4-\mu_j)(x-y)}\bw_4^T(\lambda)\p_yQ(y,\lambda)\check{\boldm}_j^+(y,\lambda)\,dy\\
        &+\bv_4(\lambda)e^{(\mu_4-\mu_j)(x-x_L)}\bw_4^T(\lambda)Q(x_L,\lambda)\check{\boldm}_j^+(x_L,\lambda).
        \end{aligned}
    \end{equation*}
    Using the decay of $\p_yQ$ and the bounds on the gaps $\mu_k-\mu_j$ as before, we obtain
    \[
    |\mathbf{S}_1(x,\lambda)| \lesssim_{N,\epsilon}\Theta^-(x).
    \]
    Since $\mathbf{U}$ is bounded by \eqref{eq:equations-distorted-factor}, iterating as above gives $\|\mathbf{U}\|_{L^\infty}\le2\|\mathbf{S}_1\|_{L^\infty}$. Then \eqref{eq:Lj-bound} and \eqref{eq:Volterra_dx_check} prove
    \eqref{eq:check_m_asymp} for $(m,n)=(0,1)$.

    For $(m,n)=(1,0)$, set $\mathbf{U}:=\p_\lambda(\check{\boldm}_j^+-\bv_j)$. Differentiating \eqref{eq:Volterra_m_j} in~$\lambda$~gives
    \begin{equation}\label{eq:Volterra_dlambda_check}
        \mathbf{U}=\mathbf{S}_2+L_j(\mathbf{U}),\qquad
        \mathbf{S}_2:=(\p_\lambda L_j)\check{\boldm}_j^++L_j(\p_\lambda\bv_j).
    \end{equation}
    The derivatives $\p_\lambda \bV, \p_\lambda \bW$ are bounded by Lemma~\ref{lem:drerivative-bounds} and the formulas for $\bv_k,\bw_k$, while $\p_\lambda Q=-Q_1^\infty$ has the same exponential decay as $Q$. Differentiating $e^{(\mu_k-\mu_j)(x-y)}$ produces a weight $x-y$, which is absorbed by $e^{-(C_*-C)\epsilon^{1/2}(x-y)}$ for $1\leq k\leq 3$, and by $e^{C\epsilon^{1/2}x}e^{(C_*-C)\epsilon^{1/2}y}$ on $[x,x_L]$ for $k=4$. Thus $|\mathbf{S}_2(x,\lambda)| \lesssim_{N,\epsilon}\Theta^-(x)$, and iterating \eqref{eq:Volterra_dlambda_check} as above proves \eqref{eq:check_m_asymp} for $(m,n)=(1,0)$.

    Finally, for arbitrary $m,n\in\N$, we differentiate the Volterra equation repeatedly. Induction on $m+n$ gives the same integral kernel form at every step, as we have shown above: spatial derivatives of $Q$ retain its exponential decay; the additional $|x-y|$ weights from spectral derivatives are absorbed by the  exponential decay. Every new source term is consequently bounded by $\Theta^-(x)$ on $(-\infty,x_L]$. Then the desired bounds follow by iterating the Volterra equations.
\end{proof}

For $\lambda\in S_{\tau,2N}$ and $j=2,3$, Lemma~\ref{lem:symmetry-A}
and Corollary~\ref{cor:root-reflection}(2) give the reflected modes
\[
 \begin{aligned}
 \check{\boldf}_j^-(x,\lambda)&:=D_{3,1}\check{\boldf}_j^+(-x,-\lambda)
 =e^{\mu_j(\lambda)x}\check{\boldm}_j^-(x,\lambda),\\
 \check{\boldm}_j^-(x,\lambda)&:=D_{3,1}\check{\boldm}_j^+(-x,-\lambda).
 \end{aligned}
\]
\begin{cor}\label{lem:check_center_f_j-}
For $j=2,3$, $\check{\boldf}_j^-$ solves \eqref{eq:1st-order-ODE} and is
analytic in $\lambda\in S_{\tau,2N}$, with
\[
 \lim_{x\to+\infty}\check{\boldm}_j^-(x,\lambda)=\bv_j(\lambda).
\]
For all $m,n\in\N$,
 \begin{equation}\label{eq:check_m_j-asymp_bound} 
 |\p_\lambda^m\p_x^n(\check{\boldm}_j^- -\bv_j)|\le C_{m,n,N,\epsilon}e^{-C\epsilon^{1/2}x}, \qquad x\ge0 . 
 \end{equation}
\end{cor}

\begin{rem}
Both $\check{\boldf}_j^+$ and the corrected modes $\boldf_j^+$ introduced below can be defined on $S_\tau$ and normalized at $x=-\infty$. However, when $\Re\lambda<0$, these center modes grow exponentially as $x\to-\infty$ rather than scatter there. We therefore retain the superscript $+$ and, for $\Re\lambda<0$, use their counterparts $\check{\boldf}_j^-$ of Corollary~\ref{lem:check_center_f_j-} and $\boldf_j^-$ of \eqref{Jost-Re<=0}, with the latter entering the resolvent basis.
See Section~\ref{sec:dft-resolvent}.
\end{rem}

We use the following connection formulas to correct the preliminary factors $\check{\boldm}^\pm$, which may grow exponentially as $x\to\pm\infty$.

\begin{lem}\label{lem:connection-coefficients-low}
For $\lambda\in S_{\tau,2N}$, there exist unique analytic coefficients $c_{jk}=c_{jk}(\lambda)\in \C$ for $j=2,3$ and $1\leq k\leq 4$ such that 
\begin{align}
 \check{\boldf}_j^+
  &=c_{j1}\boldf_1 +\sum_{k=2}^3c_{jk}\check{\boldf}_k^-+c_{j4}\bF_4,\qquad j=2,3,\label{eq:connection-check-fj}\\
 \boldf_4
  &=-e^{2\beta\lambda/\alpha}\boldf_1 +D(-\lambda)\bF_4.\label{eq:connection-f4-low}
\end{align}
Moreover, $c_{j4}(0)=0$ for $j=2,3$. Hence, for $j=2,3$, the functions
\begin{equation}\label{eq:kappa-j-def}
 \kappa_j(\lambda):=\frac{\lambda c_{j4}(\lambda)}{D(-\lambda)}
\end{equation}
are analytic through $\lambda=0$, and for every $m\ge0$,
\begin{equation}\label{eq:connection-uniform-bound}
 \sup_{j,k} \sup_{\lambda\in S_{\tau,2N}}
 \big(|\p_\lambda^m c_{jk}(\lambda)|
       +|\p_\lambda^m\kappa_j(\lambda)|\big)
       \lesssim_{m,N,\epsilon} 1.
\end{equation}
\end{lem}
\begin{proof}
The existence, uniqueness and analyticity of $c_{jk}$ are standard since $\{\boldf_1, \check{\boldf}_2^-,\check{\boldf}_3^-,\bF_4\}$ forms a basis. Equation \eqref{eq:connection-f4-low} follows from
\eqref{eq:complementary-endpoint-quotients}. To prove $c_{j4}(0)=0$, we use the identity
\begin{equation*}
 c_{j4}(\lambda)=\bg_4(x,\lambda)^T\; \check{\boldf}_j^+(x,\lambda),
       \qquad j=2,3,\ x\in\R.
\end{equation*}
See \cite[Lemma~10.8]{BCM2026} for details.
By Proposition~\ref{prop-evans-zero}, $\lambda=0$ is removable for $\kappa_j$ and $\kappa_j(0)=2c_{j4}'(0)/D''(0)$. Analyticity gives \eqref{eq:connection-uniform-bound}, uniformly in $\lambda$.
\end{proof}

We use the connection formulas to derive global bounds for the corrected center modes. Write $x_+:=\max\{x,0\}$ and $x_-:=\min\{x,0\}$.

\begin{lem}\label{lem:Jost-j-plus}
For $\lambda\in S_{\tau,2N}^+$ and $j=2,3$, define the corrected center modes
\begin{equation}\label{eq:Jost-j-plus}
    \boldf_j^+(x,\lambda)
      :=\lambda\check{\boldf}_j^+(x,\lambda)
        -\kappa_j(\lambda)\boldf_4(x,\lambda),
    \qquad
    \boldm_j^+(x,\lambda):=e^{-\mu_j(\lambda)x}\boldf_j^+(x,\lambda).
\end{equation}
Then $\boldf_j^+$ lies in
    $\operatorname{span}\{\boldf_1,
      \check{\boldf}_2^-,\check{\boldf}_3^-\}$, solves \eqref{eq:1st-order-ODE}, and is analytic in $\lambda$. The corresponding factor $\boldm_j^+$ satisfies
\begin{equation}\label{eq:corrected-mj-formula}
    \boldm_j^+
      =\lambda\check{\boldm}_j^+
       -\kappa_j e^{(\mu_4-\mu_j)x}\boldm_4,
    \qquad
    \lim_{x\to-\infty}\boldm_j^+(x,\lambda)=\lambda\bv_j(\lambda).
\end{equation}
Moreover, for $x\in\R$ and $m,n\in\N$, we have
\begin{equation}\label{eq:corrected-mj-global-bound}
 e^{-\Re(\mu_3-\mu_j)x_+}\langle x_+\rangle^{-m} \vb{\p_\lambda^m\p_x^n
   \pb{\boldm_j^+(x,\lambda)-\lambda\bv_j(\lambda)}}
 \lesssim_{m,n,N,\epsilon}\Theta^-(x),
 \qquad x\in\R.
\end{equation}
In particular, $\boldm_j^+$ is uniformly bounded on $\R$ for $\lambda \in i[-2N,2N]$.
\end{lem}

\begin{proof}
\eqref{eq:corrected-mj-formula} follows from direct computation. Thus \eqref{eq:bound_m_4} and \eqref{eq:check_m_asymp} give the $x\leq 0$ asymptotic bound in \eqref{eq:corrected-mj-global-bound}. For $x\ge0$, substituting \eqref{eq:connection-check-fj}--\eqref{eq:connection-f4-low}
into \eqref{eq:Jost-j-plus} yields
\begin{align}\label{eq:corrected-connection-formula}
\boldf_j^+
 =(\lambda c_{j1}+e^{2\beta\lambda/\alpha}\kappa_j)\boldf_1
       +\lambda\sum_{k=2}^3 c_{jk}\check{\boldf}_k^-,
\end{align}
proving the absence of $\bF_4$.  Factoring $e^{\mu_jx}$ out of
\eqref{eq:corrected-connection-formula} gives
\begin{equation}\label{eq:corrected-mj-right-expansion}
\begin{aligned}
 \boldm_j^+
 &=(\lambda c_{j1}+e^{2\beta\lambda/\alpha}\kappa_j)
                         e^{(\mu_1-\mu_j)x}\boldm_1
   +\lambda\sum_{k=2}^3 c_{jk}e^{(\mu_k-\mu_j)x}\check{\boldm}_k^- .
\end{aligned}
\end{equation}
By Lemmas \ref{lem:roots_d_plus_free} and~\ref{lem:roots_d_minus_free}, we can decrease $\tau$ if necessary so that $\Re(\mu_3-\mu_2)\asymp_{N,\epsilon}\Re\lambda\geq 0$. Thus the two preliminary center modes in \eqref{eq:corrected-mj-right-expansion} are bounded by $e^{\Re(\mu_3-\mu_j)x}$ for $x\ge0$. Each spectral derivative introduces at most one power of $x$. Apply \eqref{eq:bound_m_1} to the first exponential mode, \eqref{eq:check_m_j-asymp_bound} to the two preliminary center factors, and \eqref{eq:connection-uniform-bound} to the coefficients to obtain the $x\geq 0$ global bound in \eqref{eq:corrected-mj-global-bound}.
\end{proof}


Reflecting \eqref{eq:Jost-j-plus} by Corollary~\ref{cor:root-reflection}(2)
and \eqref{eq:reflection_exponential_modes} gives, for $j=2,3$,
\begin{equation}\label{Jost-Re<=0}
\begin{aligned}
 \boldf_j^-(x,\lambda)&:=D_{3,1}\boldf_j^+(-x,-\lambda)=-\lambda\check{\boldf}_j^-
       -\kappa_j(-\lambda)\boldf_1=e^{\mu_jx}\boldm_j^-,\\
       \boldm_j^-(x,\lambda)& :=D_{3,1}\boldm_j^+(-x,-\lambda).
\end{aligned}
\end{equation}

\begin{cor}\label{lem:jost-low-reflected-center}
For $\lambda\in S_{\tau,2N}^-$ and $j=2,3$, the center mode $\boldf_j^-(x,\lambda)$ solves
\eqref{eq:1st-order-ODE} and is analytic in $\lambda$. Its factor $\boldm_j^-$ satisfies $\lim\limits_{x\to+\infty}\boldm_j^-(x,\lambda)=-\lambda\bv_j(\lambda)$.
Moreover, for $x\in\R$ and $m,n\in \N$,
\begin{equation}\label{eq:boldm^-bound}
 e^{-\Re(\mu_3-\mu_j)x_-}\langle x_-\rangle^{-m}\vb{\p_\lambda^m\p_x^n\pb{\boldm_j^-(x,\lambda)+\lambda\bv_j(\lambda)}}
 \lesssim_{m,n,N,\epsilon}\Theta^+(x).
\end{equation}
\end{cor}

Finally, we define the $2\times 2$ scattering matrix $S$ for center modes, analytic in $\lambda$, by
\[
 S(\lambda):= \begin{bmatrix}
  c_{22}(-\lambda) & c_{32}(-\lambda)\\
  c_{23}(-\lambda) & c_{33}(-\lambda)
 \end{bmatrix}.
\]

\begin{lem}\label{lem:low-corrected-center-connection}
For $\lambda\in i[-2N,2N] \setminus \{0\}$, $S(-\lambda)=S^{-1}(\lambda)$, and
\begin{equation}\label{eq:low-corrected-center-connection}
 (\boldf_2^{-\nu},\boldf_3^{-\nu})
   =-(\boldf_2^\nu,\boldf_3^\nu)S^\nu,\qquad \nu=\pm1 .
\end{equation}
\end{lem}


\begin{proof}
For $\lambda\in i[-2N,2N]$, the center modes are bounded on
$\R$, while $\bg_1$ decays at $-\infty$ and $\bg_4$ at $+\infty$.
Hence
\[
 \bg_1^T\boldf_1=D(\lambda),\qquad
 \bg_4^T\boldf_4=D(-\lambda),\qquad \bg_1^T\boldf_j^\pm=\bg_4^T\boldf_j^\pm=0,\qquad j=2,3.
\]
Since $D(\pm\lambda)\ne0$ for $\lambda\neq 0$, the common kernel of $\bg_1^T$ and
$\bg_4^T$ is two-dimensional. Thus $(\boldf_2^+, \boldf_3^+)$ and $(\boldf_2^-, \boldf_3^-)$ are both bases of this kernel. By \eqref{Jost-Re<=0}, \eqref{eq:corrected-connection-formula} and reflection, we have
\[\begin{aligned}
 (\boldf_2^+,\boldf_3^+)(x,\lambda)
   &=-(\boldf_2^-,\boldf_3^-)(x,\lambda)S(-\lambda),\\
 (\boldf_2^-,\boldf_3^-)(x,\lambda)
   &=-(\boldf_2^+,\boldf_3^+)(x,\lambda)S(\lambda).
\end{aligned}\]
Hence $S$ is invertible and $S(\lambda)S(-\lambda)=I_2$.
\end{proof}

\subsection{Wronskian and dual modes}\label{sec:jost-low-wronskian}

Next we compute the Wronskian and the duals of the Jost solutions constructed above. We will use the following scalar factors
\begin{equation}\label{eq:trace_integral-}
\begin{aligned}
    \mathcal J(x,\lambda)
    &:=\frac{1}{J(x)}\exp\pb{2\lambda\int_0^x\frac{c-u_c(s)}{J(s)}\,ds},\\
    \mathfrak c_-(\lambda)
    &:=\exp\pb{-2\lambda\int_{-\infty}^{0}
       \left(\frac{c}{c^2-K}-\frac{c-u_c(s)}{J(s)}\right)\,ds},
\end{aligned}
\end{equation}
and set $a(\lambda):=(c^2-K)\mathfrak c_-(\lambda)\det\bV(\lambda)$. The integral in \eqref{eq:trace_integral-} converges because the solitary wave is exponentially localized. Furthermore, since $J$ and $u_c$ are even,
$\mathcal J(-x,-\lambda)=\mathcal J(x,\lambda)$. 

Define the preliminary and corrected Wronskians by
\begin{align*}
    \check W^\pm(x,\lambda)
      &:=\det\pb{\boldf_1,\check{\boldf}_2^\pm,
          \check{\boldf}_3^\pm,\boldf_4}(x,\lambda),
\\
    W^\pm(x,\lambda)
      &:=\det\pb{\boldf_1,\boldf_2^\pm,
          \boldf_3^\pm,\boldf_4}(x,\lambda)=\lambda^2 \check W^\pm(x,\lambda).
\end{align*}
We define the corresponding dual modes as follows. For $j=1,4$, set
\begin{equation}\label{eq:Z14-def}
\begin{aligned}
    \boldf_j^{*,\pm}(x,\lambda):=\frac {\star\pb{\check{\boldf}_2^\pm\wedge \check{\boldf}_3^\pm\wedge\boldf_j}(x,\lambda)}{\mathcal J(x,\lambda)}.
\end{aligned}
\end{equation}
For $j=2,3$, set
\begin{align}
    \check{\boldf}_j^{*,\pm}(x,\lambda)
      &:=\frac{\star\pb{\check{\boldf}_j^\pm\wedge
        \boldf_1\wedge\boldf_4}(x,\lambda)}
        {\mathcal J(x,\lambda)},
\label{eq:check-Z23-def}\\
    \boldf_j^{*,\pm}(x,\lambda)
      &:=\frac{\star\pb{\boldf_j^\pm\wedge
        \boldf_1\wedge\boldf_4}(x,\lambda)}
        {\mathcal J(x,\lambda)}=\pm \lambda\check{\boldf}_j^{*,\pm}(x,\lambda).
\label{eq:Z23-def}
\end{align}
Here the Hodge star is defined in \eqref{eq:star-normalization}. These dual modes satisfy the reflection formulas
\begin{equation}\label{eq:dual-minus-reflection}
\begin{aligned}
 \boldf_1^{*,-}(x,\lambda)
   &=-D_{3,1}\boldf_{4}^{*,+}(-x,-\lambda),\quad &&\boldf_4^{*,-}(x,\lambda)=-D_{3,1}\boldf_{1}^{*,+}(-x,-\lambda),\\
 \check{\boldf}_j^{*,-}(x,\lambda)
   &=D_{3,1}\check{\boldf}_j^{*,+}(-x,-\lambda),\quad &&\boldf_j^{*,-}(x,\lambda)
   =D_{3,1}\boldf_j^{*,+}(-x,-\lambda), \quad j=2,3,
\end{aligned}
\end{equation}
by the identity $D_{3,1}\star(\bv \wedge \bw\wedge \bz)=-\star(D_{3,1}\bv\wedge D_{3,1}\bw\wedge D_{3,1} \bz)$. Consequently, 
\begin{equation*}
 \check W^-(x,\lambda)=\check W^+(-x,-\lambda),\qquad
 W^-(x,\lambda)=W^+(-x,-\lambda).
\end{equation*}

\begin{lem}\label{lem:Wronskian-corrected}
The vectors in \eqref{eq:Z14-def}--\eqref{eq:Z23-def} solve the adjoint equation \eqref{eq:1st-order-ODE-transposed}.  Moreover,
\begin{align}\label{eq:asymp_Z4+_and_check-Wronskian}
\boldf_4^{*,+}(x,\lambda)
    =-a(\lambda)
      \,\bg_1(x,\lambda),\qquad \check W^+(x,\lambda)
      &=a(\lambda)
       D(\lambda)\mathcal J(x,\lambda).
\end{align}
In particular, $\boldf_4^{*,+}$ satisfies the corresponding asymptotic bound in \eqref{eq:strip-extreme-dual-endpoints}, and $W^+$ has a fourth-order zero at $\lambda=0$
and is nonzero for $\lambda\ne0$ on $S_{\tau,2N}$.
\end{lem}

\begin{proof}
Direct computation gives
\[
    \operatorname{tr}A
    =\lambda\operatorname{tr}L_c^{-1}
      -\operatorname{tr}\pb{L_c^{-1}\partial_xL_c}
    =\frac{2\lambda(c-u_c)}{J}-\partial_x\log J=\p_x\log\mathcal J.
\]
Since $W'(x)=W(x)\operatorname{tr} A(x)$, the definition of the Hodge star proves the adjoint equations for all the dual modes. As $x\to-\infty$, the leading term of $\star(\check{\boldf}_2^+\wedge\check{\boldf}_3^+\wedge\boldf_4)$ is $-e^{(\mu_2+\mu_3+\mu_4)x}\det\bV\,\bw_1 $, and
\begin{equation}\label{eq:trace-limit}
\lim_{x\to -\infty} e^{x\operatorname{tr}A^\infty(\lambda)}/\mathcal J(x,\lambda) = (c^2-K)\mathfrak c_-(\lambda). 
\end{equation}
This gives \eqref{eq:asymp_Z4+_and_check-Wronskian}.
\end{proof}

\begin{lem}\label{lem:dual-mode-bounds}
Decrease $\tau$ if necessary.
\begin{enumerate}[left=0em]
    \item For $\nu=\pm1$ and $\lambda\in S_{\tau,2N}^\nu$,
\begin{equation}\label{eq:bounded-normalized-center-duals}
\begin{aligned}
 e^{\mu_{3}x}\check{\boldf}_2^{*,\nu}
   - a(\nu\lambda)D(\nu\lambda)\bw_{3}
 & =a(\nu\lambda)D(\nu\lambda)\mathbf R_2^\nu(x,\lambda),\\
 e^{\mu_{2}x}\check{\boldf}_3^{*,\nu}
   + a(\nu\lambda)D(\nu\lambda)\bw_{2}
 & =a(\nu\lambda)D(\nu\lambda)\mathbf R_3^\nu(x,\lambda),
\end{aligned}
\end{equation}
where the remainders are analytic through $\lambda=0$ for fixed $x$ and satisfy, for $m,n\in\N$,
\begin{equation}\label{eq:bounded-center-dual-remainders}
\begin{aligned}
  \big|\p_x^n\p_\lambda^m\mathbf R_2^\nu(x,\lambda)\big|
 &\lesssim_{m,n,N,\epsilon} \Theta^{-\nu}(x) \langle x_\nu\rangle^{m} e^{\Re(\mu_3-\mu_2)x_\nu},\\
 \big|\p_x^n\p_\lambda^m\mathbf R_3^\nu(x,\lambda)\big|
 &\lesssim_{m,n,N,\epsilon} \Theta^{-\nu}(x) \langle x_\nu\rangle^{m}.
\end{aligned}
\end{equation}
     \item The first estimate below holds for $\lambda\in S_{\tau,2N}^+$ and the second for $\lambda\in S_{\tau,2N}^-$.
\begin{equation}\label{eq:bound_Z_j=1,2,3}
\begin{aligned}
 \big|\p_x^n\p_\lambda^m(e^{\mu_4x}\boldf_1^{*,+}(x,\lambda)-a(\lambda)D(\lambda)\bw_4)\big|
 \lesssim_{m,n,N,\epsilon}
 \Theta^-(x)\langle x_+\rangle^m e^{\Re(\mu_4-\mu_2)x_+},\\
 \big|\p_x^n\p_\lambda^m
 \big(e^{\mu_1x}\boldf_4^{*,-}(x,\lambda)
      +a(-\lambda)D(-\lambda)\bw_1\big)\big|
 \lesssim_{m,n,N,\epsilon}
 \Theta^+(x)\langle x_-\rangle^m
 e^{-\Re(\mu_2-\mu_1)x_-}.
\end{aligned}
\end{equation}
\end{enumerate}
\end{lem}

\begin{proof}
Substitution of \eqref{eq:complementary-endpoint-quotients} into
\eqref{eq:Z14-def} and \eqref{eq:check-Z23-def} gives, for $j=2,3$,
\begin{equation}\label{eq:endpoint-adjoint-wedges}
\begin{aligned}
 & \mathcal J\check{\boldf}_j^{*,+}
   =D(\lambda)\star(\check{\boldf}_j^+\wedge\bF_1\wedge\boldf_4),
 \quad \mathcal J\check{\boldf}_j^{*,-}
   =D(-\lambda)\star(\check{\boldf}_j^-\wedge\boldf_1\wedge\bF_4),\\
 & \mathcal J(\boldf_1^{*,+}+e^{-2\beta\lambda/\alpha}\boldf_4^{*,+}) =D(\lambda)\star(\check{\boldf}_2^+\wedge\check{\boldf}_3^+\wedge\bF_1).
\end{aligned}
\end{equation}
The first two identities cancel $D(\nu\lambda)$ in
\eqref{eq:bounded-normalized-center-duals}. Since $a(\nu\lambda)\ne0$,
$\mathbf R_j^\nu(x,\cdot)$ extends analytically through zero.
By Corollary~\ref{cor:root-reflection}(2) and \eqref{eq:dual-minus-reflection},
\[
 \mathbf R_j^-(x,\lambda)=D_{3,1}\mathbf R_j^+(-x,-\lambda),\qquad j=2,3.
\]
The same reflection interchanges the two estimates in \eqref{eq:bound_Z_j=1,2,3}.
It suffices to consider $\nu=+1$.

On $x\le0$, applying \eqref{eq:star-cofactor} and $\eqref{eq:trace-limit}$ to $e^{\mu_{5-j}x}\check{\boldf}_j^{*,+}$ yields the limit $(-1)^ja(\lambda)D(\lambda)\bw_{5-j}$ as $x\to -\infty$. By Lemma~\ref{lem:Wronskian-corrected} and the derivative bounds in \eqref{eq:check_m_asymp}, \eqref{eq:M_j-asymp-bound} and
\eqref{eq:bound_m_4}, we obtain
\[
 |\p_x^n\p_\lambda^m\mathbf R_j^+|
 +\left|\p_x^n\p_\lambda^m
 \left[e^{\mu_4x}(\boldf_1^{*,+}+e^{-2\beta\lambda/\alpha}\boldf_4^{*,+})
                          -aD\bw_4\right]\right|
 \lesssim_{m,n,N,\epsilon}\Theta^-(x).
\]
The bound for $\mathbf R_j^+$ holds on $x\le0$ throughout $S_{\tau,2N}$,
so reflection gives the bound for $\mathbf R_j^-$ on $x\ge0$.
For $\boldf_1^{*,+}$, it now suffices to control $e^{\mu_4x}\boldf_4^{*,+}$. Since $e^{(\mu_4-\mu_1)x}$ absorbs all powers of $|x|$ from spectral differentiation, \eqref{eq:asymp_Z4+_and_check-Wronskian} proves \eqref{eq:bound_Z_j=1,2,3}.

For $x\ge0$, wedge
\eqref{eq:connection-check-fj} with $\boldf_1\wedge\boldf_4$.
The $\bF_4$ term vanishes by \eqref{eq:complementary-endpoint-quotients}, giving
\begin{equation*}
\check{\boldf}_j^{*,+}=\sum_{\ell=2}^3c_{j\ell}\check{\boldf}_\ell^{*,-}.
\end{equation*}
By \eqref{eq:bounded-normalized-center-duals}, the coefficients of the reflected terms in $\mathbf R_j^+$ are
\[
 c_{j\ell}(\lambda)
 \frac{a(-\lambda)D(-\lambda)}{a(\lambda)D(\lambda)}
 e^{(\mu_{5-j}-\mu_{5-\ell})x},\qquad \ell=2,3 .
\]
By \eqref{eq:connection-uniform-bound} and $\Re\mu_2\le\Re\mu_3$,
their derivatives of order $m$ in $\lambda$ are
$O(\langle x\rangle^m e^{\Re(\mu_{5-j}-\mu_2)x})$.
The bound for $\mathbf R_\ell^-$ now gives \eqref{eq:bounded-center-dual-remainders} on $x\ge0$.
For $\boldf_1^{*,+}$, expanding \eqref{eq:Z14-def} by \eqref{eq:connection-check-fj} shows that the exponential factors in $\boldf_1^{*,+}$ are $e^{-\mu_\ell x}$ for $\ell=2,3,4$. After multiplying by $e^{\mu_4 x}$,
we again use the derivative bounds and prove \eqref{eq:bound_Z_j=1,2,3} on $x\geq 0$.
\end{proof}


Finally, we compute the asymptotics of the dual modes at $\lambda=0$. 

\begin{lem}\label{lem:internal-Z14}
There is a constant $\widetilde\alpha\ne0$ such that
\begin{equation}\label{eq:internal-mode_Z+}
 \boldf_4^{*,+}(x,0)=-\boldf_1^{*,\pm}(x,0)=\widetilde\alpha\,\Xi_0^*(x).
\end{equation}
The spectral derivatives of these dual modes satisfy
\begin{equation}\label{eq:internal-mode_partial_lambda_Z+}
\begin{aligned}
 & \p_\lambda\boldf_4^{*,+}(\cdot,0)+\epsilon^{-3/2}\widetilde\alpha\,\Xi_{1,+}^*,\ \p_\lambda\boldf_1^{*,-}(\cdot,0)-\epsilon^{-3/2}\widetilde\alpha\,\Xi_{1,-}^*
   \in\operatorname{span}\{\Xi_0^*\}, \quad \text{and}\\
  &\p_\lambda\boldf_1^{*,+}(\cdot,0)
   =-\p_\lambda\boldf_4^{*,+}(\cdot,0)+\frac{2\beta}{\alpha}\widetilde\alpha\,\Xi_0^*.
\end{aligned}
\end{equation}
\end{lem}
\begin{proof}
Since $D(0)=0$, \eqref{eq:dual-minus-reflection} and \eqref{eq:endpoint-adjoint-wedges} yield $\boldf_4^{*,+}(x,0)=-\boldf_1^{*,\pm}(x,0)$. By \eqref{eq:asymp_Z4+_and_check-Wronskian} and \eqref{eq:strip-extreme-dual-endpoints},
$\boldf_4^{*,+}(\cdot,0)$ is nonzero and decays exponentially at $-\infty$.
At $\lambda=0$, the space of solutions of \eqref{eq:1st-order-ODE-transposed} that decay as $x\to-\infty$ is one-dimensional. Since $\Xi_0^*$ also decays at $-\infty$, \eqref{eq:internal-mode_Z+} follows.
Differentiating the adjoint equation and using \eqref{eq:Theta-chain}
gives
\[
 (\p_x+A_0^T)
 \big(\p_\lambda\boldf_4^{*,+}(\cdot,0)
           +\epsilon^{-3/2}\widetilde\alpha\,\Xi_{1,+}^*\big)=0 .
\]
Both terms also decay at $-\infty$ by \eqref{eq:strip-extreme-dual-endpoints}
and \eqref{eq:Theta-one-sided}. Thus the first line of \eqref{eq:internal-mode_partial_lambda_Z+} holds, and the second follows by differentiating \eqref{eq:endpoint-adjoint-wedges}. For a slightly different proof, see \cite[(10.71)--(10.72)]{BCM2026}. Reflection in \eqref{eq:dual-minus-reflection} gives the two formulas for $\boldf_1^{*,-}$, since $n_c,u_c$ and $\phi_c$ are even.
\end{proof}

For the (dual) center modes, by \eqref{eq:kappa-j-def}, \eqref{eq:Jost-j-plus} and
\eqref{eq:internal-mode_f+}, we have
\begin{equation*}
 \kappa_j(0)=\frac{2c_{j4}'(0)}{D''(0)},\qquad
 \boldm_j^+(x,0)=-\frac{2\alpha c_{j4}'(0)}{D''(0)}\Xi_0(x),
 \qquad j=2,3 .
\end{equation*}

\begin{lem}\label{lem:internal-Z23}
For $i=2,3$ and $\nu=\pm1$,
\begin{equation}\label{eq:check-Z23-vanishing}
 \check{\boldf}_i^{*,\nu}(x,0)=\p_\lambda\check{\boldf}_i^{*,\nu}(x,0)=0.
\end{equation}
For each fixed $x$, $\lambda^{-2}\check{\boldf}_i^{*,\nu}(x,\lambda)$
extends analytically through $\lambda=0$. In terms of the lift operator $T^*$ defined in \eqref{eq:adjoint-lift-map}, the second derivatives with respect to $\lambda$ satisfy
\begin{equation}\label{eq:second-internal-Z23}
\begin{aligned}
 \p_\lambda^2\check{\boldf}_2^{*,-}(\cdot,0)
 &=\p_\lambda^2\check{\boldf}_2^{*,+}(\cdot,0)\in -\frac{a(0)D''(0)}{2(c-V)}
        T^*\binom{1}{V^{-1}}+\operatorname{span}\{\Xi_0^*\},\\
 \p_\lambda^2\check{\boldf}_3^{*,-}(\cdot,0)
 &=\p_\lambda^2\check{\boldf}_3^{*,+}(\cdot,0)\in \frac{a(0)D''(0)}{2(c+V)}
        T^*\binom{1}{-V^{-1}}+\operatorname{span}\{\Xi_0^*\}.
\end{aligned}
\end{equation}
Moreover,
\begin{equation}\label{eq:second-Z23-right-limits}
\begin{aligned}
 \lim_{x\to\mp\infty}\p_\lambda^2\check{\boldf}_2^{*,\pm}(x,0)
 &=a(0)D''(0)\bw_3(0),\\
 \lim_{x\to\mp\infty}\p_\lambda^2\check{\boldf}_3^{*,\pm}(x,0)
 &=-a(0)D''(0)\bw_2(0).
\end{aligned}
\end{equation}
\end{lem}

\begin{proof}
The first two identities in \eqref{eq:endpoint-adjoint-wedges}
show that $\check{\boldf}_i^{*,\nu}$ is the product of $D(\nu\lambda)$ and a factor analytic at zero.
Differentiating the adjoint equation twice yields
\[
 (\p_x+A_0^T)\p_\lambda^2\check{\boldf}_i^{*,\nu}(\cdot,0)
 =-2A_1^T\p_\lambda\check{\boldf}_i^{*,\nu}(\cdot,0)=0.
\]
For $\nu=+1$, we see that
\begin{equation*}
 \p_\lambda^2\check{\boldf}_i^{*,+}(x,0)
 =\left.\frac{D''(0)}{\mathcal J}\,
   \star(\check{\boldf}_i^+\wedge\bF_1\wedge\boldf_4)
   \right|_{\lambda=0}.
\end{equation*}
Thus \eqref{eq:trace-limit} and
\eqref{eq:star-cofactor} give \eqref{eq:second-Z23-right-limits} for $\nu=+1$, and $\nu=-1$ follows from reflection.
For constants $a,b$, the lift operator $T^*$ satisfies
\begin{equation}\label{eq:constant-adjoint-mode}
 \bigl[T^*(a,b)^T\bigr](x)=\bigl(-(a,b)L_c(x),\,b,\,0\bigr)^T.
\end{equation}
Since $\lambda/\mu_2\to c+V$ and $\lambda/\mu_3\to c-V$ as $\lambda\to 0$, we obtain from
\eqref{eq:constant-adjoint-mode}
\[
\begin{aligned}
 \lim_{x\to-\infty}\left[T^*(1,-V^{-1})^T\right](x)
 &=-2(c+V)\bw_2(0),\\
 \lim_{x\to-\infty}\left[T^*(1,V^{-1})^T\right](x)
 &=-2(c-V)\bw_3(0).
\end{aligned}
\]
Now we prove \eqref{eq:second-internal-Z23}. The constant lifts \eqref{eq:constant-adjoint-mode} solve the adjoint equation \eqref{eq:1st-order-ODE-transposed} for $\lambda=0$ by
\eqref{eq:adjoint-lift-identities}. Subtracting the corresponding
lift terms in \eqref{eq:second-internal-Z23} from
$\p_\lambda^2\check{\boldf}_i^{*,+}(\cdot,0)$ therefore gives adjoint
solutions tending to zero at $-\infty$. Then the one-dimensionality
argument in the proof of Lemma~\ref{lem:internal-Z14} completes the proof.
\end{proof}

\section{Jost solutions for high frequencies}\label{sec:jost-high}

In this section, we construct Jost solutions of \eqref{eq:1st-order-ODE} for
$\lambda\in S_{\tau,>N}:=S_\tau\cap\{|\lambda|>N\}$.
These solutions enter the high-frequency part of the distorted Fourier representation. This completes the high-frequency construction of Jost solutions in \cite{BCM2026}.

For the variable-coefficient system \eqref{eq:1st-order-ODE}, to obtain bounds uniform in $\lambda$, we introduce the WKB-type phases
\begin{equation}\label{eq:high-phases}
 \begin{aligned}
 \phi_j^-(x,\lambda)
    &:=\mu_jx-\int_x^\infty(\hmu_j-\mu_j)(y,\lambda)\,dy,\\
 \phi_j^+(x,\lambda)
    &:=\mu_jx+\int_{-\infty}^x(\hmu_j-\mu_j)(y,\lambda)\,dy,
       \qquad j=1,2,3,4.
 \end{aligned}
\end{equation}
By Corollary~\ref{cor:high-root-reflection}(2), the phases satisfy
\begin{equation}\label{eq:high-phase-reflection}
 \phi_j^\pm(-x,-\lambda)=\phi_{\iota(j)}^\mp(x,\lambda),
 \qquad j=1,2,3,4.
\end{equation}
For $\lambda\in S_{\tau,>N}$, we seek the \emph{exponential modes} in the form $\boldf_{\mathsf{h},1}=e^{\phi_1^-}\boldm_{\mathsf{h},1}$ and
$\boldf_{\mathsf{h},4}=e^{\phi_4^+}\boldm_{\mathsf{h},4}$, and the \emph{center modes} for $j=2,3$ in the form
$\boldf_{\mathsf{h},j}^+=e^{\phi_j^+}\boldm_{\mathsf{h},j}^+$ and
$\boldf_{\mathsf{h},j}^-=e^{\phi_j^-}\boldm_{\mathsf{h},j}^-$. These Jost solutions satisfy the following asymptotic normalizations:
\[
\begin{aligned}
 \lim_{x\to+\infty}\boldm_{\mathsf{h},1}(x,\lambda)&=\widehat{\bv}_1^\infty(\lambda),\qquad
 \lim_{x\to-\infty}\boldm_{\mathsf{h},4}(x,\lambda)=\widehat{\bv}_4^\infty(\lambda),\\
 \lim_{x\to\mp\infty}\boldm_{\mathsf{h},j}^\pm(x,\lambda)&=\bv_j(\lambda),
 \qquad j=2,3 ,
\end{aligned}
\]
where $\widehat{\bv}_j^\infty=\bv_j$ for $j=2,3$ by \eqref{eq:tAinf-basis-limits}.

To write the equation in the varying basis \eqref{eq:diag-tAinf}, set the new perturbation matrix
\begin{equation}\label{eq:high-moving-remainder}
 \widehat Q:=Q_0-(\partial_x\widehat{\bV})\widehat{\bW}^{\,T}.
\end{equation}
Then for every solution of $\mathbf y'=A\mathbf y$ the coordinates satisfy
\[
 (\widehat{\bW}^{\,T}\mathbf y)'=
  (\bhmu+\widehat{\bW}^{\,T}\widehat Q\widehat{\bV})
      \widehat{\bW}^{\,T}\mathbf y .
\]
\begin{lem}\label{lem:matrix-bound-high}
For $x\in\R$ and $\lambda\in S_{\tau,>N}$, the varying bases satisfy
\begin{equation}\label{eq:high-basis-uniform}
 \|\widehat{\bV}\|+\|\widehat{\bW}\|\lesssim 1.
\end{equation}
Moreover, for every $m,n\in\N$,
\begin{equation}\label{eq:high-algebraic-symbol-bounds}
 \begin{aligned}
 |\partial_\lambda^m\partial_x^n\widehat Q(x,\lambda)|
   &\lesssim_{m,n}\epsilon
                   e^{-C_*\epsilon^{1/2}|x|},\\
 |\partial_\lambda^m\widehat{\bV}|
       +|\partial_\lambda^m\widehat{\bW}|
   &\lesssim_m|\lambda|^{-m},\qquad m\ge1,\\
 |\partial_\lambda^m\partial_x^n(\widehat{\bV}-\widehat{\bV}^\infty)|
   +|\partial_\lambda^m\partial_x^n(\widehat{\bW}-\widehat{\bW}^\infty)|
   &\lesssim_{m,n}\epsilon e^{-C\epsilon^{1/2}|x|}.
 \end{aligned}
\end{equation}
\end{lem}

\begin{proof}
Lemmas~\ref{lem:tAinf-eigenvectors-high} and~\ref{lem:tAinf-duals-high}
give \eqref{eq:high-basis-uniform}. In the eigenvector formulas
\eqref{eq:tAinf-hybrid-basis}, factor out $\lambda^{-2}$ from
$1-\hmu_j^2$ for $j=1,4$ using \eqref{eq:char-eq-of-tAinf}, and use
$\lambda^{-1}\hmu_j$ for $j=2,3$. By Lemma~\ref{lem:tAinf-roots-high},
the resulting expressions for $\widehat{\bV}$ have uniformly bounded
derivatives in $\lambda^{-1},u_c,\rho_c$ near $\lambda^{-1}=0$.
The same holds for $\widehat{\bW}$ by inversion. The chain rule
gives the spectral bounds. For the localized bounds on mixed derivatives,
we subtract the values of $\widehat{\bV}$ and $\widehat{\bW}$ at $(u_c,\rho_c)=(0,1)$
and apply \eqref{eq:localized-solitary-wave}. The estimate for $\widehat Q$ follows from
\eqref{eq:tAinf-remainder-bound} and the product rule in
\eqref{eq:high-moving-remainder}.
\end{proof}

By \eqref{eq:high-mu1-localization}, for $m\in\N$,
\begin{equation}\label{eq:high-phase-correction}
 \sup_x|\partial_\lambda^m(\phi_j^\nu-\mu_jx)|
 \lesssim_m\sqrt\epsilon
 \begin{cases}
  |\lambda|^{-3-m},&j=1,4,\\
  |\lambda|^{1-m},&j=2,3,
 \end{cases}
 \qquad \nu=\pm1.
\end{equation}

\subsection{The exponential modes}\label{sec:jost-high-exponential}
\label{sec:high-complete-jost}

In this subsection we focus on the exponential modes $\boldf_{\mathsf{h},1}$ and $\boldf_{\mathsf{h},4}$. We use $\Theta^\pm$ from \eqref{eq:Theta+} and \eqref{eq:Theta-}.

Define the integral kernels
\[
 \widehat{\mathbf K}_j(x,y)
 :=\widehat{\bV}(x)
       \operatorname{diag}\left(
          e^{\int_y^x(\hmu_k(s)-\hmu_j(s))\,ds}\right)_{k=1}^4
       \widehat{\bW}(y)^T\widehat Q(y).
\]
Variation of constants gives
\begin{equation}\label{eq:Volterra-n-1}
 \boldm_{\mathsf{h},1}(x)
 =\widehat{\bv}_1(x)
       -\int_x^\infty\widehat{\mathbf K}_1(x,y)
                              \boldm_{\mathsf{h},1}(y)\,dy,
\end{equation}
and
\begin{equation*}
 \boldm_{\mathsf{h},4}(x)
 =\widehat{\bv}_4(x)
 +\int_{-\infty}^x\widehat{\mathbf K}_4(x,y)
                         \boldm_{\mathsf{h},4}(y)\,dy.
\end{equation*}

\begin{lem}\label{lem:jost-m1-high}\label{lem:high-jost-derivatives}
For $\lambda\in S_{\tau,>N}$ there exists a unique solution
$\boldf_{\mathsf{h},1}=e^{\phi_1^-}\boldm_{\mathsf{h},1}$ to
\eqref{eq:1st-order-ODE}, analytic in $\lambda$, with
$\lim\limits_{x\to+\infty}\boldm_{\mathsf{h},1}(x,\lambda)=\widehat{\bv}_1^\infty(\lambda)$.
Moreover, for $m,n\in\N$ and $x\in\R$,
\begin{equation}\label{eq:high-jost-mixed-bounds}
 \left|\partial_\lambda^m\partial_x^n
       (\boldm_{\mathsf{h},1}-\widehat{\bv}_1^\infty)(x,\lambda)\right|
       \lesssim_{m,n}\langle\lambda\rangle^n\sqrt\epsilon\,\Theta^+(x).
\end{equation}
\end{lem}

\begin{proof}
For $x\le y$, \eqref{eq:high-strip-exponential-gaps} gives
$\Re\int_y^x(\hmu_k-\hmu_1)\le0$. Thus Lemma~\ref{lem:matrix-bound-high} gives
\[
 |\widehat{\mathbf K}_1(x,y)|\lesssim\epsilon e^{-C_*\sqrt\epsilon|y|},
 \qquad
 |\widehat{\bv}_1(x)-\widehat{\bv}_1^\infty|
    \lesssim\sqrt\epsilon\,\Theta^+(x).
\]
For $m=n=0$, the $r$th Born term is $O((C\sqrt\epsilon\,\Theta^+(x))^r/r!)$.
The Volterra argument of Lemma~\ref{lem:jost_m1_low} gives existence,
uniqueness, analyticity and \eqref{eq:high-jost-mixed-bounds} at order zero.

For $(m,n)=(0,1)$, set
$\mathbf U:=\partial_x\boldm_{\mathsf{h},1}$.
Differentiating \eqref{eq:Volterra-n-1} and integrating by parts give
\[
 \mathbf U(x,\lambda)=\mathbf S_1(x,\lambda)
      -\int_x^\infty\widehat{\mathbf K}_1(x,y,\lambda)\mathbf U(y,\lambda)\,dy,
\]
where
\[
 \mathbf S_1(x,\lambda):=\partial_x\widehat{\bv}_1(x,\lambda)
   -\int_x^\infty
      [(\partial_x+\partial_y)\widehat{\mathbf K}_1](x,y,\lambda)
      \boldm_{\mathsf{h},1}(y,\lambda)\,dy .
\]
By \eqref{eq:tAinf-roots-high} and \eqref{eq:high-algebraic-symbol-bounds},
\[
 |(\partial_x+\partial_y)\widehat{\mathbf K}_1(x,y,\lambda)|
     \lesssim \langle\lambda\rangle\epsilon e^{-C_*\sqrt\epsilon|y|}.
\]
Together with the localization of $\partial_x\widehat{\bv}_1$, this
gives $|\mathbf S_1(x,\lambda)|\lesssim
\langle\lambda\rangle\sqrt\epsilon\,\Theta^+(x)$.

For $(m,n)=(1,0)$, set
$\mathbf U:=\partial_\lambda(\boldm_{\mathsf{h},1}-\widehat{\bv}_1^\infty)$.
Differentiating \eqref{eq:Volterra-n-1} in $\lambda$ gives
\[
 \mathbf U(x,\lambda)=\mathbf S_2(x,\lambda)
      -\int_x^\infty\widehat{\mathbf K}_1(x,y,\lambda)\mathbf U(y,\lambda)\,dy,
\]
where
\[
 \begin{aligned}
 \mathbf S_2(x,\lambda)
 &:=\partial_\lambda(\widehat{\bv}_1(x,\lambda)-\widehat{\bv}_1^\infty(\lambda))\\
 &\quad-\int_x^\infty
 \bigl[(\partial_\lambda\widehat{\mathbf K}_1)(x,y,\lambda)
          \boldm_{\mathsf{h},1}(y,\lambda)
        +\widehat{\mathbf K}_1(x,y,\lambda)
          \partial_\lambda\widehat{\bv}_1^\infty(\lambda)\bigr]\,dy .
 \end{aligned}
\]
The analytic expansions in Lemma~\ref{lem:tAinf-roots-high} give bounded spectral derivatives of the roots. The factor
$y-x$ from differentiating $e^{\int_y^x(\hmu_k(s)-\hmu_1(s))\,ds}$ for
$k\ne1$ is absorbed by $e^{-(y-x)/2}$. By
\eqref{eq:high-algebraic-symbol-bounds},
$|\partial_\lambda\widehat{\mathbf K}_1(x,y,\lambda)|
\lesssim\epsilon e^{-C_*\sqrt\epsilon|y|}$, and hence
$|\mathbf S_2(x,\lambda)|\lesssim\sqrt\epsilon\,\Theta^+(x)$.

Thus the Volterra argument in Lemma \ref{lem:jost_m1_low} gives the desired asymptotic bounds for both first derivatives. The bounds for higher derivatives, including mixed derivatives, follow by induction.
\end{proof}

The result for $j=4$ follows by reflecting Lemma~\ref{lem:jost-m1-high}
using Lemma~\ref{lem:symmetry-A}, Corollary~\ref{cor:high-root-reflection}(2)
and \eqref{eq:high-phase-reflection}.
\begin{lem}\label{lem:jost-m4-high}
For $\lambda\in S_{\tau,>N}$ there exists a unique solution
$\boldf_{\mathsf{h},4}=e^{\phi_4^+}\boldm_{\mathsf{h},4}$ of
\eqref{eq:1st-order-ODE} with
$\lim\limits_{x\to-\infty}\boldm_{\mathsf{h},4}(x,\lambda)=\widehat{\bv}_4^\infty(\lambda)$. For each fixed $x$, this solution is analytic in $\lambda$.
Moreover, for $m,n\in\N$ and $x\in\R$,
\begin{equation}\label{eq:high-f4-distorted-bound}
 \left|\partial_\lambda^m\partial_x^n
       (\boldm_{\mathsf{h},4}-\widehat{\bv}_4^\infty)(x,\lambda)\right|
       \lesssim_{m,n}\langle\lambda\rangle^n\sqrt\epsilon\,\Theta^-(x).
\end{equation}
\end{lem}

\begin{lem}\label{lem:jost-high-adjoint}
For $\lambda\in S_{\tau,>N}$ there exists a unique solution
$\bg_{\mathsf{h},1}$ of \eqref{eq:1st-order-ODE-transposed} with $\lim\limits_{x\to-\infty}e^{\phi_1^+}\bg_{\mathsf{h},1}=\widehat{\bw}_1^\infty$. Moreover, for $m,n\in \N$ and $x\in \R$,
\begin{equation}\label{eq:g_h1-bound}
\big|\partial_x^n\partial_\lambda^m
   (e^{\phi_1^+}\bg_{\mathsf{h},1}-\widehat{\bw}_1^\infty)\big|
 \lesssim_{m,n}\langle\lambda\rangle^n\sqrt\epsilon\,\Theta^-(x).
\end{equation}
The reflected solution $\bg_{\mathsf{h},4}(x,\lambda):=D_{3,1}\bg_{\mathsf{h},1}(-x,-\lambda)$ satisfies
\begin{equation}\label{eq:g_h4-bound}
\big|\partial_x^n\partial_\lambda^m
   (e^{\phi_4^-}\bg_{\mathsf{h},4}-\widehat{\bw}_4^\infty)\big|
 \lesssim_{m,n}\langle\lambda\rangle^n\sqrt\epsilon\,\Theta^+(x).
\end{equation}
\end{lem}

\begin{proof}
For $j=1$, apply the Volterra argument of Lemma~\ref{lem:jost-m1-high}.
For $j=4$, reflect \eqref{eq:g_h1-bound} using
Corollary~\ref{cor:high-root-reflection}(2) and \eqref{eq:high-phase-reflection}.
\end{proof}

\begin{cor}\label{cor:high-freq-evans}
For $\lambda\in S_{\tau,>N}$, the Evans function $D(\lambda)=\bg_{\mathsf{h},1}^T\boldf_{\mathsf{h},1}$
satisfies
\begin{equation}\label{eq:Evans-high-bound}
 |D(\lambda)-1|\lesssim\sqrt\epsilon.
\end{equation}
\end{cor}
\begin{proof}
By~\eqref{eq:tAinf-basis-limits} and uniqueness,
\[
 \boldf_{\mathsf{h},1}=(1-\mu_1^2)\by^+,\qquad
 \bg_{\mathsf{h},1}=(1-\mu_1^2)^{-1}\bz^- .
\]
Thus $D(\lambda)=\bg_{\mathsf{h},1}^T \boldf_{\mathsf{h},1}$. At $x=0$, we use \eqref{eq:high-phase-correction}, \eqref{eq:high-jost-mixed-bounds} and \eqref{eq:g_h1-bound} with $m=n=0$ to obtain \eqref{eq:Evans-high-bound}.
\end{proof}
\begin{rem}
    Bae and Kwon~\cite[Lemma~3.21]{Bae-Kwon2022}
    established \eqref{eq:Evans-high-bound}
    for all $\lambda\in\Omega$ with $|\lambda|>N$,
    provided that $N$ is sufficiently large.
\end{rem}

We next derive the scattering relations for the exponential modes.

\begin{lem}\label{lem:jost-high-reflected-exponential}
For $x\in\R$ and $\lambda\in S_{\tau,>N}$, we have the identity
\begin{equation}\label{eq:high-reflected-four-Jost}
 \boldf_{\mathsf{h},4}(x,\lambda)
     =D_{3,1}\boldf_{\mathsf{h},1}(-x,-\lambda),\qquad
 \boldm_{\mathsf{h},4}(x,\lambda)
     =D_{3,1}\boldm_{\mathsf{h},1}(-x,-\lambda).
\end{equation}
Moreover, for all $m,n\in\N$, $x\in\R$, and $\lambda\in S_{\tau,>N}$,
\begin{equation}\label{eq:high-jost-scattering-error}
\begin{aligned}
 \big|\partial_x^n\partial_\lambda^m
    (\boldm_{\mathsf{h},1}-e^{\phi_1^+-\phi_1^-}
                       D(\lambda)\widehat{\bv}_1^\infty)\big|
 &\lesssim_{m,n}\langle\lambda\rangle^n\sqrt\epsilon\,\Theta^-(x),\\
 \big|\partial_x^n\partial_\lambda^m
    (\boldm_{\mathsf{h},4}-e^{\phi_4^--\phi_4^+}
                       D(-\lambda)\widehat{\bv}_4^\infty)\big|
 &\lesssim_{m,n}\langle\lambda\rangle^n\sqrt\epsilon\,\Theta^+(x).
\end{aligned}
\end{equation}
\end{lem}
\begin{proof}
By \eqref{eq:high-phase-reflection} and uniqueness in
Lemma~\ref{lem:jost-m4-high}, we obtain \eqref{eq:high-reflected-four-Jost}.
For the asymptotic estimates, \eqref{eq:g_h1-bound} and Corollary~\ref{cor:high-freq-evans} give
\[
 \widehat{\bw}_1^T\boldm_{\mathsf{h},1}\to
 e^{\phi_1^+-\phi_1^-}D(\lambda),\qquad x\to-\infty.
\]
We proceed as in the proof of Lemma~\ref{lem:jost-m1-high}.
\end{proof}

\begin{cor}
For $\lambda\in S_{\tau,>N}$, $x\in\R$, and $m,n\in\N$,
\begin{equation}\label{eq:high-exponential-adjoint-endpoints} 
 \big|\partial_x^n\partial_\lambda^m
   (e^{\phi_1^+}\bg_{\mathsf{h},1}-
        e^{\phi_1^+-\phi_1^-}D(\lambda)\widehat{\bw}_1^\infty)\big|
 \lesssim_{m,n}\langle\lambda\rangle^n\sqrt\epsilon\,\Theta^+(x).
\end{equation}
The corresponding estimates for $\bg_{\mathsf{h},4}$ follow by reflection.
\end{cor}
\begin{proof}
Apply the arguments of Lemmas~\ref{lem:jost-m1-high} and
\ref{lem:jost-high-reflected-exponential} with the integration
directions reversed. The Evans pairing and the normalization of
$\boldf_{\mathsf{h},1}$ at $+\infty$ give the coefficient
$e^{\phi_1^+-\phi_1^-}D(\lambda)$.
\end{proof}

\subsection{The center modes}\label{sec:jost-high-center}

To construct the center modes for $j=2,3$ and $\lambda\in S_{\tau,>N}$,
we first construct the preliminary modes $\check{\boldf}_{\mathsf{h},j}^+$
at $-\infty$ and then remove the $j=4$ term at $+\infty$.

By Corollary~\ref{cor:high-root-reflection}(2), $\phi_j^\nu-\mu_jx$ is
purely imaginary on $i\R$ for $j=2,3$. Thus \eqref{eq:high-phase-correction} for $m=1$ yields
\[
 |\Re(\phi_j^\nu-\mu_jx)|\lesssim|\Re\lambda| \leq \tau,
 \qquad \nu=\pm1 .
\]

\begin{lem}\label{lem:high-center-integral}
Decrease $\tau$ if necessary. There exists $x_L<0$, independent of $\epsilon$ and $\lambda$, such that,
for $j=2,3$ and $\lambda\in S_{\tau,>N}$, \eqref{eq:1st-order-ODE} has solutions
$\check{\boldf}_{\mathsf{h},j}^+=e^{\phi_j^+}\check{\boldm}_{\mathsf{h},j}^+$ analytic in $\lambda$ for each fixed $x$. The factors $\check{\boldm}_{\mathsf{h},j}^+$ satisfy $\lim\limits_{x\to-\infty}\check{\boldm}_{\mathsf{h},j}^+=\bv_j$ and
\begin{equation}\label{eq:high-preliminary-center-uniform}
 \sup_{\lambda\in S_{\tau,>N}}
 \|\check{\boldm}_{\mathsf{h},j}^+(\cdot,\lambda)\|_{L^\infty(-\infty,x_L]}
 \lesssim_{x_L}1,\qquad j=2,3.
\end{equation}
Moreover, for $m,n\in\N$ and $x\le x_L$,
\begin{equation}\label{eq:high-preliminary-center-derivatives}
 \left|\partial_\lambda^m\partial_x^n
       (\check{\boldm}_{\mathsf{h},j}^+-\bv_j)\right|
 \lesssim_{\epsilon,m,n,x_L}\langle\lambda\rangle^n\Theta^-(x).
\end{equation}
\end{lem}

\begin{proof}
For $x\le x_L<0$, we solve \eqref{eq:1st-order-ODE} by the Volterra equation
\begin{equation}\label{eq:high-center-split-Volterra}
 \begin{aligned}
 \check{\boldm}_{\mathsf{h},j}^+(x,\lambda)
 &=\widehat{\bv}_j(x,\lambda)+L_j\check{\boldm}_{\mathsf{h},j}^+(x,\lambda),
       \quad\text{where}\\
 L_jh(x,\lambda)&:=\sum_{k=1}^3\widehat{\bv}_k(x)
       \int_{-\infty}^x e^{\int_y^x(\hmu_k(s)-\hmu_j(s))\,ds}
          \widehat{\bw}_k(y)^T\widehat Q(y)h(y,\lambda)\,dy\\
 &\quad-\widehat{\bv}_4(x)
       \int_x^{x_L} e^{\int_y^x(\hmu_4(s)-\hmu_j(s))\,ds}
          \widehat{\bw}_4(y)^T\widehat Q(y)h(y,\lambda)\,dy .
 \end{aligned}
\end{equation}

We begin with the zeroth-order case $m=n=0$. Decrease $\tau$ as in
Lemma~\ref{lem:tAinf-roots-high} so that
$|\Re(\hmu_3-\hmu_2)|\le C\sqrt\epsilon/2$, with $C$ as in
\eqref{eq:Theta-}. For the first three terms in $L_jh$, the root gaps give
the bound
\[
 e^{\Re\int_y^x(\hmu_k-\hmu_j)(s)\,ds}e^{C_*\sqrt\epsilon y}
 \le e^{C_*\sqrt\epsilon x}e^{-(C_*-C/2)\sqrt\epsilon(x-y)},
 \qquad y\le x\le x_L,\quad k=1,2,3.
\]
For the fourth term, we use
\[
 e^{\Re\int_y^x(\hmu_4-\hmu_j)(s)\,ds}e^{C_*\sqrt\epsilon y}
 \le e^{C_*\sqrt\epsilon x}e^{-(1/2-C_*\sqrt\epsilon)(y-x)},
 \qquad x\le y\le x_L.
\]
By \eqref{eq:high-algebraic-symbol-bounds}, for $x_L$ sufficiently negative, these give
\[
 \|L_jh\|_{L^\infty(-\infty,x_L]}
 \lesssim \frac{1}{2}\|h\|_{L^\infty(-\infty,x_L]} .
\]
By \eqref{eq:tAinf-Vhat-localization}, the order-zero bounds, analyticity and extension to $\R$ follow as in the proof of Lemma~\ref{lem:check-mj}.

For $(m,n)=(0,1)$, set
$\mathbf U:=\partial_x\check{\boldm}_{\mathsf{h},j}^+$. Differentiating
\eqref{eq:high-center-split-Volterra} in $x$ and integrating by parts
give $\mathbf U=\mathbf S_1+L_j(\mathbf U)$.
By \eqref{eq:tAinf-roots-high} and \eqref{eq:high-algebraic-symbol-bounds},
$\partial_x+\partial_y$ costs at most $\langle\lambda\rangle$ in the
preceding bounds for the integral coefficients. The boundary term at
$x_L$ is $O_{\epsilon,x_L}(e^{-(x_L-x)/2})$. Together with the bound for
$\partial_x\widehat{\bv}_j$, this gives
\[
 |\mathbf S_1(x,\lambda)|\lesssim_{\epsilon,x_L}\langle\lambda\rangle\Theta^-(x).
\]

For $(m,n)=(1,0)$, set
$\mathbf U:=\partial_\lambda(\check{\boldm}_{\mathsf{h},j}^+-\bv_j)$.
Differentiating \eqref{eq:high-center-split-Volterra} gives
$\mathbf U=\mathbf S_2+L_j(\mathbf U)$,
where
\[
 \mathbf S_2:=\partial_\lambda(\widehat{\bv}_j-\bv_j)
       +(\partial_\lambda L_j)\check{\boldm}_{\mathsf{h},j}^+
       +L_j(\partial_\lambda\bv_j).
\]
By \eqref{eq:tAinf-roots-high} and \eqref{eq:high-algebraic-symbol-bounds},
$\partial_\lambda L_j$ satisfies the preceding integral bounds with
at most a factor $1+|x-y|$ in the integrand. The remaining exponentials
after factoring out $e^{C_*\sqrt\epsilon x}$ absorb this factor, giving
$|\mathbf S_2(x,\lambda)|\lesssim_{\epsilon,x_L}\Theta^-(x)$.

At higher orders each spatial derivative costs at most
$\langle\lambda\rangle$, and the powers of $|x-y|$ and lower-order
boundary terms are controlled as above. The iteration and induction
in the proof of Lemma~\ref{lem:check-mj} give
\eqref{eq:high-preliminary-center-derivatives} on $(-\infty,x_L]$.
\end{proof}

For $\lambda\in S_{\tau,>N}$ and $j=2,3$, \eqref{eq:high-phase-reflection}
gives the reflected preliminary modes
\[
 \begin{aligned}
 \check{\boldf}_{\mathsf{h},j}^-(x,\lambda)
 &:=D_{3,1}\check{\boldf}_{\mathsf{h},j}^+(-x,-\lambda)
 =e^{\phi_j^-}\check{\boldm}_{\mathsf{h},j}^-(x,\lambda),\\
 \check{\boldm}_{\mathsf{h},j}^-(x,\lambda)
 &:=D_{3,1}\check{\boldm}_{\mathsf{h},j}^+(-x,-\lambda).
 \end{aligned}
\]

\begin{cor}
For $\lambda\in S_{\tau,>N}$ and $j=2,3$, the functions
$\check{\boldf}_{\mathsf{h},j}^-(x,\lambda)$ solve \eqref{eq:1st-order-ODE} and are analytic in $\lambda$ for each fixed $x$.
The corresponding factors satisfy $\lim\limits_{x\to+\infty}\check{\boldm}_{\mathsf{h},j}^-(x,\lambda)=\bv_j(\lambda)$.
Moreover, for all $m,n\in\N$,
\begin{equation}\label{eq:high-reflected-preliminary-center-derivatives}
 \left|\partial_\lambda^m\partial_x^n
       (\check{\boldm}_{\mathsf{h},j}^-(x,\lambda)-\bv_j(\lambda))\right|
 \lesssim_{\epsilon,m,n,x_L}\langle\lambda\rangle^n e^{-C\epsilon^{1/2}x}, \qquad x\ge0 .
\end{equation}
\end{cor}

We need the following connection formulas to correct
$\check{\boldf}_{\mathsf{h},j}^+$.

\begin{lem}\label{lem:high-center-correction}
For $\lambda\in S_{\tau,>N}$, there exist unique analytic coefficients
$\widehat c_{jk}=\widehat c_{jk}(\lambda)\in\C$ for $j=2,3$ and
$1\le k\le4$ such that
\begin{align}
 \check{\boldf}_{\mathsf{h},j}^+
 &=\widehat c_{j1}\boldf_{\mathsf{h},1}
   +\sum_{k=2}^3\widehat c_{jk}\check{\boldf}_{\mathsf{h},k}^-
   +\widehat c_{j4}\frac{\boldf_{\mathsf{h},4}}{D(-\lambda)},
   \qquad j=2,3,\label{eq:high-preliminary-center-connection}\\
 \widehat c_{j4}(\lambda)
 &=\lim_{x\to+\infty}e^{-\phi_4^-(x,\lambda)}
       \widehat{\bw}_4(x,\lambda)^T\check{\boldf}_{\mathsf{h},j}^+(x,\lambda).
       \label{eq:high-fourth-center-coefficient}
\end{align}
Moreover, $|D(-\lambda)|$ is bounded away from zero. Hence, for $j=2,3$, the functions
\begin{equation*}
  \widehat\kappa_j(\lambda):=
    \frac{\widehat c_{j4}(\lambda)}{D(-\lambda)}
\end{equation*}
are analytic in $\lambda$, and for every $m\ge0$,
\begin{equation}\label{eq:high-connection-derivatives}
 \sup_{j,k}\sup_{\lambda\in S_{\tau,>N}}
 \big(|\p_\lambda^m\widehat c_{jk}(\lambda)|
      +|\p_\lambda^m\widehat\kappa_j(\lambda)|\big)
 \lesssim_{m,\epsilon}1 .
\end{equation}
For $m=0$, the constant is independent of $\epsilon$.
\end{lem}
\begin{proof}
The existence, uniqueness and analyticity of $\widehat c_{jk}$ are standard
since the four columns on the right of \eqref{eq:high-preliminary-center-connection}
form a basis by their right endpoint normalizations. Multiplying
\eqref{eq:high-preliminary-center-connection} by
$e^{-\phi_4^-}\widehat{\bw}_4^T$ and taking $x\to+\infty$ gives
\eqref{eq:high-fourth-center-coefficient} by \eqref{eq:high-jost-scattering-error}.
Pairing with
$\bg_{\mathsf{h},4}$ and $\bg_{\mathsf{h},1}$ gives, by the exponential
gaps and reflection,
\[
 \widehat c_{j4}(\lambda)=\bg_{\mathsf{h},4}(x,\lambda)^T
     \check{\boldf}_{\mathsf{h},j}^+(x,\lambda),\qquad
 \widehat c_{j1}(\lambda)=-\sum_{k=2}^3
     \widehat c_{jk}(\lambda)\widehat\kappa_k(-\lambda).
\]

By Corollary~\ref{cor:high-freq-evans}, $\widehat\kappa_j$ is analytic.
At $x=0$, \eqref{eq:high-algebraic-symbol-bounds}, \eqref{eq:high-phase-correction},
\eqref{eq:high-jost-mixed-bounds}--\eqref{eq:g_h4-bound},
\eqref{eq:high-reflected-preliminary-center-derivatives} and reflection
bound the columns, $\bg_{\mathsf{h},4}$ and their spectral derivatives.
For the preliminary columns, the order-zero bounds are uniform in
$\epsilon$ by \eqref{eq:high-preliminary-center-uniform} and variation
of constants in the varying basis on $[x_L,0]$, where
$\Re\hmu_k=O(1)$ and $x_L$ is fixed independently of $\epsilon$ and $\lambda$.
By Abel's identity, \eqref{eq:high-basis-uniform} and
\eqref{eq:Evans-high-bound},
\[
 \big|\det(\boldf_{\mathsf{h},1},\check{\boldf}_{\mathsf{h},2}^-,
     \check{\boldf}_{\mathsf{h},3}^-,\boldf_{\mathsf{h},4})(0,\lambda)\big|
 =\frac{c^2-K}{J(0)}e^{\sum_{k=1}^4\Re\phi_k^-(0,\lambda)}
       \big|D(-\lambda)\det\widehat{\bV}^\infty\big|\gtrsim 1 .
\]
We evaluate both Cramer's formulas and the pairing for $\widehat c_{j4}$ at $x=0$.
Differentiating these identities with respect to $\lambda$ gives \eqref{eq:high-connection-derivatives}.
\end{proof}

For $\lambda\in S_{\tau,>N}$ and $j=2,3$, define the corrected center modes
\begin{equation}\label{eq:high-corrected-Jost}
 \boldf_{\mathsf{h},j}^+
   :=\check{\boldf}_{\mathsf{h},j}^+-\widehat\kappa_j\boldf_{\mathsf{h},4},
 \qquad \boldm_{\mathsf{h},j}^+:=e^{-\phi_j^+}\boldf_{\mathsf{h},j}^+ .
\end{equation}

\begin{lem}\label{lem:high-center-connection-estimates}
For $j,k=2,3$ and $\lambda\in S_{\tau,>N}$,
\begin{equation}\label{eq:high-corrected-right-expansion}
 \widehat c_{jk}-\delta_{kj}e^{\phi_j^+-\phi_j^-}
 =\int_\R e^{-\phi_k^-(y)}
       \widehat{\bw}_k(y)^T\widehat Q(y)\boldf_{\mathsf{h},j}^+(y)\,dy .
\end{equation}
Here $\phi_j^+-\phi_j^-$ is independent of $x$.
\end{lem}

\begin{proof}
On $x\le0$, \eqref{eq:high-connection-derivatives},
\eqref{eq:high-f4-distorted-bound} and the gap give
$|\widehat\kappa_j e^{-\phi_j^+}\boldf_{\mathsf{h},4}|
\lesssim \Theta^-(x)$.
The preliminary estimate then gives
$\boldm_{\mathsf{h},j}^+-\bv_j=O_\epsilon(\Theta^-(x))$ for $x\le0$.

Substituting \eqref{eq:high-preliminary-center-connection}
into \eqref{eq:high-corrected-Jost} gives
\begin{equation}\label{eq:high-corrected-via-preliminary-centers}
 \boldf_{\mathsf{h},j}^+
 =\widehat c_{j1}\boldf_{\mathsf{h},1}
  +\sum_{k=2}^3\widehat c_{jk}\check{\boldf}_{\mathsf{h},k}^-.
\end{equation}
On $x\ge0$, \eqref{eq:high-jost-mixed-bounds},
\eqref{eq:high-reflected-preliminary-center-derivatives} and the first-root gap give
$\boldm_{\mathsf{h},j}^+=O_\epsilon(e^{\Re(\mu_3-\mu_j)x})$ on the plus strip,
with $\mu_2$ in place of $\mu_3$ on the minus strip.

The equation for $\boldf_{\mathsf{h}, j}^+$ gives
\[
 \partial_x\!\left(e^{-\phi_k^-}\widehat{\bw}_k^T
                      \boldf_{\mathsf{h},j}^+\right)
 =e^{-\phi_k^-}\widehat{\bw}_k^T\widehat Q\boldf_{\mathsf{h},j}^+ .
\]
The center gap and \eqref{eq:high-algebraic-symbol-bounds} bound the
right-hand side by $O_\epsilon(e^{-C\sqrt\epsilon|x|})$. The estimate for $x\le0$
gives the limit $e^{\phi_j^+-\phi_j^-}\delta_{kj}$ at $-\infty$.
Applying \eqref{eq:high-reflected-preliminary-center-derivatives} in
\eqref{eq:high-corrected-via-preliminary-centers} gives the limit
$\widehat c_{jk}$ at $+\infty$. Integration gives
\eqref{eq:high-corrected-right-expansion}.
\end{proof}

We can gain an extra factor of $|\lambda|^{-1}$ in the remainder estimates for the corrected center modes, which is crucial in proving the mapping properties of the distorted Fourier transform
in Section~\ref{sec:dft-mapping}. For $j=2,3$, set
\[
 d_j(x):=\sqrt{\rho_c(x)}\,\frac{c+(-1)^j\sqrt K}{c-u_c(x)+(-1)^j\sqrt K}.
\]
\begin{lem}\label{lem:high-corrected-centers}
For $\lambda\in S_{\tau,>N}^+$ and $j=2,3$,
$\boldf_{\mathsf{h},j}^+$ lies in $\operatorname{span}
\{\boldf_{\mathsf{h},1},\check{\boldf}_{\mathsf{h},2}^-,
  \check{\boldf}_{\mathsf{h},3}^-\}$, solves \eqref{eq:1st-order-ODE}, and is analytic in $\lambda$.
The corresponding factor $\boldm_{\mathsf{h},j}^+$ satisfies
\begin{equation}\label{eq:high-corrected-left-normalization}
 \begin{aligned}
 \boldm_{\mathsf{h},j}^+
    &=\check{\boldm}_{\mathsf{h},j}^+
       -\widehat\kappa_j e^{\phi_4^+-\phi_j^+}\boldm_{\mathsf{h},4},\qquad
 \lim_{x\to-\infty}\boldm_{\mathsf{h},j}^+(x,\lambda)=\bv_j(\lambda).
 \end{aligned}
\end{equation}
Moreover, for $x\in\R$ and $m,n\in\N$,
\begin{equation}\label{eq:high-corrected-left-bounds}
e^{-\Re(\mu_3-\mu_j)x_+}\langle x_+\rangle^{-m}
 \left|\partial_\lambda^m\partial_x^n
           (\boldm_{\mathsf{h},j}^+-d_j\widehat{\bv}_j)\right|
 \lesssim_{\epsilon,m,n}|\lambda|^{n-1}\Theta^-(x).
\end{equation}
For $m=n=0$ the implicit constant is $O(\sqrt\epsilon)$. In particular,
$\|\boldm_{\mathsf{h},j}^+\|_\infty\lesssim1$ for $\lambda\in i\R$ with $|\lambda|>N$.
On $S_{\tau,>N}^-$ the estimates hold with $\mu_2$ in place of $\mu_3$.
\end{lem}

\begin{proof}
The first assertions and \eqref{eq:high-corrected-left-normalization} follow from
\eqref{eq:high-corrected-Jost}, \eqref{eq:high-corrected-via-preliminary-centers}
and the proof of Lemma~\ref{lem:high-center-connection-estimates}.
Integrating the coordinate equations following \eqref{eq:high-moving-remainder}
from $-\infty$ for $k=1,2,3$ and from $+\infty$ for $k=4$ gives
\eqref{eq:high-center-split-Volterra} for $\boldm_{\mathsf{h},j}^+$ with $x_L=+\infty$.

By Lemma~\ref{lem:tAinf-roots-high}, $|\partial_\lambda^p\hmu_k|\lesssim_p
|\lambda|^{1-p}$ for $p\ge1$. Together with the phase bounds and
$\Re(\mu_3-\mu_2)\le C\sqrt\epsilon/2$, this gives, for $p\in\N$,
\[
 e^{\Re(\mu_3-\mu_j)(y_+-x_+)}
 \left|\partial_\lambda^p e^{\int_y^x(\hmu_k-\hmu_j)\,ds}\right|
 \lesssim_p\langle x-y\rangle^p
 \begin{cases}
 e^{C\sqrt\epsilon|y|/2},&y\le x,\quad k=1,2,3,\\
 e^{-(y-x)/4},&x\le y,\quad k=4.
 \end{cases}
\]
Since $[(1+8m+y_+)/(1+8m+x_+)]^m\le e^{(y-x)_+/8}$,
\eqref{eq:high-algebraic-symbol-bounds} gives, uniformly in $m$,
\[
 \frac{e^{-\Re(\mu_3-\mu_j)x_+}|L_j h(x)|}{(1+8m+x_+)^m}
 \lesssim\sqrt\epsilon\,\Theta^-(x)
 \sup_{y\in\R}\frac{e^{-\Re(\mu_3-\mu_j)y_+}|h(y)|}{(1+8m+y_+)^m}.
\]

At $\lambda^{-1}=0$, \eqref{eq:tAinf-remainder}, \eqref{eq:tAinf-eigenvectors-high}
and \eqref{eq:tAinf-duals-high} give, with the upper sign for $j=2$,
\[
 \widehat{\bw}_j^T\widehat Q\widehat{\bv}_j
 =-\widehat{\bw}_j^T E L_c^{-1}\partial_x(L_cE^*\widehat{\bv}_j)
 =\frac{u_c'}{c-u_c\pm\sqrt K}+\frac{\rho_c'}{2\rho_c}=\frac{d_j'}{d_j}.
\]
For $k\ne j$, $|\hmu_k-\hmu_j|\asymp|\lambda|$. Thus smoothness in
$\lambda^{-1}$ as in Lemma~\ref{lem:matrix-bound-high} and
\eqref{eq:localized-solitary-wave} give, for $p=0,1$,
\[
 \left|\partial_\lambda^m
 (d_j\widehat{\bw}_j^T\widehat Q\widehat{\bv}_j-d_j')\right|
 +\left|\partial_\lambda^m\partial_x^p
 \frac{d_j\widehat{\bw}_k^T\widehat Q\widehat{\bv}_j}{\hmu_k-\hmu_j}\right|
 \lesssim_m\epsilon|\lambda|^{-1-m}e^{-C_*\sqrt\epsilon|x|}.
\]
In $L_j(d_j\widehat{\bv}_j)$ we subtract $\int_{-\infty}^x d_j'(y)\,dy=d_j(x)-1$
in the $j$th coordinate and integrate by parts once in $y$ for $k\ne j$.
The boundary terms at infinity vanish. Since $x-y\le x_++|y|$ for $y\le x$
and the fourth-root gap absorbs powers of $y-x$ for $y\ge x$, we obtain
\[
 e^{-\Re(\mu_3-\mu_j)x_+}
 \left|\partial_\lambda^m\big[(1-d_j)\widehat{\bv}_j+L_j(d_j\widehat{\bv}_j)\big]\right|
 \lesssim_{\epsilon,m}|\lambda|^{-1}\langle x_+\rangle^m\Theta^-(x),
\]
with an implicit constant $O(\sqrt\epsilon)$ for $m=0$. Now
\[
 \begin{aligned}
 (I-L_j)\partial_\lambda^m(\boldm_{\mathsf{h},j}^+-d_j\widehat{\bv}_j)
 &=\partial_\lambda^m\big[(1-d_j)\widehat{\bv}_j+L_j(d_j\widehat{\bv}_j)\big]\\
 &\quad+\sum_{p=1}^m\binom mp(\partial_\lambda^p L_j)
 \partial_\lambda^{m-p}(\boldm_{\mathsf{h},j}^+-d_j\widehat{\bv}_j).
 \end{aligned}
\]
By induction in $m$ the kernel bound gives the same estimate for each summand.
The weighted supremum is finite by \eqref{eq:high-corrected-via-preliminary-centers},
\eqref{eq:high-corrected-left-normalization} and the preliminary estimates.
Since $(1+8m+x_+)^m\asymp_m\langle x_+\rangle^m$, absorption gives
\eqref{eq:high-corrected-left-bounds} for $n=0$. Finally,
\[
 \partial_x(\boldm_{\mathsf{h},j}^+-d_j\widehat{\bv}_j)
 =(A-\hmu_j I_4)(\boldm_{\mathsf{h},j}^+-d_j\widehat{\bv}_j)
   +(Q_0-\partial_x)(d_j\widehat{\bv}_j).
\]
By \eqref{eq:high-algebraic-symbol-bounds} and \eqref{eq:localized-solitary-wave},
induction in $n$ gives \eqref{eq:high-corrected-left-bounds}.
On $S_{\tau,>N}^-$ replace $\mu_3$ by $\mu_2$.
\end{proof}

For $j=2,3$ we define the reflected center modes by
\[
 \boldf_{\mathsf{h},j}^-(x,\lambda)
 :=D_{3,1}\boldf_{\mathsf{h},j}^+(-x,-\lambda)
 =\check{\boldf}_{\mathsf{h},j}^--\widehat\kappa_j(-\lambda)\boldf_{\mathsf{h},1}
 =e^{\phi_j^-}\boldm_{\mathsf{h},j}^- .
\]

\begin{cor}\label{lem:jost-high-reflected-center}
For $\lambda\in S_{\tau,>N}^-$ and $j=2,3$, the center modes
$\boldf_{\mathsf{h},j}^-$ solve \eqref{eq:1st-order-ODE} and are
analytic in $\lambda$ for each fixed $x$, with
$\boldm_{\mathsf{h},j}^-\to\bv_j$ as $x\to+\infty$. Moreover, for
$m,n\in\N$ and $x\in\R$,
\begin{equation}\label{eq:high-reflected-center-tail}
 e^{-\Re(\mu_3-\mu_j)x_-}\langle x_-\rangle^{-m}
 \left|\partial_\lambda^m\partial_x^n
           (\boldm_{\mathsf{h},j}^--d_j\widehat{\bv}_j)\right|
 \lesssim_{\epsilon,m,n}|\lambda|^{n-1}\Theta^+(x).
\end{equation}
On $S_{\tau,>N}^+$ the estimates hold with $\mu_2$ in place of $\mu_3$.
\end{cor}
\begin{proof}
Use \eqref{eq:high-corrected-left-bounds} at $(-x,-\lambda)$,
Corollary~\ref{cor:high-root-reflection}(2), \eqref{eq:high-phase-reflection}
and $d_j(-x)=d_j(x)$.
\end{proof}

The corrected modes satisfy the connection formula
\begin{equation}\label{eq:high-corrected-center-connection}
 \boldf_{\mathsf{h},j}^+=\sum_{k=2}^3\widehat c_{jk}(\lambda)
                       \boldf_{\mathsf{h},k}^-,\qquad j=2,3 .
\end{equation}
Indeed, substitute
$\check{\boldf}_{\mathsf{h},k}^-
=\boldf_{\mathsf{h},k}^-+\widehat\kappa_k(-\lambda)\boldf_{\mathsf{h},1}$
in \eqref{eq:high-corrected-via-preliminary-centers} and use the
formula for $\widehat c_{j1}$ in Lemma~\ref{lem:high-center-correction}.

Finally, for $\lambda\in S_{\tau,>N}$, we define the $2\times 2$ scattering
matrix $\widehat S$ for center modes, analytic in $\lambda$, by
\[
 \widehat S(\lambda):= \begin{bmatrix}
  \widehat c_{22}(-\lambda) & \widehat c_{32}(-\lambda)\\
  \widehat c_{23}(-\lambda) & \widehat c_{33}(-\lambda)
 \end{bmatrix}.
\]

\begin{lem}\label{lem:high-corrected-center-connection}
For $\lambda\in i\R\cap S_{\tau,>N}$,
$\widehat S(-\lambda)=\widehat S^{-1}(\lambda)$, and
\begin{equation}\label{eq:high-corrected-center-matrix-connection}
 (\boldf_{\mathsf{h},2}^{-\nu},\boldf_{\mathsf{h},3}^{-\nu})
   =(\boldf_{\mathsf{h},2}^\nu,\boldf_{\mathsf{h},3}^\nu)\widehat S^\nu,
 \qquad \nu=\pm1 .
\end{equation}
\end{lem}

\begin{proof}
The proof follows that of Lemma~\ref{lem:low-corrected-center-connection}.
\end{proof}

\subsection{Wronskian and dual modes}\label{sec:jost-high-wronskian}

Next we compute the Wronskian and the duals of the Jost solutions constructed above. We use the scalar factors $\mathcal J$ and $\mathfrak c_-$ in
\eqref{eq:trace_integral-} and set
$\widehat a(\lambda):=(c^2-K)\mathfrak c_-(\lambda)\det\widehat{\bV}^\infty(\lambda)$. Both $\widehat a(\lambda)$ and $D(\lambda)$ have uniformly bounded spectral derivatives of every order. This follows from \eqref{eq:trace_integral-}, \eqref{eq:high-algebraic-symbol-bounds},
\eqref{eq:Evans-high-bound}, and $D(\lambda)=\bg_{\mathsf{h},1}^T(0,\lambda) \boldf_{\mathsf{h},1}(0,\lambda)$.

For $\lambda\in S_{\tau,>N}$, define the Wronskians by
\begin{equation*}
 W_{\mathsf{h}}^\pm(x,\lambda)
 :=\det\pb{\boldf_{\mathsf{h},1},\boldf_{\mathsf{h},2}^\pm,
           \boldf_{\mathsf{h},3}^\pm,\boldf_{\mathsf{h},4}}(x,\lambda).
\end{equation*}
We define the corresponding dual modes as follows. For $j=1,4$, set
\begin{equation}\label{eq:high-Z14-def}
 \boldf_{\mathsf{h},j}^{*,\pm}(x,\lambda)
 :=\frac{\star\pb{\boldf_{\mathsf{h},2}^\pm\wedge
        \boldf_{\mathsf{h},3}^\pm\wedge\boldf_{\mathsf{h},j}}(x,\lambda)}
         {\mathcal J(x,\lambda)}.
\end{equation}
For $j=2,3$, set
\begin{equation}\label{eq:high-Z23-def}
 \boldf_{\mathsf{h},j}^{*,\pm}(x,\lambda)
 :=\frac{\star\pb{\boldf_{\mathsf{h},j}^\pm\wedge
        \boldf_{\mathsf{h},1}\wedge\boldf_{\mathsf{h},4}}(x,\lambda)}
         {\mathcal J(x,\lambda)}.
\end{equation}
Here the Hodge star is defined in \eqref{eq:star-normalization}. These dual
modes satisfy the reflection formulas
\begin{equation}\label{eq:high-dual-minus-reflection}
 \begin{aligned}
 \boldf_{\mathsf{h},1}^{*,-}(x,\lambda)
   &=-D_{3,1}\boldf_{\mathsf{h},4}^{*,+}(-x,-\lambda),\qquad
 \boldf_{\mathsf{h},4}^{*,-}(x,\lambda)
   =-D_{3,1}\boldf_{\mathsf{h},1}^{*,+}(-x,-\lambda),\\
 \boldf_{\mathsf{h},j}^{*,-}(x,\lambda)
   &=D_{3,1}\boldf_{\mathsf{h},j}^{*,+}(-x,-\lambda),\qquad j=2,3,
 \end{aligned}
\end{equation}
since $\mathcal J(-x,-\lambda)=\mathcal J(x,\lambda)$ and
$\det D_{3,1}=-1$. Consequently,
\begin{equation*}
 W_{\mathsf{h}}^-(x,\lambda)=W_{\mathsf{h}}^+(-x,-\lambda).
\end{equation*}

\begin{lem}\label{lem:Wronskian-high}
The vectors in \eqref{eq:high-Z14-def}--\eqref{eq:high-Z23-def} solve the
adjoint equation \eqref{eq:1st-order-ODE-transposed}. Moreover,
\begin{equation}\label{eq:high-four-Wronskians}
 \boldf_{\mathsf{h},4}^{*,+}(x,\lambda)=-\widehat a(\lambda)\bg_{\mathsf{h},1}(x,\lambda),
 \qquad W_{\mathsf{h}}^+(x,\lambda)=\widehat a(\lambda)D(\lambda)\mathcal J(x,\lambda).
\end{equation}
In particular, $\boldf_{\mathsf{h},4}^{*,+}$ satisfies the corresponding
asymptotic bound in \eqref{eq:g_h1-bound}, and $W_{\mathsf{h}}^+$ is
nonzero on $S_{\tau,>N}$. The corresponding statements for
$\boldf_{\mathsf{h},1}^{*,-}$ and $W_{\mathsf{h}}^-$ follow by reflection.
\end{lem}

\begin{proof}
As in the proof of Lemma~\ref{lem:Wronskian-corrected},
$\operatorname{tr}A=\p_x\log\mathcal J$, so the definition of the Hodge star
gives the adjoint equations. As $x\to-\infty$, the leading term of
$\star(\boldf_{\mathsf{h},2}^+\wedge\boldf_{\mathsf{h},3}^+\wedge
\boldf_{\mathsf{h},4})$ is
$-e^{\phi_2^++\phi_3^++\phi_4^+}\det\widehat{\bV}^\infty\,\widehat{\bw}_1^\infty$
by \eqref{eq:star-cofactor}. Since $\sum_k\hmu_k=2\lambda(c-u_c)/J$,
\eqref{eq:high-phases} and \eqref{eq:trace_integral-} give
\begin{equation}\label{eq:high-trace-limit}
 \frac{e^{\sum_{k=1}^4\phi_k^+(x,\lambda)}}{\mathcal J(x,\lambda)}
 =J(x)\mathfrak c_-(\lambda)
 \longrightarrow(c^2-K)\mathfrak c_-(\lambda),
 \quad x\to-\infty.
\end{equation}
This gives the first identity in \eqref{eq:high-four-Wronskians} by
uniqueness in Lemma~\ref{lem:jost-high-adjoint}, and pairing with
$\boldf_{\mathsf{h},1}$ gives the second.
\end{proof}

\begin{lem}
Decrease $\tau$ if necessary.\label{lem:high-dual-mode-bounds}
\begin{enumerate}[left=0em,beginpenalty=10000]
\item For $\nu=\pm1$ and $\lambda\in S_{\tau,>N}^\nu$,
\begin{equation}\label{eq:high-normalized-center-duals}
 \begin{aligned}
 \frac{e^{\phi_3^\nu}\boldf_{\mathsf{h},2}^{*,\nu}}{\widehat a(\nu\lambda)D(\nu\lambda)}
 &=d_3^{-1}\widehat{\bw}_3+\mathbf R_{\mathsf{h},2}^\nu,\\
 \frac{e^{\phi_2^\nu}\boldf_{\mathsf{h},3}^{*,\nu}}{\widehat a(\nu\lambda)D(\nu\lambda)}
 &=-d_2^{-1}\widehat{\bw}_2+\mathbf R_{\mathsf{h},3}^\nu,
 \end{aligned}
\end{equation}
where the remainders are analytic in $\lambda$ for fixed $x$ and satisfy,
for $m,n\in\N$ and $x\in\R$,
\begin{equation}\label{eq:high-dual-distorted-bounds}
 \begin{aligned}
 |\p_x^n\p_\lambda^m\mathbf R_{\mathsf{h},2}^\nu|
 &\lesssim_{\epsilon,m,n}|\lambda|^{n-1}
   \Theta^{-\nu}(x)\langle x_\nu\rangle^m e^{\Re(\mu_3-\mu_2)x_\nu},\\
 |\p_x^n\p_\lambda^m\mathbf R_{\mathsf{h},3}^\nu|
 &\lesssim_{\epsilon,m,n}|\lambda|^{n-1}
   \Theta^{-\nu}(x)\langle x_\nu\rangle^m .
 \end{aligned}
\end{equation}

\item For $m,n\in\N$ and $x\in\R$,
\begin{equation}\label{eq:high-extreme-dual-remainders}
 \begin{aligned}
 \big|\p_x^n\p_\lambda^m
   (e^{\phi_4^+}\boldf_{\mathsf{h},1}^{*,+}-\widehat a(\lambda)D(\lambda)
                                  \widehat{\bw}_4^\infty)\big|
 &\lesssim_{m,n}\langle\lambda\rangle^n\sqrt\epsilon\,\Theta^-(x),
             &&\lambda\in S_{\tau,>N}^+,\\
 \big|\p_x^n\p_\lambda^m
   (e^{\phi_1^-}\boldf_{\mathsf{h},4}^{*,-}+\widehat a(-\lambda)D(-\lambda)
                                  \widehat{\bw}_1^\infty)\big|
 &\lesssim_{m,n}\langle\lambda\rangle^n\sqrt\epsilon\,\Theta^+(x),
             &&\lambda\in S_{\tau,>N}^-.
 \end{aligned}
\end{equation}
\end{enumerate}
\end{lem}

\begin{proof}
Since $\widehat a(\nu\lambda)D(\nu\lambda)\ne0$,
$\mathbf R_{\mathsf{h},j}^\nu(x,\cdot)$ is analytic. We only prove the
$\nu=+1$ case. The case $\nu=-1$ follows by
\eqref{eq:high-phase-reflection}, \eqref{eq:high-dual-minus-reflection}
and Corollary~\ref{cor:high-root-reflection}(2).

For $j=2,3$, we study \eqref{eq:high-normalized-center-duals} by setting
\[
 \bz:=\frac{(-1)^{j+1}e^{\phi_j^+}\boldf_{\mathsf{h},5-j}^{*,+}}
             {\widehat a(\lambda)D(\lambda)}.
\]
Factoring out the phases in \eqref{eq:high-Z23-def} and using
\eqref{eq:star-cofactor} and \eqref{eq:high-trace-limit}, we obtain
\[
 \begin{aligned}
 \bz-\bw_j&=O_\epsilon(\Theta^-(x)),&&x\le0,\\
 |\bz|&\lesssim|\boldm_{\mathsf{h},5-j}^+|
 \lesssim e^{\Re(\mu_j-\mu_2)x},&&x\ge0,\quad \lambda\in S_{\tau,>N}^+ .
 \end{aligned}
\]
By \eqref{eq:high-jost-scattering-error}, \eqref{eq:high-f4-distorted-bound}
and \eqref{eq:high-corrected-left-bounds}, differentiating these products
$m$ times in $\lambda$ gives the same bounds with an additional factor
$C_{\epsilon,m}\langle x_+\rangle^m$. On $S_{\tau,>N}^-$ replace $\mu_2$
by $\mu_3$.

Since $e^{-\phi_j^+}\bz$ solves the adjoint equation, \eqref{eq:high-moving-remainder} gives
\[
 (\partial_x+\hmu_k-\hmu_j)(\widehat{\bv}_k^T\bz)
 =-\sum_{\ell=1}^4
 (\widehat{\bw}_\ell^T\widehat Q\widehat{\bv}_k)(\widehat{\bv}_\ell^T\bz).
\]
We integrate from $-\infty$ for $k=2,3,4$ and from $+\infty$ for $k=1$.
At $\lambda^{-1}=0$, the computation in Lemma~\ref{lem:high-corrected-centers} gives
\[
 -\widehat{\bw}_j^T\widehat Q\widehat{\bv}_j
 =-\frac{d_j'}{d_j}=\frac{(d_j^{-1})'}{d_j^{-1}}.
\]
For $k\ne j$ the same integration by parts applies with
$d_j\widehat{\bw}_k^T\widehat Q\widehat{\bv}_j$ replaced by
$-d_j^{-1}\widehat{\bw}_j^T\widehat Q\widehat{\bv}_k$ and
$\hmu_k-\hmu_j$ by $\hmu_j-\hmu_k$. The same induction gives
\[
 e^{-\Re(\mu_j-\mu_2)x_+}\langle x_+\rangle^{-m}
 |\partial_\lambda^m\partial_x^n(\bz-d_j^{-1}\widehat{\bw}_j)|
 \lesssim_{\epsilon,m,n}|\lambda|^{n-1}\Theta^-(x)
\]
on $S_{\tau,>N}^+$, proving \eqref{eq:high-dual-distorted-bounds}.

For $\boldf_{\mathsf{h},1}^{*,+}$, expanding \eqref{eq:high-Z14-def} by
\eqref{eq:high-corrected-center-connection} and using
\eqref{eq:high-four-Wronskians} and reflection give
\[
 \boldf_{\mathsf{h},1}^{*,+}
 =\frac{W_{\mathsf{h}}^+}{W_{\mathsf{h}}^-}\boldf_{\mathsf{h},1}^{*,-}
 =\frac{\widehat a(\lambda)D(\lambda)}{D(-\lambda)}\bg_{\mathsf{h},4}.
\]
The reflected estimate in \eqref{eq:high-exponential-adjoint-endpoints},
after multiplication by the $x$-independent factor
$e^{\phi_4^+-\phi_4^-}$, gives \eqref{eq:high-extreme-dual-remainders}.
\end{proof}

Finally, on the imaginary overlap, the pairings of any bounded solution with the two extreme adjoint modes
vanish because each adjoint mode decays at its normalization endpoint. In the Jost basis given by
\eqref{eq:high-four-Wronskians} and reflection, the Evans pairings eliminate
the exponential coefficients since $D(\pm\lambda)\ne0$. Comparing the
endpoint normalizations by \eqref{eq:tAinf-basis-limits} then gives, for
$\nu=\pm1$ and $\lambda\in i\R\cap S_{\tau,>N}\cap S_{\tau,2N}$,
\begin{equation}\label{eq:high-low-full-Jost-matching}
 \boldf_{\mathsf{h},j}=(1-\mu_j^2)\boldf_j, \quad j=1,4,\qquad
 \boldf_{\mathsf{h},j}^\nu=\nu\lambda^{-1}\boldf_j^\nu, \quad j=2,3,\qquad
 S(\lambda)=\widehat S(\lambda).
\end{equation}
The last identity follows by substituting the center-mode relation into
\eqref{eq:high-corrected-center-matrix-connection} and comparing with
\eqref{eq:low-corrected-center-connection}.
Substitution in the definition of $\widehat a$ and
\eqref{eq:high-Z23-def} gives
\begin{equation}\label{eq:high-low-Hodge-matching}
 \widehat a=(1-\mu_1^2)(1-\mu_4^2)a,\qquad
 \boldf_{\mathsf{h},j}^{*,\nu}
   =(1-\mu_1^2)(1-\mu_4^2)\nu\lambda^{-1}\boldf_j^{*,\nu},\quad j=2,3 .
\end{equation}
These identities extend by analyticity to a common neighborhood of each
closed segment of the overlap.

\section{Distorted Fourier theory}\label{sec:dft}
\label{sec:dft-orthogonality}

We first compute the Green kernels in terms of the Jost solutions of
Sections~\ref{sec:jost-low} and~\ref{sec:jost-high}. We then use the
boundary values of the resolvent to derive the distorted Fourier
representation of $e^{t\cL_c}$.

For $\sigma\in\R$, let
\[
 \begin{aligned}
 L^2_\sigma&:=\{F:\langle x\rangle^\sigma F\in L^2(\R;\C^d)\},
 &\|F\|_{L^2_\sigma}&:=\|\langle x\rangle^\sigma F\|_2,\\
 H^1_\sigma&:=\{F:\langle x\rangle^\sigma F\in H^1(\R;\C^d)\},
 &\|F\|_{H^1_\sigma}&:=\|\langle x\rangle^\sigma F\|_{H^1}.
 \end{aligned}
\]
Here $d=2$ for $\cL_c$ and $d=4$ for the first-order system.
For $\sigma>1/2$, $L^2_\sigma\subset L^1$. The dual modes in
\eqref{eq:dual_internal_modes} are bounded, and $\bY_0,\bY_1\in L^2_\sigma$
by \eqref{eq:localized-solitary-wave} and \eqref{eq:profile-c-derivative-bound}.
Hence \eqref{eq:root-projections-stone} extends $P_0$ and $P_\pm$ to
bounded operators on $L^2_\sigma$. We define
\begin{equation}\label{eq:dft-complete-orthogonality}
 \mathcal X_\sigma
 :=\{F\in L^2_\sigma:
       \langle F,\bY_1^*\rangle
       =\langle F,\bY_{0,+}^*\rangle=0\}.
\end{equation}
Thus $\mathcal X_\sigma$ is closed. Put
$\mathscr S_\perp:=\cS(\R)^2\cap\mathcal X_\sigma$.

\subsection{Resolvents and limiting absorption}\label{sec:dft-resolvent}\label{sec:high-Jost-resolvent}

Choose $N$ and $\tau$ as in Sections~\ref{sec:jost-low} and~\ref{sec:jost-high}.
For $\pm\Re\lambda>0$, write
\[
 \cR^\pm(\lambda):=(\lambda-\cL_c)^{-1},\qquad
 \bR^\pm(\lambda):=\big(\frac{d}{dx}-A(\cdot,\lambda)\big)^{-1}
\]
and denote their kernels by $\cK^\pm(\lambda;x,y)$ and
$\mathbf G^\pm(\lambda;x,y)$, respectively. At $\lambda=i\eta\ne0$
the superscripts denote the limits from the corresponding half-planes.
By \eqref{eq:inhomogeneous-first-order}, the equation $(\lambda-\cL_c)Y=F$
is equivalent to $(\partial_x-A)TY=-EL_c^{-1}F$. Since $E^*TY=Y$,
\begin{equation}\label{eq:physical-vs-ODE-resolvent-dft}
 \cR^\pm(\lambda)=-E^*\bR^\pm(\lambda)EL_c^{-1}, \qquad \cK^\pm(\lambda;x,y)=-E^*\mathbf G^\pm(\lambda;x,y)EL_c^{-1}(y).
\end{equation}

\begin{lem}\label{lem:Jost-Green-kernel}
Let $x\ne y$. We suppress $\lambda$ in the Jost solutions and their duals.
\begin{enumerate}[left=0em]
\item For $\lambda\in S_{\tau,2N}^\pm\setminus\{0\}$, 
\begin{equation}\label{eq:dft-global-outgoing-kernels}
 \begin{aligned}
 \mathbf G^+(\lambda;x,y)
 &=\begin{cases}
 \dfrac{\boldf_1(x)\bg_1(y)^T}{D(\lambda)}, & y<x,\\[6pt]
 \dfrac{\boldf_2^+(x)\boldf_3^{*,+}(y)^T-\boldf_3^+(x)\boldf_2^{*,+}(y)^T}
       {\lambda^2a(\lambda)D(\lambda)}
 -\dfrac{\boldf_4(x)\bg_4(y)^T}{D(-\lambda)}, & x<y,
 \end{cases}\\[6pt]
 \mathbf G^-(\lambda;x,y)
 &=\begin{cases}
 \dfrac{\boldf_1(x)\bg_1(y)^T}{D(\lambda)}
 +\dfrac{-\boldf_2^-(x)\boldf_3^{*,-}(y)^T+\boldf_3^-(x)\boldf_2^{*,-}(y)^T}
       {\lambda^2a(-\lambda)D(-\lambda)}, & y<x,\\[6pt]
 -\dfrac{\boldf_4(x)\bg_4(y)^T}{D(-\lambda)}, & x<y .
 \end{cases}
 \end{aligned}
\end{equation}
Moreover, for $\lambda=i\eta$ with $0<|\eta|\le2N$,
\begin{equation}\label{eq:dft-direct-Jost-jump}
 \mathbf G^+(\lambda;x,y)-\mathbf G^-(\lambda;x,y)
 =\frac{\boldf_2^\nu(x)\boldf_3^{*,\nu}(y)^T-\boldf_3^\nu(x)\boldf_2^{*,\nu}(y)^T}
       {\lambda^2a(\nu\lambda)D(\nu\lambda)},
 \qquad \nu=\pm1 .
\end{equation}

\item For $\lambda\in S_{\tau,>N}^\pm$,
\begin{equation}\label{eq:high-outgoing-kernels}
 \begin{aligned}
 \mathbf G^+(\lambda;x,y)
 &=\begin{cases}
 \dfrac{\boldf_{\mathsf{h},1}(x)\bg_{\mathsf{h},1}(y)^T}{D(\lambda)}, & y<x,\\[6pt]
 \dfrac{\boldf_{\mathsf{h},2}^+(x)\boldf_{\mathsf{h},3}^{*,+}(y)^T
       -\boldf_{\mathsf{h},3}^+(x)\boldf_{\mathsf{h},2}^{*,+}(y)^T}
       {\widehat a(\lambda)D(\lambda)}
 -\dfrac{\boldf_{\mathsf{h},4}(x)\bg_{\mathsf{h},4}(y)^T}{D(-\lambda)}, & x<y,
 \end{cases}\\[6pt]
 \mathbf G^-(\lambda;x,y)
 &=\begin{cases}
 \dfrac{\boldf_{\mathsf{h},1}(x)\bg_{\mathsf{h},1}(y)^T}{D(\lambda)}
 -\dfrac{\boldf_{\mathsf{h},2}^-(x)\boldf_{\mathsf{h},3}^{*,-}(y)^T
       -\boldf_{\mathsf{h},3}^-(x)\boldf_{\mathsf{h},2}^{*,-}(y)^T}
       {\widehat a(-\lambda)D(-\lambda)}, & y<x,\\[6pt]
 -\dfrac{\boldf_{\mathsf{h},4}(x)\bg_{\mathsf{h},4}(y)^T}{D(-\lambda)}, & x<y .
 \end{cases}
 \end{aligned}
\end{equation}
Moreover, for $\lambda=i\eta$ with $|\eta|>N$,
\begin{equation}\label{eq:dft-high-Jost-jump}
 \mathbf G^+(\lambda;x,y)-\mathbf G^-(\lambda;x,y)
 =\frac{\boldf_{\mathsf{h},2}^\nu(x)\boldf_{\mathsf{h},3}^{*,\nu}(y)^T
       -\boldf_{\mathsf{h},3}^\nu(x)\boldf_{\mathsf{h},2}^{*,\nu}(y)^T}
       {\widehat a(\nu\lambda)D(\nu\lambda)},
 \qquad \nu=\pm1 .
\end{equation}
\end{enumerate}
\end{lem}

\begin{proof}
By Lemmas~\ref{lem:Wronskian-corrected} and~\ref{lem:Wronskian-high},
the Wronskians are nonzero for $\lambda\ne0$ in the respective
half-strips. The cofactor formula gives
\begin{equation}\label{eq:dft-jost-inverse-transposes}
 \begin{aligned}
  (\boldf_1,\boldf_2^\nu,\boldf_3^\nu,\boldf_4)^{-T}
  &=\left(
     \frac{\bg_1}{D(\lambda)},\
     \frac{-\boldf_3^{*,\nu}}{\lambda^2 a(\nu\lambda)D(\nu\lambda)},\
     \frac{\boldf_2^{*,\nu}}{\lambda^2 a(\nu\lambda)D(\nu\lambda)},\
     \frac{\bg_4}{D(-\lambda)}
     \right),\\[2mm]
  (\boldf_{\mathsf{h},1},\boldf_{\mathsf{h},2}^\nu,
    \boldf_{\mathsf{h},3}^\nu,\boldf_{\mathsf{h},4})^{-T}
  &=\left(
     \frac{\bg_{\mathsf{h},1}}{D(\lambda)},\
     \frac{-\boldf_{\mathsf{h},3}^{*,\nu}}{\widehat a(\nu\lambda)D(\nu\lambda)},\
     \frac{\boldf_{\mathsf{h},2}^{*,\nu}}{\widehat a(\nu\lambda)D(\nu\lambda)},\
     \frac{\bg_{\mathsf{h},4}}{D(-\lambda)}
     \right).
 \end{aligned}
\end{equation}
The variation-of-constants formula gives $\mathbf G^+$ in
\eqref{eq:dft-global-outgoing-kernels} and \eqref{eq:high-outgoing-kernels},
with
\[
 \mathbf G^+(\lambda;y^+,y)-\mathbf G^+(\lambda;y^-,y)=I_4 .
\]
By reflection,
\begin{equation}\label{eq:Green-reflection-dft}
 \mathbf G^-(\lambda;x,y)=-D_{3,1}\mathbf G^+(-\lambda;-x,-y)D_{3,1}.
\end{equation}
For fixed $x\ne y$, both kernels extend continuously to $\lambda=i\eta\ne0$.
Subtracting \eqref{eq:low-corrected-center-connection} and
\eqref{eq:high-corrected-center-matrix-connection} for $\lambda\in i\R \setminus \{0\}$ gives
\eqref{eq:dft-direct-Jost-jump} and \eqref{eq:dft-high-Jost-jump}. For $N<|\eta|\le2N$, the two formulas give the same Green function by
\eqref{eq:high-low-full-Jost-matching} and \eqref{eq:high-low-Hodge-matching}.
\end{proof}

\begin{lem}\label{lem:dft-Green-bounds}
For $\delta>0$, $\lambda\in S_\tau^\pm$ with $|\lambda|\ge\delta$, and
$x\ne y$,
\begin{equation}\label{eq:dft-Green-bound-away-zero}
 |\mathbf G^\pm(\lambda;x,y)|+|\cK^\pm(\lambda;x,y)|
 \lesssim_{\epsilon,\delta} e^{-c_0|\Re\lambda|\,|x-y|}.
\end{equation}
Here $c_0>0$ may depend on $\epsilon$ and $\delta$.
\end{lem}

\begin{proof}
By \eqref{eq:physical-vs-ODE-resolvent-dft} and \eqref{eq:Green-reflection-dft},
it suffices to bound $\mathbf G^+$ for $\lambda\in S_\tau^+$, $|\lambda|\ge\delta$.

Suppose $|\lambda|\le N$. Corollary~\ref{cor:root-reflection},
\eqref{eq:D_plus_derivative} and \eqref{eq:bounded-axis-derivatives} give
\[
 \lim_{\upsilon\downarrow0}\frac{\Re\mu_j(\upsilon+i\xi)}{\upsilon}
 =\mu_j'(i\xi)>0,\qquad j=2,3,\quad |\xi|\le N .
\]
Thus $\min\{-\Re\mu_1,\Re\mu_2,\Re\mu_3,\Re\mu_4\}\ge c_0\Re\lambda$
by Lemma~\ref{lem-splitting-roots-of-d(mu)} and compactness.
By \eqref{eq:bound_m_1}, \eqref{eq:strip-extreme-dual-endpoints}
and Proposition~\ref{prop-evans-zero},
$\|\boldm_1\|_\infty+\|e^{\mu_1s}\bg_1\|_\infty+|D(\lambda)|^{-1}
\lesssim_{\epsilon,\delta}1$.
For $y<x$, \eqref{eq:dft-global-outgoing-kernels} gives
\[
 |\mathbf G^+(\lambda;x,y)|\lesssim_{\epsilon,\delta}
 e^{\Re\mu_1(x-y)}\le e^{-c_0\Re\lambda(x-y)} .
\]

For $x<y$, let $\by(s):=\mathbf G^+(\lambda;s,y)h$, $s<y$, $|h|=1$.
By \eqref{eq:dft-global-outgoing-kernels}, \eqref{eq:dft-jost-inverse-transposes}
and the jump at $y$,
\[
 \bg_1^T\by=0,\qquad \bg_1^T\boldf_1=D(\lambda),\qquad
 \boldm_1(y)\wedge\by(y^-)=-\boldm_1(y)\wedge h .
\]
Hence
\[
 D(\lambda)\by=(\by\boldm_1^T-\boldm_1\by^T)e^{\mu_1s}\bg_1,\qquad
 |\by|\lesssim_{\epsilon,\delta}|\boldm_1\wedge\by| .
\]
By \eqref{eq:diag-A-infty}, \eqref{eq:equations-distorted-factor} and $\by'=A\by$,
the equation for $\bW^T\boldm_1\wedge\bW^T\by$ has diagonal part
$\operatorname{diag}_{j<k}(\mu_j+\mu_k-\mu_1)$ and perturbation
\[
 v\wedge w\longmapsto(\bW^TQ\bV v)\wedge w+v\wedge(\bW^TQ\bV w).
\]
Since $\min_{j<k}\Re(\mu_j+\mu_k-\mu_1)=\min_{k\ge2}\Re\mu_k$,
\[
 \tfrac12\partial_s|\bW^T\boldm_1\wedge\bW^T\by|^2
 \ge (c_0\Re\lambda-2\|\bW^TQ\bV\|)\,|\bW^T\boldm_1\wedge\bW^T\by|^2 .
\]
Since $\|\bV\|+\|\bW\|+\|Q\|_{L^1}\lesssim_{\epsilon,\delta}1$ by
\eqref{eq:Q-bounds} and compactness, integration from $x$ to $y$ gives
\begin{equation}\label{eq:dft-constrained-Green}
 |\by(x)|\lesssim_{\epsilon,\delta}
 e^{-c_0\Re\lambda(y-x)}|\boldm_1(y)\wedge h|
 \lesssim_{\epsilon,\delta}e^{-c_0\Re\lambda(y-x)} .
\end{equation}

For $|\lambda|>N$, \eqref{eq:high-phase-correction},
\eqref{eq:high-jost-mixed-bounds}, \eqref{eq:g_h1-bound} and \eqref{eq:Evans-high-bound}
give $\|\boldm_{\mathsf h,1}\|_\infty+
\|e^{\phi_1^-}\bg_{\mathsf h,1}\|_\infty+|D(\lambda)|^{-1}\lesssim1$.
For $y<x$, \eqref{eq:high-outgoing-kernels} and Lemma~\ref{lem:tAinf-roots-high} give
\[
 |\mathbf G^+(\lambda;x,y)|\lesssim
 \exp\left(\int_y^x\Re\hmu_1(s,\lambda)\,ds\right)\le e^{-c_0\Re\lambda(x-y)} .
\]
For $x<y$, apply the exterior product estimate to
$\widehat{\bW}^{\,T}\boldm_{\mathsf h,1}\wedge\widehat{\bW}^{\,T}\by$.
By \eqref{eq:high-moving-remainder} and $\partial_s\phi_1^-=\hmu_1$,
the diagonal entries are $\hmu_j+\hmu_k-\hmu_1$.
Lemmas~\ref{lem:tAinf-roots-high} and~\ref{lem:matrix-bound-high} give
\[
 \min_{j<k}\Re(\hmu_j+\hmu_k-\hmu_1)\ge c_0\Re\lambda,\qquad
 \|\widehat{\bW}^{\,T}\widehat Q\widehat{\bV}\|_{L^1}\lesssim\sqrt\epsilon .
\]
Hence \eqref{eq:dft-constrained-Green} holds with $\boldm_{\mathsf h,1}$
in place of $\boldm_1$.
\end{proof}

\begin{lem}\label{lem:perturbed-resolvent}
Let $\sigma,\sigma'>1/2$ and $0<\delta<1$. For sufficiently
small $\epsilon>0$,
\begin{equation}\label{eq:perturbed-resolvent-away-zero}
 \sup_{\substack{\lambda\in S_\tau^\pm\\|\lambda|\ge\delta}}
 \|\bR^\pm(\lambda)\|_{L^2_\sigma\to L^2_{-\sigma'}}
 \lesssim_{\epsilon,\sigma,\sigma',\delta}1 .
\end{equation}
Moreover, for every $\eta\ne0$, the following limiting absorption principle holds
\begin{equation}\label{eq:perturbed-resolvent-boundary-values}
 \bR^\pm(i\eta)=\lim_{\upsilon\to0^+}\bR^\pm(\pm\upsilon+i\eta)
 \quad\text{in }\mathcal L(L^2_\sigma,L^2_{-\sigma'}),
\end{equation}
locally uniformly on $i\R\setminus\{0\}$. The same conclusions hold
for $\cR^\pm$.
\end{lem}

\begin{proof}
For $\lambda\in S_\tau^\pm$ with $|\lambda|\ge\delta$,
\eqref{eq:dft-Green-bound-away-zero} gives
\[
 \langle x\rangle^{-\sigma'}
 \bigl(|\mathbf G^\pm(\lambda;x,y)|+|\cK^\pm(\lambda;x,y)|\bigr)
 \langle y\rangle^{-\sigma}
 \lesssim_{\epsilon,\delta}\langle x\rangle^{-\sigma'}\langle y\rangle^{-\sigma}.
\]
Lemma~\ref{lem:Jost-Green-kernel}
and dominated convergence therefore give \eqref{eq:perturbed-resolvent-boundary-values}
in Hilbert--Schmidt norm for both kernels.
\end{proof}

\subsection{Zero-frequency expansions}
\label{sec:dft-zero}
Next, we compute the quantitative Laurent expansions of the resolvents at $\lambda=0$.

Let
\begin{equation*}
 A_n:=\int_\R\partial_cn_c\,dx,\qquad A_u:=\int_\R\partial_cu_c\,dx .
\end{equation*}
By \eqref{eq:dual_internal_modes},
\begin{equation}\label{eq:residue-difference-Stone}
 \bY_{0,+}^*-\bY_{0,-}^*
 =\epsilon^{5/4}\left[-\vartheta\binom{A_u}{A_n}
                  +2\vartheta_0\binom{u_c}{n_c}\right].
\end{equation}
By \eqref{eq:root-projections-stone} and \eqref{eq:dual-jordan-biorthogonality},
$P_\pm$ project $L^2_\sigma$ onto $\operatorname{span}\{\bY_0,\bY_1\}$
for $\sigma>1/2$, and
\[
 P_sP_t=P_t,\qquad P_sP_0=P_0P_s=P_0,\qquad P_0^2=0,
 \qquad s,t\in\{+,-\}.
\]

\begin{lem}\label{lem:zero-Laurent-resolvent}
Let $\sigma>3/2$ and $\sigma'>1/2$. For some $r_0,\gamma>0$
depending on $\epsilon$, we have in $\mathcal L(L^2_\sigma,L^2_{-\sigma'})$
\begin{equation}\label{eq:zero-Laurent-resolvent}
 \cR^\pm(\lambda)=\frac{P_0}{\lambda^2}
               +\frac{P_\pm}{\lambda}+\cR_{\rm reg}^\pm(\lambda),
 \qquad 0<|\lambda|\le r_0/2,\quad \pm\Re\lambda\ge0 .
\end{equation}
The remainders extend continuously to $\lambda=0$ in operator norm.
For $x\ne y$ their kernels satisfy
\begin{equation}\label{eq:zero-localized-remainder-bound}
 |\cK_{\rm reg}^\nu(\lambda;x,y)|
   \lesssim_\epsilon 1+e^{-\gamma|x|}(\nu y)_+,
 \qquad |\lambda|\le r_0/2,\quad \nu\Re\lambda\ge0,\quad \nu=\pm1 .
\end{equation}
Moreover, for $0<|\lambda|\le r_0/2$ and $\pm\Re\lambda\ge0$,
\begin{equation}\label{eq:one-sided-regular-resolvent}
 \cR^\pm(\lambda)(I-P_\pm)=\cR_{\rm reg}^\pm(\lambda).
\end{equation}
\end{lem}

\begin{proof}
By Proposition~\ref{prop-evans-zero}, Lemma~\ref{lem:detV-asymp} and
$\Re\mu_1(0)<0$, choose $0<r_0<\min\{\tau,N,1\}$ such that
\[
 \inf_{|\lambda|\le r_0}\left|\frac{a(\lambda)D(\lambda)}{\lambda^2}\right|>0,
 \qquad \sup_{|\lambda|\le r_0}\Re\mu_1(\lambda)\le-\gamma<0 .
\]
By \eqref{eq:dft-global-outgoing-kernels},
\[
 \mathbf G^+(\lambda;x,y)
 -\frac{\boldf_1(x,\lambda)\bg_1(y,\lambda)^T}{D(\lambda)}
\]
vanishes for $y<x$. For $x<y$ it solves the homogeneous equation in $x$
with value $-I_4$ at $y^-$. Since $A=A_0+\lambda A_1$, the difference
is entire in $\lambda$ for fixed $x\ne y$. Thus
\eqref{eq:physical-vs-ODE-resolvent-dft} and
\eqref{eq:asymp_Z4+_and_check-Wronskian} give
\begin{equation*}
 \lambda^2\cK^+(\lambda;x,y)
 =\frac{E^*\boldf_1(x,\lambda)\boldf_4^{*,+}(y,\lambda)^T E L_c^{-1}(y)}
        {a(\lambda)D(\lambda)/\lambda^2}
  +O_{\epsilon,x,y}(|\lambda|^2).
\end{equation*}
By reflection \eqref{eq:Green-reflection-dft}, $\lambda^2\cK^\nu$
is analytic on $|\lambda|\le r_0$ for both signs. Since
$E^*T=I_2$ and $L_c^{-T}E^*T^*=-I_2$, Lemmas~\ref{lem:internal-f14}
and~\ref{lem:internal-Z14} give, for $k=0,1$,
\begin{equation}\label{eq:dft-Jost-unidentified-principal}
 \left.\partial_\lambda^k(\lambda^2\cK^\nu)\right|_{\lambda=0}
 \in\operatorname{span}\big\{\bY_0(x)\bY_1^*(y)^T,\,
 \bY_1(x)\bY_1^*(y)^T,\,\bY_0(x)\bY_{0,\nu}^*(y)^T\big\}.
\end{equation}
The coefficients in this span are independent of $x,y$. Thus both
Laurent coefficients vanish on $\ker P_\nu$.

Denote the regular part of $\cK^\nu$ at zero by $\cK_{\rm reg}^\nu$.
For $y<x$, \eqref{eq:bound_m_1} and \eqref{eq:strip-extreme-dual-endpoints}
give, as in Lemma~\ref{lem:dft-Green-bounds},
\[
 |\lambda^2\cK^+(\lambda;x,y)|
 \lesssim_\epsilon e^{\Re\mu_1(\lambda)(x-y)}
 \lesssim_\epsilon e^{-\gamma(x-y)},\qquad |\lambda|\le r_0 .
\]
By Cauchy's estimate and reflection, for $\nu(x-y)>0$,
\begin{equation}\label{eq:dft-zero-regular-triangles}
 \sup_{|\lambda|\le r_0/2}|\cK_{\rm reg}^\nu(\lambda;x,y)|
 \le\frac{2}{r_0^2}\sup_{|z|=r_0}|z^2\cK^\nu(z;x,y)|
 \lesssim_\epsilon e^{-\gamma|x-y|}.
\end{equation}

Let $x<y$ and $\lambda=i\eta$, $0<|\eta|\le r_0/2$.
By \eqref{eq:dft-direct-Jost-jump} and \eqref{eq:Z23-def},
\begin{equation}\label{eq:dft-zero-axis-factorization}
 \lambda(\cK^+-\cK^-)
 =E^*\frac{\boldf_3^+(x)\check{\boldf}_2^{*,+}(y)^T
            -\boldf_2^+(x)\check{\boldf}_3^{*,+}(y)^T}
           {a(\lambda)D(\lambda)} E L_c^{-1}(y).
\end{equation}
For $j=2,3$, $\check{\boldf}_j^{*,+}/(aD)$ is analytic at zero by
\eqref{eq:check-Z23-vanishing}. Since $\Re\mu_2=\Re\mu_3=0$ by
Corollary~\ref{cor:root-reflection}(2),
\eqref{eq:bounded-normalized-center-duals} and
\eqref{eq:bounded-center-dual-remainders} give
\begin{equation}\label{eq:dft-zero-axis-duals}
 \left|\partial_\lambda^m
   \left(\frac{\check{\boldf}_j^{*,+}(y,\lambda)}{a(\lambda)D(\lambda)}\right)\right|
 \lesssim_\epsilon\langle y\rangle^m,\qquad m=0,1.
\end{equation}
By \eqref{eq:Jost-j-plus} and \eqref{eq:corrected-connection-formula},
\[
 \boldf_j^+=
 \begin{cases}
 -\kappa_j\boldf_4+\lambda\check{\boldf}_j^+,&x\le0,\\
 (\lambda c_{j1}+e^{2\beta\lambda/\alpha}\kappa_j)\boldf_1
    +\lambda\sum_{k=2}^3c_{jk}\check{\boldf}_k^-,&x>0 .
 \end{cases}
\]
By \eqref{eq:check_m_asymp}, \eqref{eq:check_m_j-asymp_bound},
\eqref{eq:bound_m_1} and \eqref{eq:bound_m_4}, for $m=0,1$,
\[
 \begin{aligned}
 |\check{\boldf}_j^+|+e^{\gamma|x|}|\partial_\lambda^m\boldf_4|
 &\lesssim_\epsilon 1,\qquad x\le0,\\
 |\check{\boldf}_j^-|+e^{\gamma|x|}|\partial_\lambda^m\boldf_1|
 &\lesssim_\epsilon 1,\qquad x\ge0,
 \end{aligned}
\]
after decreasing $\gamma$ if necessary. Thus \eqref{eq:connection-uniform-bound} gives
\begin{equation}\label{eq:dft-zero-axis-columns}
 |\boldf_j^+(x,0)|\lesssim_\epsilon e^{-\gamma|x|},\qquad
 |\boldf_j^+(x,i\eta)-\boldf_j^+(x,0)|\lesssim_\epsilon|\eta| .
\end{equation}
The right side of \eqref{eq:dft-zero-axis-factorization} is analytic at zero.
Thus the double poles cancel. Subtracting the value at zero and dividing
by $i\eta$, we obtain from \eqref{eq:dft-zero-axis-duals} and
\eqref{eq:dft-zero-axis-columns}
\begin{equation}\label{eq:dft-zero-axis-difference}
 \begin{aligned}
 |\cK_{\rm reg}^+-\cK_{\rm reg}^-|
 &\lesssim_\epsilon\sum_{j=2}^3
 \left(\frac{|\boldf_j^+(x,i\eta)-\boldf_j^+(x,0)|}{|\eta|}
         +|\boldf_j^+(x,0)|\langle y\rangle\right)\\
 &\lesssim_\epsilon 1+e^{-\gamma|x|}|y| .
 \end{aligned}
\end{equation}
If $x<y\le0$, then $|y|\le|x|$. Hence \eqref{eq:dft-zero-regular-triangles}
and \eqref{eq:dft-zero-axis-difference} give
\[
 |\cK_{\rm reg}^+(i\eta;x,y)|
 \lesssim_\epsilon 1+e^{-\gamma|x|}y_+ .
\]
On $|\lambda|=r_0/2$, $\Re\lambda\ge0$, we have
$|\cK_{\rm reg}^+|\lesssim_\epsilon1$ by
\eqref{eq:dft-Green-bound-away-zero} and \eqref{eq:dft-Jost-unidentified-principal}.
Applying the maximum modulus principle to each entry for fixed $x<y$
gives \eqref{eq:zero-localized-remainder-bound} for $\nu=+1$.
The case $\nu=-1$ follows by reflection.

Since $\sigma>3/2$ and $\sigma'>1/2$,
\[
 \langle x\rangle^{-\sigma'}|\cK_{\rm reg}^\nu(\lambda;x,y)|
 \langle y\rangle^{-\sigma}
 \lesssim_\epsilon\langle x\rangle^{-\sigma'}\langle y\rangle^{1-\sigma}
 \in L^2(\R^2).
\]
Dominated convergence gives continuity at zero in Hilbert--Schmidt norm.
By \eqref{eq:internal_modes},
\[
 \cL_cP_\nu=P_0,\qquad \cL_cP_0=0,\qquad
 (\lambda-\cL_c)\left(\frac{P_\nu}{\lambda}+\frac{P_0}{\lambda^2}\right)=P_\nu .
\]
Applying $\cR^\nu(\lambda)$ and using \eqref{eq:perturbed-resolvent-boundary-values}, we get
\begin{equation}\label{eq:dft-zero-exact-projection}
 \cR^\nu(\lambda)P_\nu=\frac{P_0}{\lambda^2}+\frac{P_\nu}{\lambda}.
\end{equation}
By \eqref{eq:dft-Jost-unidentified-principal}, $\cR^\nu(\lambda)(I-P_\nu)$
is bounded at zero. Hence \eqref{eq:dft-zero-exact-projection} gives the
principal part of $\cR^\nu(\lambda)$. By \eqref{eq:root-projections-stone}
and continuity off the diagonal,
\begin{equation}\label{eq:dft-Laurent-principal-kernels}
 \begin{aligned}
 \cK^\nu(\lambda;x,y)
 &=-\frac{\epsilon^{3/2}}{\lambda^2}\bY_0(x)\bY_1^*(y)^T\\
 &\quad+\frac{\bY_1(x)\bY_1^*(y)^T+\bY_0(x)\bY_{0,\nu}^*(y)^T}{\lambda}
       +\cK_{\rm reg}^\nu(\lambda;x,y).
 \end{aligned}
\end{equation}
By \eqref{eq:Green-reflection-dft},
\begin{equation*}
 \cK_{\rm reg}^-(\lambda;x,y)=-\cK_{\rm reg}^+(-\lambda;-x,-y).
\end{equation*}
Integrating \eqref{eq:dft-Laurent-principal-kernels} gives
\eqref{eq:zero-Laurent-resolvent}. Subtracting
\eqref{eq:dft-zero-exact-projection} yields \eqref{eq:one-sided-regular-resolvent}.
\end{proof}

Let $\sigma>3/2$, $\sigma'>1/2$ and $F\in L^2_\sigma$.
Since $P_0P_\nu=P_0$, \eqref{eq:zero-Laurent-resolvent} implies
\begin{equation}\label{eq:dft-pole-removal-equivalence}
 \lim_{\substack{\lambda\to0\\ \nu\Re\lambda\ge0}}\cR^\nu(\lambda)F
 \ \text{exists in } L^2_{-\sigma'}
 \quad\Longleftrightarrow\quad P_\nu F=0
 \quad\Longleftrightarrow\quad
 \langle F,\bY_1^*\rangle=\langle F,\bY_{0,\nu}^*\rangle=0 .
\end{equation}
Indeed, a finite limit implies
\[
 P_0F=\lim_{\lambda\to0}\lambda^2\cR^\nu(\lambda)F=0,\qquad
 P_\nu F=\lim_{\lambda\to0}\lambda\cR^\nu(\lambda)F=0 .
\]
The converse follows from \eqref{eq:one-sided-regular-resolvent}.
For $\nu=+1$, \eqref{eq:dual_internal_modes} gives
\begin{align}
 \int_\R(u_cF_1+n_cF_2)\,dx
   &=\epsilon^{1/4}\vartheta^{-1}\langle F,\bY_1^*\rangle ,
                         \label{eq:dft-internal-coordinates}\\
 \int_\R F(x)^T\!\int_{-\infty}^x\partial_c\binom{u_c}{n_c}(y)\,dy\,dx
   &=-\epsilon^{-5/4}\vartheta^{-1}\langle F,\bY_{0,+}^*\rangle
      +\epsilon^{1/4}A_nA_u\langle F,\bY_1^*\rangle .
                         \notag
\end{align}
Thus the space $\mathcal X_\sigma$ in \eqref{eq:dft-complete-orthogonality} is the common kernel of these two linear functionals and
\begin{equation}\label{eq:dft-one-sided-projection}
 \mathcal X_\sigma=\ker P_+=\operatorname{Ran}(I-P_+),\quad
 (I-P_+)\cS(\R)^2=\mathscr S_\perp,\quad P_0(I-P_+)=P_+(I-P_+)=0 .
\end{equation}
Applying $I-P_+$ to Schwartz approximations in $L^2_\sigma$ shows that
$\mathscr S_\perp$ is dense in $\mathcal X_\sigma$.

The double poles in \eqref{eq:zero-Laurent-resolvent} cancel. For
$0<|\eta|\le r_0/2$,
\begin{equation}\label{eq:Stone-jump-sign}
 \cR^+(i\eta)-\cR^-(i\eta)
 =\frac{P_+-P_-}{i\eta}+\cR_{\rm reg}^+(i\eta)-\cR_{\rm reg}^-(i\eta).
\end{equation}
For $F\in\mathcal X_\sigma$, \eqref{eq:residue-difference-Stone}
and \eqref{eq:dft-internal-coordinates} give
\begin{equation}\label{eq:dft-jump-moment}
 (P_+-P_-)F=-\epsilon^{5/4}\vartheta\bY_0
 \left(A_u\int_\R F_1\,dx+A_n\int_\R F_2\,dx\right).
\end{equation}
The residue need not vanish on $\mathscr S_\perp$. Indeed,
\eqref{eq:profile-c-derivative-limit} gives
\[
 \sqrt\epsilon\,A_n=\int_\R\Psi_1(X)\,dX+O(\epsilon)
 =\tfrac12\int_\R\Psi_{KdV}(X)\,dX+O(\epsilon)>0.
\]
Thus $\bY_{0,+}^*-\bY_{0,-}^*\not\equiv0$ by \eqref{eq:residue-difference-Stone}.
Take
\[
 F:=(I-P_+)\big[e^{-x^2}(\bY_{0,+}^*-\bY_{0,-}^*)\big]\in\mathscr S_\perp .
\]
Since $(P_+-P_-)P_+=0$,
\[
 (P_+-P_-)F=\bY_0\int_\R e^{-x^2}
                |\bY_{0,+}^*-\bY_{0,-}^*|^2\,dx\ne0 .
\]

For $\eta\ne0$, define the spectral density by
\begin{equation}\label{eq:dft-spectral-density}
 \mathcal E_c(\eta)F
 :=\frac{\cR^+(i\eta)-\cR^-(i\eta)}{2\pi}F
 =\frac1{2\pi}\int_\R[\cK^+(i\eta;\cdot,y)-\cK^-(i\eta;\cdot,y)]F(y)\,dy .
\end{equation}
By \eqref{eq:Stone-jump-sign}, in $\mathcal L(L^2_\sigma,L^2_{-\sigma'})$,
\[
 \mathcal E_c(\eta)-\frac{P_+-P_-}{2\pi i\eta}
 \longrightarrow\frac{\cR_{\rm reg}^+(0)-\cR_{\rm reg}^-(0)}{2\pi},
 \quad \eta\to0.
\]
Together with Lemma~\ref{lem:perturbed-resolvent} this yields
\begin{equation}\label{eq:dft-global-orthogonal-density-bound}
 \sup_{0<|\eta|\le r_0/2}
 \left\|\mathcal E_c(\eta)-\frac{P_+-P_-}{2\pi i\eta}\right\|
 +\sup_{|\eta|\ge r_0/2}\|\mathcal E_c(\eta)\|
 \lesssim_{\epsilon,\sigma,\sigma'}1 .
\end{equation}

For $x\ne y$, the kernel of $B_c^{-1}$ satisfies
\begin{equation}\label{eq:dft-elliptic-kernel-bound}
 0\le B_c^{-1}(x,y)\le\tfrac12e^{-|x-y|},\qquad
 |\partial_x B_c^{-1}(x,y)|\le\tfrac12\|e^{\phi_c}\|_\infty e^{-|x-y|}.
\end{equation}
The first estimate follows by comparison with $(-\partial_x^2+1)^{-1}$
since $e^{\phi_c}\ge1$. For the second, use
\[
 \partial_xB_c^{-1}(x,y)=\int_{\pm\infty}^x e^{\phi_c(s)}B_c^{-1}(s,y)\,ds,
 \qquad \pm(x-y)>0 .
\]
For $f\in\cS(\R)$, \eqref{eq:dft-elliptic-kernel-bound} gives rapid decay of
$B_c^{-1}f$ and its derivative.
Differentiating $(B_c^{-1}f)''=e^{\phi_c}B_c^{-1}f-f$ gives
$B_c^{-1}f\in\cS(\R)$, so $\cL_c$ preserves $\cS(\R)^2$.

For $F\in\cS(\R)^2$, taking the jump in
$\cR^\pm(\lambda)\cL_cF=\lambda\cR^\pm(\lambda)F-F$ gives
\begin{equation}\label{eq:high-jump-decay-Stone}
 \mathcal E_c(\eta)F=(i\eta)^{-1}\mathcal E_c(\eta)\cL_cF
 =(i\eta)^{-2}\mathcal E_c(\eta)\cL_c^2F.
\end{equation}
By \eqref{eq:dft-global-orthogonal-density-bound}, for $M\ge r_0/2$,
\[
 \int_{|\eta|>M}\|\mathcal E_c(\eta)F\|_{L^2_{-\sigma'}}\,d\eta
 \lesssim_{\epsilon,\sigma,\sigma'}M^{-1}\|\cL_c^2 F\|_{L^2_\sigma}.
\]
Taking $M=r_0/2$ and applying \eqref{eq:dft-global-orthogonal-density-bound}
near zero gives
\begin{equation}\label{eq:dft-spectral-integrability}
 \begin{aligned}
 &\int_{0<|\eta|\le r_0/2}
 \left\|\mathcal E_c(\eta)F-\frac{(P_+-P_-)F}{2\pi i\eta}\right\|_{L^2_{-\sigma'}}\,d\eta
 +\int_{|\eta|>r_0/2}\|\mathcal E_c(\eta)F\|_{L^2_{-\sigma'}}\,d\eta\\
 &\qquad\lesssim_{\epsilon,\sigma,\sigma'}
       \bigl(\|F\|_{L^2_\sigma}+\|\cL_c^2F\|_{L^2_\sigma}\bigr).
 \end{aligned}
\end{equation}

\subsection{Spectral representation of the semigroup}
\label{sec:dft-representation}
In this subsection, we
develop a spectral representation formula for the linear evolution $e^{t\cL_c}$. Note that this type of representation follows from Stone’s formula in the self-adjoint setting.

\begin{lem}
\label{lem:weak-inverse-Laplace-Stone}
For $\sigma\ge0$, $\cL_c$ with domain $H^1_\sigma$ generates a $C_0$-group
on $L^2_\sigma$. This group is the restriction of the group on $(L^2)^2$.
It preserves $\cS(\R)^2$ and satisfies
\begin{equation}\label{eq:dft-weighted-group-growth}
 \|e^{t\cL_c}F\|_{L^2_\sigma}
 \le M_{\epsilon,\sigma}e^{\omega_{\epsilon,\sigma}|t|}\|F\|_{L^2_\sigma},\qquad t\in\R .
\end{equation}
For $b>0$, $t\in\R$ and $F\in\cS(\R)^2$,
\begin{equation}\label{eq:dft-damped-inversion}
 e^{-b|t|}e^{t\cL_c}F
 =\frac1{2\pi}\int_\R e^{it\eta}
 [\cR^+(b+i\eta)-\cR^-(-b+i\eta)]F\,d\eta .
\end{equation}
The integral converges absolutely in $(L^2)^2$.
\end{lem}

\begin{proof}
Let $Y:=(n,u)^T\in(H^1)^2$ and let $\phi$ solve the linearized Poisson equation. Since
$\rho_c(c-u_c)=c$ and $(cK/\rho_c^2)'=-2Ku_c'/\rho_c$,
integration by parts gives, for real $w\in W^{1,\infty}(\R)$,
\[
\begin{aligned}
 &\Re\int_\R w\left[\frac K{\rho_c}(\cL_cY)_1\bar n+
                          \rho_c(\cL_cY)_2\bar u\right]dx\\
 &\quad=-\int_\R\frac{w'}{2c}\big(KJ|n|^2+|cu-Kn|^2\big)\,dx
 -\int_\R w\rho_c\big(u_c'|u|^2+\Re(\phi'\bar u)\big)\,dx .
\end{aligned}
\]
Take $w=1$. By \eqref{eq:dft-elliptic-kernel-bound}, $\|\phi'\|_2\lesssim\|n\|_2$.
Thus $\pm\cL_c-\omega I$ are dissipative for $\omega$ large in the norm
\[
 \left(\int_\R\left(\frac K{\rho_c}|n|^2+\rho_c|u|^2\right)dx\right)^{1/2}
 \asymp\|Y\|_2 .
\]
Since $\sigma(\cL_c)=i\R$ by Proposition~\ref{prop:linearized-spectrum},
$\operatorname{Ran}((1+\omega)I\mp\cL_c)=(L^2)^2$.
The Lumer--Phillips theorem gives the group on $(L^2)^2$.

By \eqref{eq:dft-elliptic-kernel-bound} and
$\langle x\rangle^\sigma\lesssim_\sigma
\langle x-y\rangle^\sigma\langle y\rangle^\sigma$,
\[
 \|B_c^{-1}f\|_{H^1_\sigma}
 \lesssim_{\epsilon,\sigma}\|\langle x\rangle^\sigma e^{-|x|}\|_1
                \|f\|_{L^2_\sigma}.
\]
Hence the right side of
\[
 \begin{aligned}
 &\langle x\rangle^\sigma\cL_c(\langle x\rangle^{-\sigma}Y)-\cL_cY\\
 &\quad=-\frac{\sigma x}{1+x^2}L_cY
 +\binom0{\partial_x B_c^{-1}n-\langle x\rangle^\sigma
          \partial_x B_c^{-1}(\langle x\rangle^{-\sigma}n)}
 \end{aligned}
\]
is bounded on $(L^2)^2$. The bounded perturbation theorem gives
\eqref{eq:dft-weighted-group-growth}. For data in $H^1_\sigma$ both
groups solve the same Cauchy problem in $(L^2)^2$. Uniqueness and
density give the restriction property. From
\[
 \phi''=e^{\phi_c}\phi-n,\qquad
 Y'=L_c^{-1}\left(\cL_cY-L_c'Y+\binom0{\phi'}\right)
\]
induction on $k$ gives, on $L^2_\sigma$,
\[
 D(\cL_c^k)=\{Y:\langle x\rangle^\sigma Y\in(H^k)^2\},\qquad
 \sum_{j=0}^k\|\cL_c^jY\|_{L^2_\sigma}
 \asymp_{\epsilon,\sigma,k}\sum_{j=0}^k\|\partial_x^jY\|_{L^2_\sigma}.
\]
The group preserves these domains. Their intersection over
$\sigma,k\in\N$ is $\cS(\R)^2$.

Let $\nu=\pm1$, $\nu\Re\lambda\ge a>0$ and $Y:=\cR^\nu(\lambda)F$
for $F\in(L^2)^2$. In the formula for integration by parts, take
\[
 w(x):=\exp\left(\nu C\int_0^x |u_c'(s)|\,ds\right).
\]
By \eqref{eq:determinant-J} and \eqref{eq:localized-solitary-wave},
$w\asymp1$ and $KJ|n|^2+|cu-Kn|^2\gtrsim |Y|^2$.
For $C$ large,
\[
 \frac{\nu w'}{2c}\big(KJ|n|^2+|cu-Kn|^2\big)
 =\frac C{2c}w|u_c'|\big(KJ|n|^2+|cu-Kn|^2\big)
 \ge w\rho_c|u_c'||u|^2 .
\]
Substituting $\cL_cY=\lambda Y-F$ and testing
$\lambda n=(L_cY)_1'+F_1$ against $\phi$, we get from $e^{\phi_c}\ge1$
\[
 \begin{aligned}
 a\|Y\|_2&\lesssim\|F\|_2+\|\phi'\|_2,\\
 |\lambda|\|\phi\|_{H^1}^2
 &\le|\langle (L_cY)_1'+F_1,\phi\rangle|
 \lesssim(\|Y\|_2+\|F\|_2)\|\phi\|_{H^1}.
 \end{aligned}
\]
For $|\lambda|\ge C(1+a^{-1})$ we absorb the term
$O(|\lambda|^{-1})\|Y\|_2$ to obtain $\|Y\|_2\lesssim a^{-1}\|F\|_2$.
By compactness on the remaining set,
\[
 \sup_{\nu\Re\lambda\ge a}\|\cR^\nu(\lambda)\|_{L^2\to L^2}<\infty .
\]

For $F\in\cS(\R)^2$ and real $b>\omega_{\epsilon,0}$, the Laplace
formula on each half-line gives
\[
 \int_\R e^{-it\eta-b|t|}e^{t\cL_c}F\,dt
 =[\cR^+(b+i\eta)-\cR^-(-b+i\eta)]F .
\]
For complex $b$ with $\Re b>0$ and $\lambda=\nu b+i\eta$, use
\begin{equation}\label{eq:dft-resolvent-expansion-infinity}
 \cR^\nu(\lambda)F
 =\frac F\lambda+\frac{\cL_cF+\cR^\nu(\lambda)\cL_c^2F}{\lambda^2},
 \qquad
 \frac1{b+i\eta}-\frac1{-b+i\eta}=\frac{2b}{b^2+\eta^2}.
\end{equation}
The preceding resolvent bound gives, locally uniformly for $\Re b>0$,
\[
 \|[\cR^+(b+i\eta)-\cR^-(-b+i\eta)]F\|_2
 =O(\langle\eta\rangle^{-2}) .
\]
Fourier inversion proves \eqref{eq:dft-damped-inversion}
for real $b>\omega_{\epsilon,0}$. Both sides are holomorphic in
$\Re b>0$, so the identity holds throughout this half-plane.
\end{proof}

For $F\in\cS(\R)^2$ and $b>0$, applying \eqref{eq:dft-damped-inversion}
with $b/2$ to $F$ and $\cL_cF$ gives
\[
 e^{-b|t|}\big(\|e^{t\cL_c}F\|_2+\|e^{t\cL_c}\cL_cF\|_2\big)
 \lesssim_{b,F} e^{-b|t|/2}.
\]
For $\nu=\pm1$, integration by parts on $\nu t>0$ gives
\[
 \int_{\nu t>0}e^{-it\eta-b|t|}e^{t\cL_c}F\,dt
 =\nu\cR^\nu(\nu b+i\eta)F .
\]
Symmetric Fourier inversion gives $F/2$ at $t=0$ on each side.
Multiplying by $e^{\nu bt}$ and summing, we obtain for $G\in\cS(\R)^2$
\begin{equation}\label{eq:paired-Bromwich-inversion}
 \langle e^{t\cL_c}F,G\rangle
 =\lim_{R\to\infty}\frac1{2\pi}\int_{-R}^R e^{it\eta}
 \left\langle[e^{tb}\cR^+(b+i\eta)-e^{-tb}\cR^-(-b+i\eta)]F,G\right\rangle d\eta .
\end{equation}

\begin{figure}[H]
  \centering
  \includegraphics[width=.65\textwidth]{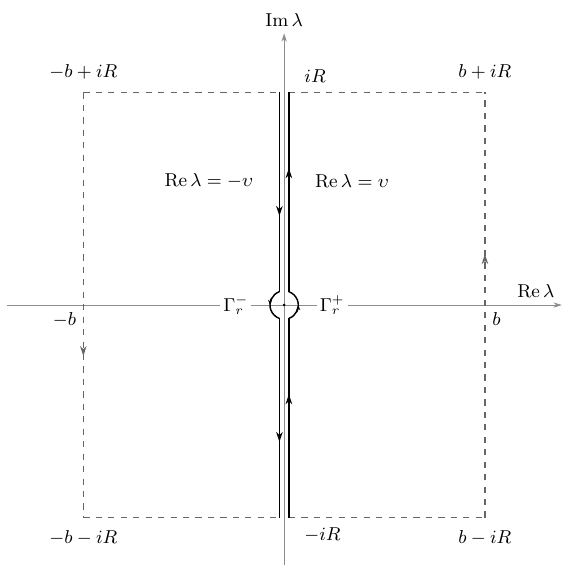}
  \caption{Contour deformation.}
  \label{fig:dft-contours}
\end{figure}

Figure~\ref{fig:dft-contours} shows how the two vertical segments in
\eqref{eq:paired-Bromwich-inversion} can be deformed toward the imaginary axis.
For $0<\upsilon<r<\min\{b,R\}$, the arcs $\Gamma_r^\pm$ lie on
$|\lambda|=r$ in $\pm\Re\lambda\ge\upsilon$ and are oriented counterclockwise.

Let $U(t):=e^{t\cL_c}F$ for $F\in\cS(\R)^2$. The dual modes in
\eqref{eq:dual_internal_modes} are bounded, and all their derivatives of positive order belong to the Schwartz class.
For $Z=(Z_1,Z_2)^T\in\{\bY_1^*,\bY_{0,+}^*,\bY_{0,-}^*\}$,
\[
 \langle\cL_cU,Z\rangle
 =-\langle L_cU,Z'\rangle+\langle U_1,B_c^{-1}Z_2'\rangle
 =\langle U,\cL_c^*Z\rangle .
\]
By \eqref{eq:dual_internal_modes_equations} and the divergence form of $\cL_c$,
\begin{equation*}
 \frac d{dt}\langle U,\bY_1^*\rangle=0,\qquad
 \frac d{dt}\langle U,\bY_{0,\pm}^*\rangle
 =-\epsilon^{3/2}\langle U,\bY_1^*\rangle,\qquad
 \frac d{dt}\int_\R U\,dx=0 .
\end{equation*}
For $\sigma>1/2$, $L^2_\sigma\subset L^1$. Integrating in $t$ and
using \eqref{eq:internal_modes}, \eqref{eq:root-projections-stone}
and density, we get on $L^2_\sigma$
\begin{equation}\label{eq:dft-projection-commutator}
 P_\pm e^{t\cL_c}=e^{t\cL_c}P_\pm=P_\pm+tP_0,\qquad
 e^{t\cL_c}\mathcal X_\sigma=\mathcal X_\sigma .
\end{equation}
Differentiation at $t=0$ gives $P_\pm\cL_c=\cL_cP_\pm=P_0$ on $H^1_\sigma$.
The restriction to $\mathcal X_\sigma=\ker P_+$ is a $C_0$-group.

\begin{prop}
\label{prop:dft-semigroup}\label{lem:Stone-formula}
\label{sec:dft-general-data}
Let $\sigma'>1/2$ and $F\in\cS(\R)^2$.
Choose $\Gamma\in C_c^\infty(\R;L^2_{-\sigma'})$ with
$\Gamma(0)=(P_+-P_-)F$ and set
\[
 \check\Gamma(s):=\frac1{2\pi}\int_\R e^{is\eta}\Gamma(\eta)\,d\eta .
\]
For $t\in\R$,
\begin{equation}\label{eq:dft-flexible-inversion}
 e^{t\cL_c}F=(P_++tP_0)F-\int_t^\infty\check\Gamma(s)\,ds
 +\int_\R e^{it\eta}
 \left[\mathcal E_c(\eta)F-\frac{\Gamma(\eta)}{2\pi i\eta}\right]d\eta .
\end{equation}
Both integrals converge absolutely in $L^2_{-\sigma'}$.
\end{prop}

\begin{proof}
Fix $\sigma>3/2$. The spectral integral converges absolutely by
\eqref{eq:dft-spectral-integrability} and $\Gamma(\eta)-\Gamma(0)=O(|\eta|)$ near zero.
We apply \eqref{eq:dft-damped-inversion} to $(I-P_+)F$.
By \eqref{eq:internal_modes}, for $\nu=\pm1$ and $\nu\Re\lambda>0$,
\[
 (\lambda-\cL_c)\left(\frac{P_+}{\lambda}+\frac{P_0}{\lambda^2}\right)=P_+,
 \qquad
 \cR^\nu(\lambda)P_+=\frac{P_+}{\lambda}+\frac{P_0}{\lambda^2}.
\]
Hence \eqref{eq:dft-spectral-density} gives $\mathcal E_c(\eta)P_+=0$ for $\eta\ne0$. For $b>0$ and
$|b+i\eta|\le r_0/2$, \eqref{eq:zero-Laurent-resolvent} and
$\Gamma(0)=(P_+-P_-)F$ give
\[
\begin{aligned}
 &[\cR^+(b+i\eta)-\cR^-(-b+i\eta)](I-P_+)F
                 -\frac{\Gamma(\eta)}{i\eta-b}\\
 &\qquad=[\cR_{\rm reg}^+(b+i\eta)-\cR_{\rm reg}^-(-b+i\eta)]F
                      +\frac{\Gamma(0)-\Gamma(\eta)}{i\eta-b}.
\end{aligned}
\]
The right side is bounded in $L^2_{-\sigma'}$ since
$\|\Gamma(\eta)-\Gamma(0)\|_{L^2_{-\sigma'}}\lesssim_\Gamma|\eta|
\le |i\eta-b|$. For $0<b<r_0/4$ and $|\eta|\ge r_0/4$,
\eqref{eq:perturbed-resolvent-away-zero}, \eqref{eq:dft-resolvent-expansion-infinity}
and the compact support of $\Gamma$ bound the left side by
$C_{\epsilon,\sigma,\sigma',F,\Gamma}\langle\eta\rangle^{-2}$ in $L^2_{-\sigma'}$.
Thus by \eqref{eq:perturbed-resolvent-boundary-values} and dominated convergence,
the left side converges in $L^1(\R_\eta;L^2_{-\sigma'})$ as $b\downarrow0$ to
\[
 2\pi\mathcal E_c(\eta)F-\frac{\Gamma(\eta)}{i\eta}.
\]
For the subtracted term, use $(i\eta-b)^{-1}=-\int_0^\infty e^{-bs+is\eta}\,ds$
and the rapid decay of $\check\Gamma$ to obtain
\[
 \frac1{2\pi}\int_\R e^{it\eta}\frac{\Gamma(\eta)}{i\eta-b}\,d\eta
 =-\int_0^\infty e^{-bs}\check\Gamma(t+s)\,ds
 \ \xrightarrow{b\downarrow0}\ -\int_t^\infty\check\Gamma(s)\,ds .
\]
Letting $b\downarrow0$ in \eqref{eq:dft-damped-inversion} and using
\eqref{eq:dft-projection-commutator} gives \eqref{eq:dft-flexible-inversion}.
\end{proof}

Choose a real even $\chi_0\in C_c^\infty((-r_0/2,r_0/2))$ with
$0\le\chi_0\le1$ and $\chi_0=1$ near zero. Set
\begin{equation*}
 \check\chi_0(s):=\frac1{2\pi}\int_\R e^{is\eta}\chi_0(\eta)\,d\eta,\qquad
 h_{\chi_0}(t):=-\int_t^\infty\check\chi_0(s)\,ds .
\end{equation*}

Taking $\Gamma(\eta):=\chi_0(\eta)(P_+-P_-)F$ in \eqref{eq:dft-flexible-inversion} gives
\begin{equation}\label{eq:dft-semigroup-representation}
\begin{aligned}
 e^{t\cL_c}F={}&(P_++tP_0)F+h_{\chi_0}(t)(P_+-P_-)F\\
 &+\int_\R e^{it\eta}
 \left[\mathcal E_c(\eta)-\frac{\chi_0(\eta)}{2\pi i\eta}(P_+-P_-)\right]F\,d\eta .
\end{aligned}
\end{equation}
For $F\in\mathscr S_\perp$, $P_+F=P_0F=0$ by \eqref{eq:dft-one-sided-projection}.
Let $\sigma>3/2$, $0<r\le r_0/2$ and $M\ge N$. Since
$(1-\chi_0(\eta))/\eta$ is bounded, \eqref{eq:dft-global-orthogonal-density-bound}
and \eqref{eq:high-jump-decay-Stone} give
\begin{equation*}
\begin{aligned}
 &\int_{\{|\eta|<r\}\cup\{|\eta|>M\}}
 \left\|\left[\mathcal E_c(\eta)-\frac{\chi_0(\eta)}{2\pi i\eta}(P_+-P_-)\right]F\right\|_{L^2_{-\sigma'}}d\eta\\
 &\qquad\lesssim_{\epsilon,\sigma,\sigma',\chi_0}
 r\|F\|_{L^2_\sigma}+M^{-1}\|\cL_c^2F\|_{L^2_\sigma}.
\end{aligned}
\end{equation*}
This bounds the truncation error in \eqref{eq:dft-semigroup-representation}
uniformly for $t\in\R$.

Choose a real even $\chi\in C_c^\infty(\R)$ with $0\le\chi\le1$,
$\chi=1$ on $[-N,N]$ and $\operatorname{supp}\chi\subset[-2N,2N]$. Then
\begin{equation}\label{eq:dft-frequency-cutoffs}
 \chi\chi_0=\chi_0,\qquad 1=\chi_0+(\chi-\chi_0)+(1-\chi).
\end{equation}

Since $\chi_0$ is even and $\check\chi_0\in\cS(\R)$,
\[
 h_{\chi_0}(0)=-\tfrac12\chi_0(0)=-\tfrac12,\qquad
 (1+t)^m|h_{\chi_0}(t)|\le\int_t^\infty(1+s)^m|\check\chi_0(s)|\,ds,
 \qquad t\ge0 .
\]
By \eqref{eq:residue-difference-Stone} and \eqref{eq:root-projections-stone},
\begin{equation*}
 |h_{\chi_0}(t)(P_+-P_-)F(x)|
 \lesssim_{\epsilon,m,\chi_0}(1+t)^{-m}e^{-\gamma|x|}\|F\|_1,
 \qquad t\ge0,\quad m\in\N .
\end{equation*}

\begin{samepage}
\subsection{Distorted Fourier transform}
\label{sec:dft-explicit-kernels}

We construct the distorted Fourier transform $\mathcal F_c$ and express
$e^{t\cL_c}F$ in terms of $\mathcal F_cF$ and $(P_++tP_0)F$.

\subsubsection{Distorted Fourier basis}

For $j=\pm1$ and $\xi\in\R$, the right and left eigenvectors
associated with $\omega_j(\xi)$ in \eqref{eq:dft-acoustic-branches} are
\begin{equation}\label{eq:dft-acoustic-vectors}
 r_j(\xi):=\binom{1}{-js},\qquad
 \ell_j(\xi):=\binom{1/2}{-j/(2s)}.
\end{equation}
\end{samepage}
Since $K+(1+\xi^2)^{-2}\le s(\xi)^2$, we have
$v_j(\xi)\ge c-s(\xi)\ge\epsilon$. Thus $\omega_j$ is an odd increasing
bijection of $\R$. Write $k_j:=\omega_j^{-1}$. For
$(j,r),(l,k)\in\{(+,2),(-,3)\}$ we have
\[
 \lambda_j:=i\omega_j(\xi),\qquad \mu_r(\lambda_j)=i\xi,\qquad
 \ell_j(\xi)^Tr_l(\xi)=\tfrac12(1+jl)=\delta_{jl}.
\]

\begin{lem}\label{lem:dft-two-channel-factorization}
For $\xi\ne0$ the equations
\[
 \cL_c\underline{\phi}_j=i\omega_j\underline{\phi}_j,\qquad
 \cL_c^*\psi_j=i\omega_j\psi_j
\]
have unique bounded solutions satisfying
\begin{equation}\label{eq:dft-left-normalization}
 \underline{\phi}_j(x,\xi)-e^{ix\xi}r_j(\xi)\to0,\qquad
 \psi_j(x,\xi)-e^{-ix\xi}\ell_j(\xi)\to0,
 \quad x\to-\infty.
\end{equation}
Here $r_j$ and $\ell_j$ are defined in \eqref{eq:dft-acoustic-vectors}, and $\cL_c^*$ is the transpose with respect to the bilinear pairing.
For $\eta\ne0$ and $F\in\cS(\R)^2$,
\begin{equation}\label{eq:dft-rank-two-jump}
 [\cR^+(i\eta)-\cR^-(i\eta)]F(x)
 =\sum_{j=\pm}\frac{\underline{\phi}_j(x,k_j(\eta))}{v_j(k_j(\eta))}
                     \int_\R\psi_j(y,k_j(\eta))^TF(y)\,dy .
\end{equation}
\end{lem}
\begin{proof}
Let $\lambda=i\eta\ne0$ and $\nu=\pm1$. For $|\eta|\le2N$ put
\begin{equation}\label{eq:dft-four-dimensional-modes}
 \boldsymbol\Phi_r^\nu:=\frac{\nu\boldf_r^\nu}{\lambda},\qquad
 (\boldsymbol\Psi_2^\nu,\boldsymbol\Psi_3^\nu)
 :=\frac{(-\check{\boldf}_3^{*,\nu},\check{\boldf}_2^{*,\nu})}
        {a(\nu\lambda)D(\nu\lambda)} .
\end{equation}
For $|\eta|>N$, set $\boldsymbol\Phi_r^\nu:=\boldf_{\mathsf h,r}^\nu$
and let $\boldsymbol\Psi_r^\nu$ be the $r$th column of the second inverse
transpose in \eqref{eq:dft-jost-inverse-transposes}. These definitions
agree on the overlap by \eqref{eq:high-low-full-Jost-matching} and
\eqref{eq:high-low-Hodge-matching}. Write $\boldsymbol\Phi^\nu$ and
$\boldsymbol\Psi^\nu$ for the matrices with columns $2,3$ in this order.
Then \eqref{eq:Z23-def}, \eqref{eq:dft-direct-Jost-jump} and
\eqref{eq:dft-high-Jost-jump} give
\[
 \mathbf G^+(\lambda;x,y)-\mathbf G^-(\lambda;x,y)
 =-\boldsymbol\Phi^\nu(x,\lambda)\boldsymbol\Psi^\nu(y,\lambda)^T .
\]

At $\lambda=\lambda_j$, the Jost normalizations give
\[
 e^{-ix\xi}\boldsymbol\Phi_r^\nu\to\bv_r,\qquad
 e^{ix\xi}\boldsymbol\Psi_r^\nu\to\bw_r,
 \quad x\to-\nu\infty.
\]
With $L_\infty:=\lim_{|x|\to\infty}L_c(x)$, substituting $\mu_r=i\xi$ into both
\eqref{eq:eigenvector-formula-Ainfty} and \eqref{eq:left-eigenvector-Ainfty} gives
\[
 \begin{aligned}
 E^*\bv_r&=r_j,\qquad
 L_\infty^{-T}E^*\bpi_r=(1+\xi^2)\binom{js}{-1}
                        =2js(1+\xi^2)\ell_j,\\
 \bpi_r^T\bv_r
 &=2(1+\xi^2)\big[jcs+K+(1+\xi^2)^{-2}\big]
 =2js(1+\xi^2)v_j .
 \end{aligned}
\]
Thus $v_j L_\infty^{-T}E^*\bw_r=\ell_j$. The projected functions
\begin{equation}\label{eq:dft-physical-projected-modes}
 \underline{\phi}_j:=E^*\boldsymbol\Phi_r^+(\cdot,\lambda_j),\qquad
 \psi_j:=v_j(\xi)L_c^{-T}E^*\boldsymbol\Psi_r^+(\cdot,\lambda_j)
\end{equation}
satisfy \eqref{eq:dft-left-normalization}. Projecting the jump by
\eqref{eq:physical-vs-ODE-resolvent-dft} with $\nu=+1$ and $\xi=k_j(\eta)$
gives \eqref{eq:dft-rank-two-jump}.

On bounded solutions, the lifts $T$ and $-T^*$ have inverses $E^*$ and $L_c^{-T}E^*$,
respectively. Indeed, \eqref{eq:dft-elliptic-kernel-bound} gives
$\|B_c^{-1}\partial_x f\|_\infty\lesssim\|f\|_\infty$ by symmetry and
integration by parts, and $e^{\phi_c}\ge1$ gives uniqueness in
\eqref{eq:defn-of-psi} and \eqref{eq:adjoint-elliptic-lift}.
For bounded solutions $\by,\bz$ of the direct and transposed systems,
$\bg_p^T\by$ and $\boldf_p^T\bz$ are constant and vanish by endpoint
decay for $p=1,4$, also at high frequencies. By
\eqref{eq:dft-jost-inverse-transposes} only the center columns remain.
At either end, $r_\pm(k_\pm(\eta))$ are linearly independent since
their second components have opposite signs. The same holds for
$\ell_\pm(k_\pm(\eta))$, proving uniqueness.
\end{proof}

We next examine $\underline{\phi}_j$ and $\psi_j$ near $\xi=0$. Set
\begin{equation}\label{eq:dft-Hamiltonian}
 \cH_c:=\begin{pmatrix}
 K/\rho_c+B_c^{-1}&u_c-c\\u_c-c&\rho_c
 \end{pmatrix},\qquad
 \beta_j(\xi):=2js(\xi)(c+js(\xi)).
\end{equation}
Since
\[
 \cL_c=-\partial_x\begin{pmatrix}0&1\\1&0\end{pmatrix}\cH_c,\qquad
 \cL_c^*\cH_c=-\cH_c\cL_c,
\]
$\cH_c\overline{E^*\boldsymbol\Phi_r^\nu}$ solves the adjoint equation
at $\lambda_j$. Using $B_c^{-1}(\boldsymbol\Phi_r^\nu)_1
=(\boldsymbol\Phi_r^\nu)_3$ gives
\[
 \lim_{x\to-\nu\infty}e^{ix\xi}\cH_c\overline{E^*\boldsymbol\Phi_r^\nu}
 =\begin{pmatrix}s^2&-c\\-c&1\end{pmatrix}r_j
 =\beta_j\ell_j .
\]
Uniqueness at $-\nu\infty$ gives
\begin{equation}\label{eq:dft-Hamiltonian-dual}
 \cH_c\overline{E^*\boldsymbol\Phi_r^\nu}
 =\beta_j v_j L_c^{-T}E^*\boldsymbol\Psi_r^\nu,\qquad
 \cH_c\overline{\underline{\phi}_j}=\beta_j\psi_j .
\end{equation}
Differentiating the profile equations
\[
 K\log\rho_c+\phi_c+\tfrac12 u_c^2-cu_c=0,\qquad
 \rho_c u_c-cn_c=0
\]
with respect to $x$ and $c$ and using $B_c\partial_x\phi_c=\partial_xn_c$ and
$B_c\partial_c\phi_c=\partial_cn_c$ gives
\[
 \cH_c U_c'=0,\qquad \cH_c\partial_cU_c=\binom{u_c}{n_c},\qquad
 \cH_c\bY_1=\epsilon^{1/2}\vartheta^{-1}\bY_1^* .
\]

\begin{lem}\label{lem:dft-basis-at-zero}
For fixed $x$, $\psi_j(x,\cdot)$ is analytic at zero with
\begin{equation}\label{eq:dft-dual-zero-value}
 \psi_j(x,0)=\ell_j(0)
 -\frac{\vartheta}{2}(A_n-jA_u/V)\binom{u_c(x)}{n_c(x)} .
\end{equation}
Moreover, $\underline{\phi}_j(x,\xi)-b_jU_c'(x)/(i\xi)$ extends
analytically to $\xi=0$, where
\begin{equation}\label{eq:dft-mode-residues}
 b_j:=-\vartheta(A_u-jVA_n),\qquad
 \sum_{j=\pm}b_j\psi_j(x,0)
    =\epsilon^{-5/4}\big(\bY_{0,+}^*(x)-\bY_{0,-}^*(x)\big).
\end{equation}
\end{lem}
\begin{proof}
By \eqref{eq:check-Z23-vanishing} and the double zero of $D$,
$\boldsymbol\Psi^\nu$ in \eqref{eq:dft-four-dimensional-modes} is
analytic at zero. Since $v_j(0)=c+jV$ and $L_c^{-T}E^*T^*=-I_2$,
\eqref{eq:second-internal-Z23} gives
\[
 \psi_j(\cdot,0)-\ell_j(0)\in\operatorname{span}\{(u_c,n_c)^T\}.
\]
For $\xi\ne0$, integration by parts and
\eqref{eq:internal_modes} give
\[
 \lambda_j\int_\R\psi_j^T\bY_0\,dx=0,\qquad
 \lambda_j\int_\R\psi_j^T\bY_1\,dx
 =-\epsilon^{3/2}\int_\R\psi_j^T\bY_0\,dx .
\]
By \eqref{eq:bounded-center-dual-remainders},
$\|\psi_j(\cdot,\xi)\|_\infty\lesssim_\epsilon1$ near zero.
Dominated convergence therefore gives, for all $\xi\in\R$,
\begin{equation}\label{eq:dft-dual-annihilates-internal}
 \int_\R\psi_j^T\bY_0\,dx=\int_\R\psi_j^T\bY_1\,dx=0 .
\end{equation}
Pairing $\psi_j(\cdot,0)-\ell_j(0)$ with
$\partial_cU_c=\epsilon^{-1/4}\bY_1$ gives \eqref{eq:dft-dual-zero-value},
since
\[
 \int_\R\ell_j(0)^T\partial_cU_c\,dx=\tfrac12(A_n-jA_u/V),\qquad
 \int_\R(u_c,n_c)\partial_cU_c\,dx=\vartheta^{-1}.
\]

For $\xi=k_j(\eta)$ we have $i\eta\,\underline{\phi}_j=E^*\boldf_r^+(\cdot,i\eta)$
near zero. Comparing \eqref{eq:dft-rank-two-jump} with
\eqref{eq:dft-Laurent-principal-kernels} gives, for $x\ne y$,
\[
 \begin{aligned}
 \sum_{(j,r)}\frac{E^*\boldf_r^+(x,0)}{c+jV}\psi_j(y,0)^T
 &=\lim_{\eta\to0}i\eta[\cK^+(i\eta;x,y)-\cK^-(i\eta;x,y)]\\
 &=\bY_0(x)(\bY_{0,+}^*(y)-\bY_{0,-}^*(y))^T .
 \end{aligned}
\]
Let $y\to-\infty$ and multiply on the right by $r_j(0)$. By
\eqref{eq:residue-difference-Stone} and $\ell_l(0)^Tr_j(0)=\delta_{lj}$,
\[
 \frac{E^*\boldf_r^+(x,0)}{c+jV}
 =-\vartheta U_c'(x)(A_u,A_n)r_j(0)=b_jU_c'(x).
\]
Substitution gives the second identity in \eqref{eq:dft-mode-residues}.
Since $i\xi\underline{\phi}_j=E^*\boldf_r^+(x,\lambda_j)/(c+js(\xi))$
is analytic at zero, subtracting $b_jU_c'/(i\xi)$ removes the pole.
\end{proof}

We remove the pole by setting
\begin{equation}\label{eq:dft-regular-Fourier-basis}
 \phi_j:=\underline{\phi}_j
 -\frac{b_jv_j\chi_0(\omega_j)}{\lambda_j}U_c'.
\end{equation}
Near zero,
\[
 \phi_j(x,\xi)=
 \frac{E^*\boldf_r^+(x,\lambda_j)-b_jv_j(\xi)U_c'(x)}{\lambda_j}.
\]
The numerator vanishes at $\xi=0$ and $\lambda_j'(0)=i(c+jV)\ne0$.
Thus $\phi_j$ is analytic there. Since $\cH_cU_c'=\cL_cU_c'=0$,
\[
 \cH_c\overline{\phi_j}=\beta_j\psi_j,\qquad
 (\cL_c-\lambda_j)\phi_j=b_jv_j\chi_0(\omega_j)U_c'.
\]

Let $\chi_\pm$ be smooth spatial cutoffs with
\begin{equation}\label{eq:dft-spatial-cutoffs}
 0\le\chi_\pm\le1,\qquad \chi_++\chi_-=1,\qquad
 \chi_\nu(x)=1, \quad \nu x\le-1,\qquad
 \chi_\nu(x)=0, \quad \nu x\ge1.
\end{equation}
The two spatial frequencies at $\eta=\omega_j(\xi)$ satisfy
\begin{equation}\label{eq:dft-cross-channel-frequency}
 q_{lj}(\xi):=k_l(\omega_j(\xi)),\qquad q_{jj}(\xi)=\xi,\qquad
 q_{lj}'(\xi)=\frac{v_j(\xi)}{v_l(q_{lj}(\xi))}>0 .
\end{equation}
By \eqref{eq:high-low-full-Jost-matching} we write $S$ for both scattering
matrices, with $+$ and $-$ corresponding to indices $2$ and $3$, respectively. At $\lambda=i\eta\ne0$,
\eqref{eq:low-corrected-center-connection},
\eqref{eq:high-corrected-center-matrix-connection} and duality give
\begin{equation}\label{eq:dft-left-Jost-modes}
 \boldsymbol\Phi^+=\boldsymbol\Phi^- S^{-1},\qquad
 \boldsymbol\Psi^+=\boldsymbol\Psi^- S^T,\qquad
 S^{-1}(\lambda)=S(-\lambda).
\end{equation}
At zero, $S$ is analytic and
$\boldsymbol\Psi^+(\cdot,0)=\boldsymbol\Psi^-(\cdot,0)$ by
\eqref{eq:second-internal-Z23}. Letting $x\to-\infty$ and using
\eqref{eq:second-Z23-right-limits} gives
\[
 (\bw_2(0),\bw_3(0))(S(0)^T-I_2)=0,\qquad S(0)=I_2 .
\]
Thus $(S^{\pm1}-I_2)/\lambda$ is analytic at zero. By
\eqref{eq:connection-uniform-bound} and \eqref{eq:high-connection-derivatives},
\begin{equation}\label{eq:dft-scattering-low-bounds}
 \sup_{\eta\in\R}\|\partial_\eta^m[S(i\eta)^{\pm1}]\|
 \lesssim_{\epsilon,m}1,\qquad m\in\N .
\end{equation}

We next derive spatial asymptotic expansions for the distorted Fourier basis and its dual.

\begin{lem}[Bounded frequencies]
\label{lem:dft-physical-bounded-bases}
Let $M>0$. For $|\xi|\le M$,
\begin{equation}\label{eq:dft-bounded-physical-principal-parts}
 \begin{aligned}
 \phi_j(x,\xi)
   &=\chi_+(x)e^{ix\xi}r_j(\xi)
     +\chi_-(x)\sum_l(S(\lambda_j)^{-1})_{lj}
                    e^{ixq_{lj}}r_l(q_{lj})+R_{j,\mathrm b}(x,\xi),\\
 \psi_j(x,\xi)
   &=\chi_+(x)e^{-ix\xi}\ell_j(\xi)
     +\chi_-(x)\sum_l\frac{v_j(\xi)}{v_l(q_{lj})}
          S(\lambda_j)_{jl}e^{-ixq_{lj}}\ell_l(q_{lj})
       +R_{j,\mathrm b}^*(x,\xi).
 \end{aligned}
\end{equation}
The remainders are smooth at $\xi=0$ and satisfy, for some $\gamma>0$,
\begin{equation}\label{eq:dft-physical-bounded-remainder-bounds}
 |\partial_\xi^m\partial_x^nR_{j,\mathrm b}|
 +|\partial_\xi^m\partial_x^nR_{j,\mathrm b}^*|
 \lesssim_{\epsilon,M,m,n} e^{-\gamma|x|},\qquad m,n\in\N .
\end{equation}
In particular, $\partial_\xi^m\partial_x^n\phi_j$ and
$\partial_\xi^m\partial_x^n\psi_j$ are $O_{\epsilon,M,m,n}(\langle x\rangle^m)$
and are continuous at $\xi=0$ in $L^2_{-\sigma}$ for $\sigma>m+1/2$.
\end{lem}
\begin{proof}
By uniqueness we may use Section~\ref{sec:jost-low} with $2N\ge(c+V)M$.
At $\lambda=\lambda_j$ we have $\mu_k=iq_{lj}$ for
$(l,k)=(+,2),(-,3)$. By \eqref{eq:dft-left-Jost-modes} and
\eqref{eq:dft-regular-Fourier-basis}, the first remainder satisfies
\[
 \begin{aligned}
 \lambda_jR_{j,\mathrm b}
 &=\chi_+E^*(\boldf_r^+-\lambda_j e^{ix\xi}\bv_r)
    -b_jv_j\chi_0(\omega_j)U_c'\\
 &\quad-\chi_-\sum_{(l,k)}(S^{-1})_{lj}
       E^*(\boldf_k^-+\lambda_j e^{ixq_{lj}}\bv_k).
 \end{aligned}
\]
On $\nu x\le1$, \eqref{eq:corrected-mj-global-bound} and
\eqref{eq:boldm^-bound} give
\[
 \big|\partial_\xi^m\partial_x^n
   [e^{\mu_k x}(\boldm_k^\nu-\nu\lambda_j\bv_k)]\big|
 \lesssim_{\epsilon,M,m,n}\langle x\rangle^m\Theta^{-\nu}(x)
 \lesssim_{\epsilon,m}e^{-\gamma|x|}.
\]
Thus all mixed derivatives of $\lambda_jR_{j,\mathrm b}$ decay
exponentially. Its value at zero vanishes by
\eqref{eq:dft-regular-Fourier-basis}, so the same bounds hold for
$R_{j,\mathrm b}$ by
\[
 i(c+js(\xi))R_{j,\mathrm b}(x,\xi)
 =\int_0^1\partial_\zeta
    [\lambda_j(\zeta)R_{j,\mathrm b}(x,\zeta)]\big|_{\zeta=t\xi}\,dt .
\]

Equations~\eqref{eq:bounded-normalized-center-duals} and
\eqref{eq:bounded-center-dual-remainders} give the same exponential
bounds for $\boldsymbol\Psi_k^\nu-e^{-\mu_k x}\bw_k$ on $\nu x\le1$.
Since $L_c^{-T}-L_\infty^{-T}$ and its derivatives decay exponentially and
\[
 v_j L_\infty^{-T}E^*\bw_k
 =\frac{v_j}{v_l(q_{lj})}\ell_l(q_{lj}),
\]
\eqref{eq:dft-left-Jost-modes} gives the second expansion and its remainder
bound. The weighted continuity follows by dominated convergence since
$\langle x\rangle^{m-\sigma}\in L^2$.
\end{proof}

For $\nu=\pm1$ set
\begin{equation}\label{eq:dft-high-spatial-coordinates}
 X_j^\nu(x):=x+(c+j\sqrt K)\int_{-\nu\infty}^x
 \left[\frac1{c-u_c(y)+j\sqrt K}-\frac1{c+j\sqrt K}\right]dy .
\end{equation}
By \eqref{eq:localized-solitary-wave},
\[
 (X_j^\nu)'=\frac{c+j\sqrt K}{c-u_c+j\sqrt K}>0,\qquad
 \|X_j^\nu-x\|_\infty\lesssim\|u_c\|_1\lesssim\sqrt\epsilon .
\]
For $(j,r)=(+,2),(-,3)$ and $\lambda_j=i\eta=i\omega_j(\xi)$ with
$|\eta|$ large, we have $d_r=\sqrt{\rho_c}(X_j^\nu)'$. With
$\phi_r^\nu$ and $\widehat{\bv}_r$ evaluated at $(x,\lambda_j)$, set
\begin{equation}\label{eq:dft-high-local-symbols}
 \begin{aligned}
 a_j^\nu(x,\xi)&:=e^{\phi_r^\nu-i\xi X_j^\nu}
     d_r E^*\widehat{\bv}_r,\\
 b_j^\nu(x,\xi)&:=e^{-\phi_r^\nu+i\xi X_j^\nu}
   \frac{d_r}{\beta_j(\xi)}
   \begin{pmatrix}K/\rho_c&u_c-c&1&0\\u_c-c&\rho_c&0&0\end{pmatrix}
   \overline{\widehat{\bv}_r}.
 \end{aligned}
\end{equation}

At high frequencies, Lemma~\ref{lem:high-corrected-centers} yields
an extra factor of $|\xi|^{-1}$ in both remainder estimates.

\begin{lem}[High frequency]
\label{lem:dft-transported-remainder}
Let $N$ be sufficiently large. For $\eta=\omega_j(\xi)$ with $|\eta|\ge N$,
we have $\phi_j=\underline{\phi}_j$ and
\begin{equation}\label{eq:dft-high-local-symbol-bounds}
 |a_j^\nu(x,\xi)|+|\xi|\,|\partial_\xi a_j^\nu(x,\xi)|\lesssim 1 .
\end{equation}
Moreover,
\begin{equation}\label{eq:dft-high-frozen-physical-principal-parts}
 \begin{aligned}
 \phi_j
 &=\chi_+e^{i\xi X_j^+}a_j^+(x,\xi)
   +\chi_-\sum_l(S(\lambda_j)^{-1})_{lj}
          e^{iq_{lj}X_l^-}a_l^-(x,q_{lj})+R_{j,\mathrm h},\\
 \psi_j
 &=\chi_+e^{-i\xi X_j^+}b_j^+(x,\xi)
   +\chi_-\sum_l\frac{v_j(\xi)}{v_l(q_{lj})}S(\lambda_j)_{jl}
          e^{-iq_{lj}X_l^-}b_l^-(x,q_{lj})+R_{j,\mathrm h}^* .
 \end{aligned}
\end{equation}
Uniformly for small $\epsilon$, $|\phi_j|+|\psi_j|\lesssim1$.
For $m,n\in\N$,
\begin{align}
 |\partial_\xi^m\partial_x^n\phi_j|+
 |\partial_\xi^m\partial_x^n\psi_j|
 &\lesssim_{\epsilon,m,n}\langle\xi\rangle^n\langle x\rangle^m,
 \label{eq:dft-high-physical-mixed-bounds}\\
 |\partial_\xi^m\partial_x^nR_{j,\mathrm h}|+
 |\partial_\xi^m\partial_x^nR_{j,\mathrm h}^*|
 &\lesssim_{\epsilon,m,n}|\xi|^{n-1}e^{-b\sqrt\epsilon|x|}
 \label{eq:dft-high-physical-remainder-bounds}
\end{align}
for some $b>0$. For the basis functions normalized at $-\nu\infty$,
the same remainder estimate holds on $\nu x\le1$. In particular,
$R_{j,\mathrm h},R_{j,\mathrm h}^*\in L^2(\R_x\times\{|\omega_j(\xi)|\ge N\})$.
\end{lem}
\begin{proof}
Since $\chi_0(\eta)=0$, $\phi_j=\underline{\phi}_j$. By
\eqref{eq:dft-Hamiltonian-dual} and
$B_c^{-1}(\boldsymbol\Phi_r^\nu)_1=(\boldsymbol\Phi_r^\nu)_3$,
\[
 v_jL_c^{-T}E^*\boldsymbol\Psi_r^\nu
 =\frac1{\beta_j}
 \begin{pmatrix}K/\rho_c&u_c-c&1&0\\u_c-c&\rho_c&0&0\end{pmatrix}
 \overline{\boldsymbol\Phi_r^\nu}.
\]
As $|\beta_j|\gtrsim1$ and $|\eta|\asymp|\xi|$,
Lemma~\ref{lem:high-corrected-centers}, \eqref{eq:high-phase-correction}
and \eqref{eq:dft-physical-projected-modes} give the uniform bound and
\eqref{eq:dft-high-physical-mixed-bounds}.

By \eqref{eq:tAinf-roots-high} and \eqref{eq:dft-high-spatial-coordinates},
\[
 \hmu_r-i\xi(X_j^\nu)'
 =\left(\hmu_r-\frac{i\eta}{c-u_c+j\sqrt K}\right)
 -(X_j^\nu)'\left(i\xi-\frac{i\eta}{c+j\sqrt K}\right).
\]
The difference vanishes at $u_c=0$. By the proof of Lemma~\ref{lem:tAinf-roots-high},
both terms are smooth in $(u_c,\eta^{-1})$ and vanish at $\eta^{-1}=0$.
Thus the chain rule, \eqref{eq:localized-solitary-wave} and integration
from $-\nu\infty$ give, for $b>0$ sufficiently small,
\[
 \begin{aligned}
 |\partial_\xi^m\partial_x(\phi_r^\nu-i\xi X_j^\nu)|
 &\lesssim_m\epsilon|\xi|^{-1-m}e^{-2b\sqrt\epsilon|x|},\\
 |\partial_\xi^m(\phi_r^\nu-i\xi X_j^\nu)|
 &\lesssim_m\sqrt\epsilon|\xi|^{-1-m}.
 \end{aligned}
\]
This proves \eqref{eq:dft-high-local-symbol-bounds} by
Lemma~\ref{lem:matrix-bound-high}.

For $\nu x\le1$, \eqref{eq:high-corrected-left-bounds} and
\eqref{eq:high-reflected-center-tail} give
\[
 \left|\partial_\xi^m\partial_x^n
 \left(\boldsymbol\Phi_r^\nu-e^{\phi_r^\nu}d_r\widehat{\bv}_r\right)\right|
 \lesssim_{\epsilon,m,n}|\xi|^{n-1}e^{-b\sqrt\epsilon|x|},
\]
since $\Theta^{-\nu}(x)$ absorbs the powers of $\langle x\rangle$
from phase differentiation after decreasing $b$. Projecting by $E^*$
and using the dual identity above gives the two leading terms
$e^{i\xi X_j^\nu}a_j^\nu$ and $e^{-i\xi X_j^\nu}b_j^\nu$ with the same
error bound. Multiplication by $\chi_\nu$ and
\eqref{eq:dft-cross-channel-frequency}--\eqref{eq:dft-scattering-low-bounds}
give \eqref{eq:dft-high-frozen-physical-principal-parts} and
\eqref{eq:dft-high-physical-remainder-bounds}.
\end{proof}

\subsubsection{Transform and inversion}\label{sec:dft-transform-inversion}

For $F\in\cS(\R)^2$, define its distorted Fourier transform $\tilde{F}$ by
\begin{equation}\label{eq:dft-transform}
 \tilde{F}_j(\xi):=(\mathcal F_c F)_j(\xi)=\int_\R\psi_j(x,\xi)^T F(x)\,dx .
\end{equation}
The adjoint equation and
\eqref{eq:dft-dual-annihilates-internal} give
\begin{equation}\label{eq:dft-diagonalization}
 (\mathcal F_c\cL_c F)_j=i\omega_j\tilde{F}_j,\qquad
 (\mathcal F_ce^{t\cL_c}F)_j=e^{it\omega_j}\tilde{F}_j,\qquad
 \mathcal F_c\bY_0=\mathcal F_c\bY_1=0 .
\end{equation}
Indeed, integration by parts gives the first identity. By
Lemma~\ref{lem:weak-inverse-Laplace-Stone} and
$\psi_j(\cdot,\xi)\in L^2_{-\sigma}$ for $\sigma>1/2$,
\[
 \partial_t(\mathcal F_ce^{t\cL_c}F)_j
 =(\mathcal F_c\cL_ce^{t\cL_c}F)_j
 =i\omega_j(\mathcal F_ce^{t\cL_c}F)_j ,
\]
which gives the second identity.

By \eqref{eq:dft-physical-bounded-remainder-bounds} and
\eqref{eq:dft-high-physical-mixed-bounds}, for $m,p\in\N$,
\[
 |\partial_\xi^p[(i\omega_j)^m \tilde{F}_j]|
 =\left|\int_\R(\partial_\xi^p\psi_j)^T\cL_c^m F\,dx\right|
 \lesssim_{\epsilon,p}\|\langle x\rangle^p\cL_c^m F\|_1 .
\]
For $|\xi|\ge1$, $|\partial_\xi^a(i\omega_j)^{-m}|
\lesssim_{\epsilon,m,a}|\xi|^{-m-a}$. Hence
$\partial_\xi^p \tilde{F}_j=O_{\epsilon,F,m,p}(|\xi|^{-m})$ for all $m,p$,
so $\tilde{F}\in\cS(\R)^2$.

For such $\tilde{F}$ set
\begin{equation}\label{eq:dft-data-correction}
 \begin{aligned}
 \Gamma_{\tilde{F}}(\eta)&:=\chi_0(\eta)\sum_j b_j\tilde{F}_j(k_j(\eta)),\\
 \check\Gamma_{\tilde{F}}(s)&:=\frac{1}{2\pi}\int_\R e^{is\eta}\Gamma_{\tilde{F}}(\eta)\,d\eta,
 & h_{\tilde{F}}(t)&:=-\int_t^\infty\check\Gamma_{\tilde{F}}(s)\,ds .
 \end{aligned}
\end{equation}
Since $\Gamma_{\tilde{F}}\in C_c^\infty(\R)$, we have $\check\Gamma_{\tilde{F}}\in\cS(\R)$ and
\[
 h_{\tilde{F}}'=\check\Gamma_{\tilde{F}},\qquad
 h_{\tilde{F}}(t)=O_N(t^{-N}), \quad t\to+\infty,\ N\in\N,\qquad
 \lim_{t\to-\infty}h_{\tilde{F}}(t)=-\Gamma_{\tilde{F}}(0).
\]

\begin{prop}
\label{prop:dft-semigroup-transform}
Let $F\in\cS(\R)^2$ and let $\tilde{F}$ be its distorted Fourier transform.
For $t\in\R$ and $\sigma>1/2$, we have in $L^2_{-\sigma}$
\begin{equation}\label{eq:dft-combined-channel-inversion}
 e^{t\cL_c}F=(P_++tP_0)F+h_{\tilde{F}}(t)U_c'
   +\frac{1}{2\pi}\sum_j\int_\R
          e^{it\omega_j(\xi)}\phi_j(\cdot,\xi)\tilde{F}_j(\xi)\,d\xi .
\end{equation}
The integrals converge absolutely in $L^2_{-\sigma}$ with integrands
continuous at zero. Also,
\[
 \ker\mathcal F_c=\operatorname{span}\{\bY_0,\bY_1\},\qquad
 \mathcal F_c(\mathscr S_\perp)=\mathcal F_c(\cS(\R)^2).
\]
The inverse of $\mathcal F_c|_{\mathscr S_\perp}$ on this range is
\begin{equation}\label{eq:dft-inverse-transform}
 \mathcal F_c^{-1}\tilde{F}:=h_{\tilde{F}}(0)U_c'
   +\frac{1}{2\pi}\sum_j\int_\R\phi_j(\cdot,\xi)\tilde{F}_j(\xi)\,d\xi ,
 \qquad \mathcal F_c^{-1}\mathcal F_c=I-P_+ .
\end{equation}
For $F\in\mathscr S_\perp$,
$e^{t\cL_c}F=\mathcal F_c^{-1}((e^{it\omega_j}\tilde{F}_j)_j)$.
\end{prop}
\begin{proof}
By \eqref{eq:root-projections-stone} and \eqref{eq:dft-mode-residues},
\begin{equation*}
 (P_+-P_-)F
 =\bY_0\langle F,\bY_{0,+}^*-\bY_{0,-}^*\rangle
 =U_c'\sum_j b_j\tilde{F}_j(0)=U_c'\Gamma_{\tilde{F}}(0).
\end{equation*}
Take $\Gamma:=U_c'\Gamma_{\tilde{F}}$ in \eqref{eq:dft-flexible-inversion}.
By \eqref{eq:dft-rank-two-jump} and \eqref{eq:dft-regular-Fourier-basis},
\[
 2\pi\mathcal E_c(\eta)F-\frac{U_c'\Gamma_{\tilde{F}}(\eta)}{i\eta}
 =\sum_j\frac{\phi_j(\cdot,k_j(\eta))\tilde{F}_j(k_j(\eta))}
                    {v_j(k_j(\eta))},\qquad \eta\ne0 .
\]
Now $-\int_t^\infty\check\Gamma(s)\,ds=h_{\tilde{F}}(t)U_c'$ and
$d\eta=v_j(\xi)\,d\xi$ on $\eta=\omega_j(\xi)$, proving
\eqref{eq:dft-combined-channel-inversion}. Continuity at zero and
absolute convergence follow from Lemma~\ref{lem:dft-physical-bounded-bases},
Lemma~\ref{lem:dft-transported-remainder} and
\[
 \|\phi_j(\cdot,\xi)\tilde{F}_j(\xi)\|_{L^2_{-\sigma}}
 \lesssim_\epsilon\|\langle x\rangle^{-\sigma}\|_2\,|\tilde{F}_j(\xi)| .
\]

At $t=0$, \eqref{eq:dft-combined-channel-inversion} and
$\mathcal F_cP_+=0$ give
\[
 \tilde{F}=0\ \Longleftrightarrow\ F=P_+F,\qquad
 \mathcal F_c(I-P_+)F=\tilde{F} .
\]
Since $(I-P_+)\cS(\R)^2=\mathscr S_\perp$, this proves the kernel and
range identities and \eqref{eq:dft-inverse-transform}. For
$F\in\mathscr S_\perp$, \eqref{eq:dft-projection-commutator} gives
$P_+e^{t\cL_c}F=0$, so the last assertion follows from
\eqref{eq:dft-diagonalization}.
\end{proof}

\begin{cor}\label{cor:dft-Hamiltonian-pairing}
For $F,G\in\cS(\R)^2$, with $\cH_c$ and $\beta_j$ as in \eqref{eq:dft-Hamiltonian},
\begin{equation*}
 \begin{aligned}
 \int_\R(\cH_cF)^T\overline G\,dx
 ={}&\epsilon^{1/2}\vartheta^{-1}\langle F,\bY_1^*\rangle
                          \overline{\langle G,\bY_1^*\rangle}\\
 &+\frac{1}{2\pi}\sum_j\int_\R\beta_j(\xi)
     (\mathcal F_cF)_j(\xi)\overline{(\mathcal F_cG)_j(\xi)}\,d\xi .
 \end{aligned}
\end{equation*}
\end{cor}
\begin{proof}
Apply $\langle\cdot,\cH_cG\rangle$ to \eqref{eq:dft-combined-channel-inversion} at $t=0$.
The correction vanishes since $\cH_cU_c'=0$.
By symmetry of $\cH_c$ and \eqref{eq:dft-Hamiltonian-dual},
\begin{align*}
 \cH_cP_+F&=\epsilon^{1/2}\vartheta^{-1}\bY_1^*
                           \langle F,\bY_1^*\rangle,\\
 \int_\R\phi_j^T\cH_c\overline G\,dx
 &=\int_\R(\cH_c\phi_j)^T\overline G\,dx
   =\beta_j\overline{(\mathcal F_cG)_j} .\qedhere
\end{align*}
\end{proof}

\subsection{Mapping properties}\label{sec:dft-mapping}

We prove that $\mathcal F_c:\mathscr S_\perp\to\cS(\R)^2$ is bijective
and establish weighted Sobolev estimates for $\mathcal F_c$ and its inverse.

\begin{lem}\label{lem:dft-mapping}
Let $k,m\in\N$ and $F,g\in\cS(\R)^2$. With $h_g$ and $\mathcal F_c^{-1}g$
defined by \eqref{eq:dft-data-correction} and \eqref{eq:dft-inverse-transform},
we have
\begin{align}
 \sum_j\|\langle\xi\rangle^k\tilde{F}_j\|_{H^m}
 &\lesssim_{\epsilon,k,m}\|\langle x\rangle^m F\|_{H^k},
 \label{eq:dft-forward-mapping}\\
 \|\langle x\rangle^m(\mathcal F_c^{-1}g-h_g(0)U_c')\|_{H^k}
 &\lesssim_{\epsilon,k,m}\sum_j\|\langle\xi\rangle^k g_j\|_{H^m}.
 \label{eq:dft-regular-mapping}
\end{align}
\end{lem}
\begin{proof}
We first prove \eqref{eq:dft-forward-mapping} and \eqref{eq:dft-regular-mapping}
for $k=0$. Use \eqref{eq:dft-bounded-physical-principal-parts} and
\eqref{eq:dft-high-frozen-physical-principal-parts} with cutoffs
$\chi(\omega_j)$ and $1-\chi(\omega_j)$, respectively.
By \eqref{eq:dft-physical-bounded-remainder-bounds} and
\eqref{eq:dft-high-physical-remainder-bounds}, each remainder $R$,
including its cutoff, satisfies, for some $\gamma>0$,
\[
 \langle x\rangle^m|R|+\sum_{p=0}^m|\partial_\xi^p R|
 \lesssim_{\epsilon,m} e^{-\gamma|x|}\langle\xi\rangle^{-1}\in L^2_{x,\xi}.
\]
Cauchy--Schwarz gives both estimates for these terms.

Each principal term is $e^{\pm iXq}A(x,\xi)$ with $X=x$ or $X_l^\nu$
and $q=q_{lj}$. By \eqref{eq:dft-cross-channel-frequency} and
\eqref{eq:dft-high-spatial-coordinates},
$X',q'\asymp_\epsilon 1$, $\langle X\rangle\asymp\langle x\rangle$ and
$q'\in W^{m,\infty}$. The amplitudes satisfy
\begin{equation}\label{eq:dft-amplitude-variation}
 \|A(x,\cdot)\|_{W^{m,\infty}}
 +e^{\gamma|x|}\|\partial_x A(x,\cdot)\|_{W^{m,\infty}}\lesssim_{\epsilon,m} 1 .
\end{equation}
For the cutoffs and scattering coefficients use
\eqref{eq:dft-spatial-cutoffs} and \eqref{eq:dft-scattering-low-bounds}.
For $a_j^\nu,b_j^\nu$ in \eqref{eq:dft-high-local-symbols}, use
\eqref{eq:localized-solitary-wave}, \eqref{eq:high-algebraic-symbol-bounds}
and the bounds for $\phi_r^\nu-i\xi X_j^\nu$ and its $x$ derivative
in the proof of Lemma~\ref{lem:dft-transported-remainder}.

For $a=a(\xi)$, Plancherel's theorem with $y=X(x)$ and $z=q(\xi)$ gives
\[
 \begin{aligned}
 \left\|a\int_\R e^{-iXq}F\,dx\right\|_{H^m}
 &\lesssim_{\epsilon,m}\|a\|_{W^{m,\infty}}\left\|(F/X')\circ X^{-1}\right\|_{L^2_m}
 \lesssim_m\|a\|_{W^{m,\infty}}\|F\|_{L^2_m},\\
 \left\|\int_\R e^{iXq}a g_j\,d\xi\right\|_{L^2_m}
 &\lesssim_m\left\|(ag_j/q')\circ q^{-1}\right\|_{H^m}
 \lesssim_{\epsilon,m}\|a\|_{W^{m,\infty}}\|g_j\|_{H^m}.
 \end{aligned}
\]
Write
\[
 A(x,\xi)=A(-\infty,\xi)+
 \int_\R \mathbf1_{\{x\ge s\}}\partial_s A(s,\xi)\,ds .
\]
Apply the two estimates to $A(-\infty,\cdot)$ and $\partial_s A(s,\cdot)$.
Multiplication by $\mathbf1_{\{x\ge s\}}$ is a contraction on $L^2_m$,
and \eqref{eq:dft-amplitude-variation} gives integrability in $s$.

For general $k$, the proof of Lemma~\ref{lem:weak-inverse-Laplace-Stone} gives
\begin{equation}\label{eq:dft-graph-norms}
 \|\langle x\rangle^m F\|_{H^k}
 \asymp_{\epsilon,k,m}\sum_{r=0}^k\|\cL_c^r F\|_{L^2_m}
\end{equation}
whenever the distributional iterates on the right belong to $L^2_m$.

To prove \eqref{eq:dft-forward-mapping}, note that
$\langle\xi\rangle^k/(1+i\omega_j)^k\in W^{m,\infty}$
by \eqref{eq:dft-acoustic-branches}. Thus \eqref{eq:dft-diagonalization}
and the case $k=0$ give
\[
 \begin{aligned}
 \sum_j\|\langle\xi\rangle^k\tilde{F}_j\|_{H^m}
 &\lesssim_{\epsilon,k,m}\sum_j\|(\mathcal F_c(I+\cL_c)^kF)_j\|_{H^m}\\
 &\lesssim_{\epsilon,m}\|(I+\cL_c)^k F\|_{L^2_m}
 \lesssim_{\epsilon,k,m}\|\langle x\rangle^m F\|_{H^k}.
 \end{aligned}
\]

For \eqref{eq:dft-regular-mapping}, use \eqref{eq:dft-regular-Fourier-basis}
and $\cL_cU_c'=0$ to obtain, for $r\ge1$ and $\xi\ne0$,
\[
 \cL_c^r\phi_j=(i\omega_j)^r\underline{\phi}_j
 =(i\omega_j)^r\phi_j+(i\omega_j)^{r-1}b_jv_j\chi_0(\omega_j)U_c'.
\]
Substituting in \eqref{eq:dft-inverse-transform} and using
$d\eta=v_j\,d\xi$, we obtain
\begin{equation}\label{eq:dft-inverse-intertwining}
 \begin{aligned}
 \cL_c^r\mathcal F_c^{-1}g
 &=\frac1{2\pi}\sum_j\int_\R\phi_j(\cdot,\xi)(i\omega_j)^r g_j\,d\xi
   +\frac{U_c'}{2\pi}\int_\R(i\eta)^{r-1}\Gamma_g(\eta)\,d\eta\\
 &=\mathcal F_c^{-1}\big[((i\omega_j)^r g_j)_j\big].
 \end{aligned}
\end{equation}
The first equality holds in distributions by \eqref{eq:dft-elliptic-kernel-bound}
and Lemmas~\ref{lem:dft-physical-bounded-bases} and~\ref{lem:dft-transported-remainder}.
For the second, \eqref{eq:dft-data-correction} gives
\[
 \Gamma_{((i\omega_j)^rg_j)_j}(\eta)=(i\eta)^r\Gamma_g(\eta),\qquad
 h_{((i\omega_j)^rg_j)_j}(0)
 =-\int_0^\infty\check\Gamma_g^{(r)}(s)\,ds
 =\check\Gamma_g^{(r-1)}(0).
\]
Since $\operatorname{supp}\Gamma_g\subset\operatorname{supp}\chi_0$,
$|\check\Gamma_g^{(r-1)}(0)|\lesssim_{\epsilon,r}\|\Gamma_g\|_2
\lesssim_\epsilon\sum_j\|g_j\|_2$.
Using \eqref{eq:dft-graph-norms}, the case $k=0$ and
$(i\omega_j)^r/\langle\xi\rangle^k\in W^{m,\infty}$ for $0\le r\le k$,
we obtain
\begin{align*}
 \|\langle x\rangle^m(\mathcal F_c^{-1}g-h_g(0)U_c')\|_{H^k}
 &\lesssim_{\epsilon,k,m}\sum_j\sum_{r=0}^k\|(i\omega_j)^r g_j\|_{H^m}\\
 &\lesssim_{\epsilon,k,m}\sum_j\|\langle\xi\rangle^k g_j\|_{H^m}.\qedhere
\end{align*}
\end{proof}

\begin{prop}\label{prop:dft-mapping}
The map $\mathcal F_c:\mathscr S_\perp\to\cS(\R)^2$ is bijective
with inverse \eqref{eq:dft-inverse-transform}.
For $F\in\mathscr S_\perp$ with distorted Fourier transform $\tilde{F}$ and $k,m\in\N$,
\begin{align}
 \|F\|_{H^k}
 &\asymp_{\epsilon,k}\sum_j\|\langle\xi\rangle^k \tilde{F}_j\|_2+|h_{\tilde{F}}(0)|,
 \label{eq:dft-unweighted-equivalence}\\
 \|\langle x\rangle^m F\|_{H^k}
 &\asymp_{\epsilon,k,m}\sum_j\|\langle\xi\rangle^k \tilde{F}_j\|_{H^m},\qquad m\ge1 .
 \label{eq:dft-weighted-equivalence}
\end{align}
\end{prop}
\begin{proof}
Fix $g\in\cS(\R)^2$ and $\eta\ne0$. By \eqref{eq:dft-left-normalization}
and the independence of $\ell_\pm(k_\pm(\eta))$ proved in
Lemma~\ref{lem:dft-two-channel-factorization}, the two functionals
$F\mapsto(\mathcal F_cF)_j(k_j(\eta))$ are linearly independent.
Choose $F\in\cS(\R)^2$ with $\tilde{F}_j(k_j(\eta))=g_j(k_j(\eta))$
for both values of $j$. Since $k_j(\eta)$ is the unique zero of $\omega_j-\eta$
and $v_j>0$, division gives
\[
 g_j=\tilde{F}_j+i(\omega_j-\eta)f_j,\qquad f_j\in\cS(\R).
\]
By \eqref{eq:dft-regular-mapping} for all $k,m$, $\mathcal F_c^{-1}$ maps
$\cS(\R)^2$ into itself. Thus \eqref{eq:dft-diagonalization},
\eqref{eq:dft-inverse-transform}
and \eqref{eq:dft-inverse-intertwining} give
\[
 (\mathcal F_c\mathcal F_c^{-1}g)_j
 =\tilde{F}_j+i(\omega_j-\eta)(\mathcal F_c\mathcal F_c^{-1}f)_j .
\]
Set $\xi=k_j(\eta)$ and vary $\eta\ne0$. Then
$\mathcal F_c\mathcal F_c^{-1}g=g$ for $\xi\ne0$ and by continuity at zero.
Proposition~\ref{prop:dft-semigroup-transform} gives the asserted bijection.

Now take $F\in\mathscr S_\perp$ with distorted Fourier transform $\tilde{F}$.
Since $\mathcal F_cU_c'=0$, Lemma~\ref{lem:dft-mapping} gives
\[
 \|\langle x\rangle^m(F-h_{\tilde{F}}(0)U_c')\|_{H^k}
 \asymp_{\epsilon,k,m}\sum_j\|\langle\xi\rangle^k \tilde{F}_j\|_{H^m}
 \lesssim_{\epsilon,k,m}\|\langle x\rangle^m F\|_{H^k}.
\]
As $0\ne U_c'\in\cS(\R)^2$, the triangle inequality gives
\[
 \|\langle x\rangle^m F\|_{H^k}
 \asymp_{\epsilon,k,m}\sum_j\|\langle\xi\rangle^k \tilde{F}_j\|_{H^m}+|h_{\tilde{F}}(0)|.
\]
This gives \eqref{eq:dft-unweighted-equivalence} for $m=0$. For $m\ge1$,
\eqref{eq:dft-weighted-equivalence} follows from \eqref{eq:dft-data-correction}
and Plancherel's theorem, since $k_j'=1/(v_j\circ k_j)$ and
\begin{align*}
 |h_{\tilde{F}}(0)|&\le\|\langle s\rangle^{-1}\|_2
              \|\langle s\rangle\check\Gamma_{\tilde{F}}\|_2
 \le\|\Gamma_{\tilde{F}}\|_{H^1}
 \lesssim_\epsilon\sum_j\|\tilde{F}_j\|_{H^1}
 \lesssim_{k,m}\sum_j\|\langle\xi\rangle^k \tilde{F}_j\|_{H^m}.\qedhere
\end{align*}
\end{proof}


\section{Dispersive estimates}\label{sec:dispersion}

Using the distorted Fourier theory developed in Section~\ref{sec:dft},
we prove Theorem~\ref{thm:main} by deriving an Airy--Gaussian expansion
of $e^{t\cL_c}(I-P_+)F$ with an $O(t^{-2/3})$ remainder in
$L^\infty(\R)$.

Let $F\in\mathscr S_\perp$ have distorted Fourier transform $\tilde{F}$.
Fix $t\ge1$ and set $\nu:=x/t$.
Take $N$ in \eqref{eq:dft-frequency-cutoffs} sufficiently large.
On each branch $j=\pm1$ of \eqref{eq:dft-acoustic-branches}, set
\[
 \begin{aligned}
 \varphi(\xi;\nu)&:=\omega_j(\xi)+\nu\xi,\\
 b(x,\xi)&:=\chi_+(x)\left[\chi(\omega_j)r_j(\xi)
  +(1-\chi(\omega_j))e^{i\xi(X_j^+(x)-x)}a_j^+(x,\xi)\right]\tilde{F}_j(\xi).
 \end{aligned}
\]
Set $\mathcal C:=\{0,\pm\xi_*\}$ with $\xi_*$ as in \eqref{eq:coalescing-rays}.
The stationary frequencies satisfy $v_j(\xi_s)=-\nu$. By
\eqref{disp:eq:curvature}, a stationary point $\xi_s$ is of second order
if and only if $\xi_s\in\mathcal C$.
Near each $(\xi_0,-v_j(\xi_0))$ use the increasing coordinate
$\xi=\mathsf K(u,\nu)$ defined by \eqref{disp:eq:cubic-inverse} in Section~\ref{disp:sec:airy}. It satisfies
\begin{equation}\label{disp:eq:cubic}
 \varphi(\mathsf K(u,\nu);\nu)
 =\gamma(\nu)+\sigma\left(\frac{u^3}{3}-a(\nu)u\right),
 \qquad \sigma:=\sgn\omega_j'''(\xi_0).
\end{equation}
Choose smooth cutoffs $\eta_{\xi_0}(\xi,\nu)$ with pairwise disjoint compact supports.
Each $\eta_{\xi_0}$ equals one near $(\xi_0,-v_j(\xi_0))$ and is supported where \eqref{disp:eq:cubic}
holds and $\chi(\omega_j)=1$. In the cubic coordinate the amplitude is
\[
 B(u):=\eta_{\xi_0}(\mathsf K(u,\nu),\nu)\,
       b(x,\mathsf K(u,\nu))\mathsf K_u(u,\nu),
\]
extended by zero. Here $a,\gamma,\sigma,B$ depend on $j$ and $\xi_0$.
We sum only over real $\xi_s,u_s$ and omit the local terms
when $\eta_{\xi_0}(\cdot,\nu)\equiv0$.

Define the Airy and Gaussian profiles by
\begin{equation}\label{disp:eq:airy-profile}
 \mathsf A(t)F(x)
 :=t^{-1/3}\sum_j\sum_{\xi_0\in\mathcal C}
     e^{it\gamma}\operatorname{Ai}(-t^{2/3}a)B(0)
\end{equation}
and
\begin{equation}\label{disp:eq:gaussian-profile}
\begin{aligned}
 \mathsf G(t)F(x)
 &:=\sum_j\sum_{\substack{v_j(\xi_s)=-\nu\\\omega_j''(\xi_s)\ne0}}
 \frac{e^{it\varphi(\xi_s;\nu)+i\pi\sgn(\omega_j''(\xi_s))/4}}
      {\sqrt{2\pi t|\omega_j''(\xi_s)|}}
 \Big(1-\sum_{\xi_0\in\mathcal C}\eta_{\xi_0}(\xi_s,\nu)\Big)b(x,\xi_s)
 \\
 &\quad+\sum_j\sum_{\xi_0\in\mathcal C}
 \sum_{\substack{u_s^2=a\\u_s\ne0}}
 \frac{e^{it(\gamma-2\sigma u_s^3/3)+i\pi\sgn(\sigma u_s)/4}}
      {\sqrt{4\pi t|u_s|}}\,[B(u_s)-B(0)] .
\end{aligned}
\end{equation}

\begin{prop}\label{disp:prop:pointwise}
For $F\in\mathscr S_\perp$ and $t\ge1$,
\begin{equation}\label{disp:eq:full}
 e^{t\cL_c}F=\mathsf A(t)F+\mathsf G(t)F+\mathsf R(t)F,
\end{equation}
where
\[
 \begin{aligned}
 &t^{1/3}\|\mathsf A(t)F\|_\infty
 +t^{1/2}\|\mathsf G(t)F\|_\infty
 +t^{2/3}\|\mathsf R(t)F\|_\infty\\
 &\qquad\lesssim_\epsilon\sum_{j=\pm1}\left(\|\langle\xi\rangle^2\tilde{F}_j\|_{H^1}
                  +\|\chi(\omega_j)\partial_\xi^2\tilde{F}_j\|_2\right).
 \end{aligned}
\]
\end{prop}

\begin{proof}[Proof of Theorem~\ref{thm:main}]
For $F\in\cS(\R)^2$ with distorted Fourier transform $\tilde{F}$,
\eqref{eq:dft-one-sided-projection}, \eqref{eq:dft-projection-commutator}
and \eqref{eq:dft-diagonalization} give
\[
 \begin{aligned}
 &(I-P_+)F\in\mathscr S_\perp,\qquad \mathcal F_c(I-P_+)F=\tilde{F},\\
 &e^{t\cL_c}(I-P_+)F=e^{t\cL_c}F-(P_++tP_0)F .
 \end{aligned}
\]
Apply Proposition~\ref{disp:prop:pointwise} to $(I-P_+)F$.
The profiles in \eqref{disp:eq:airy-profile} and
\eqref{disp:eq:gaussian-profile} depend on $F$ only through $\tilde{F}$.
By \eqref{eq:dft-forward-mapping} with $(k,m)=(2,1)$ and $(0,2)$,
\begin{equation}\label{eq:dft-dispersive-data}
 \sum_j\left(\|\langle\xi\rangle^2\tilde{F}_j\|_{H^1}
       +\|\chi(\omega_j)\partial_\xi^2\tilde{F}_j\|_2\right)
 \lesssim_\epsilon\|\langle x\rangle F\|_{H^2}+\|F\|_{L^2_2}.
\end{equation}
This proves the estimate. If $P_+F=0$, then $P_0F=P_0P_+F=0$.
\end{proof}

In the rest of this section, we prove Proposition~\ref{disp:prop:pointwise}.

\subsection{Reduction to the stationary points}\label{disp:sec:jost}

By homogeneity we assume that the sum on the right in
Proposition~\ref{disp:prop:pointwise} is at most one. We first show that,
uniformly in $x$,
\begin{equation}\label{disp:eq:projected-inversion}
 e^{t\cL_c}F(x)=\frac1{2\pi}\sum_j
  \int_\R e^{it\varphi(\xi;\nu)}b(x,\xi)\,d\xi+O(t^{-1}).
\end{equation}
We have $P_+F=P_0F=0$ by \eqref{eq:dft-one-sided-projection}.
In \eqref{eq:dft-combined-channel-inversion}, the correction satisfies
\[
 |h_{\tilde{F}}(t)|\le\frac1{2\pi}\int_t^\infty s^{-2}\|\Gamma_{\tilde{F}}''\|_1\,ds
 \lesssim t^{-1}.
\]
Indeed, two integrations by parts in \eqref{eq:dft-data-correction}
give the first inequality. Since $\chi\chi_0=\chi_0$ and
$k_j'=1/(v_j\circ k_j)$,
\[
 \|\Gamma_{\tilde{F}}''\|_1\lesssim\sum_j\|\chi_0(\tilde{F}_j\circ k_j)\|_{H^2}
 \lesssim\sum_j\|\chi(\omega_j)\tilde{F}_j\|_{H^2}\lesssim1 .
\]

Insert \eqref{eq:dft-bounded-physical-principal-parts} and
\eqref{eq:dft-high-frozen-physical-principal-parts} in
\eqref{eq:dft-combined-channel-inversion}. The terms with $\chi_+$
give the integrals in \eqref{disp:eq:projected-inversion}.
The other phases are $t\omega_j+zq_{lj}$ with $z=x,X_l^-(x)$ on
$\operatorname{supp}\chi_-$, or $z=0$ for the remainders.
By \eqref{eq:dft-spatial-cutoffs} and \eqref{eq:dft-high-spatial-coordinates},
$z\ge-C$. Since $v_j\asymp1$ and $v_j'$ is bounded,
\eqref{eq:dft-cross-channel-frequency} gives, for large $t$,
\[
 tv_j+zq_{lj}'=v_j\left(t+\frac{z}{v_l(q_{lj})}\right)\gtrsim t+|z|,
 \qquad |tv_j'+zq_{lj}''|\lesssim t+|z|.
\]
By \eqref{eq:dft-scattering-low-bounds},
\eqref{eq:dft-physical-bounded-remainder-bounds},
\eqref{eq:dft-high-local-symbol-bounds} and
\eqref{eq:dft-high-physical-remainder-bounds}, each remaining amplitude $B$
satisfies
\[
 \|B\|_{W^{1,1}}\lesssim\|\tilde{F}_j\|_{W^{1,1}}
 \lesssim\|\langle\xi\rangle^{-2}\|_2\|\langle\xi\rangle^2\tilde{F}_j\|_{H^1}
 \lesssim1.
\]
Thus
\[
 \left|\int_\R e^{i(t\omega_j+zq_{lj})}B\,d\xi\right|
 \le\left\|\partial_\xi\left(\frac B{tv_j+zq_{lj}'}\right)\right\|_1
 \lesssim t^{-1}.
\]
For bounded $t$ we use $\|B\|_1$. This proves
\eqref{disp:eq:projected-inversion}.

Fix $j$ and work componentwise. Differentiating $v_j$ gives
\begin{equation}\label{disp:eq:curvature}
 \omega_j''(\xi)=j\frac{\xi(K\xi^4-2K\xi^2-3K-3)}
 {(1+\xi^2)^{5/2}[K(1+\xi^2)+1]^{3/2}}.
\end{equation}
Thus $v_j'$ has precisely three zeros, all simple, at
$0,\pm\xi_*$. It follows that $v_j(\xi_s)=-\nu$ has at most four
roots. We split the amplitude as
\begin{equation}\label{disp:eq:split}
 b=\Big(1-\sum_{\xi_0\in\mathcal C}\eta_{\xi_0}\Big)b
       +\sum_{\xi_0\in\mathcal C}\eta_{\xi_0}b .
\end{equation}
Since $|X_j^+-x|\lesssim1$ and $\chi(\omega_j)=1$ on the supports
of $\eta_{\xi_0}$, the product rule and
\eqref{eq:dft-high-local-symbol-bounds} give
\begin{equation}\label{disp:eq:amplitude}
 \|\langle\xi\rangle^2 b\|_{H^1}
 +\sum_{\xi_0\in\mathcal C}\|\eta_{\xi_0}b\|_{H^2}\lesssim1 .
\end{equation}

\subsection{The Gaussian profiles}
\label{disp:sec:gaussian}

We first estimate the error at a first-order stationary point $\xi_s$
of a real phase $f$. Suppose that $f'(\xi_s)=0$ and, for $|\xi-\xi_s|<L$,
\[
 |f''(\xi)|\asymp|f''(\xi_s)|>0,\qquad
 L|f'''(\xi)|\lesssim|f''(\xi_s)|.
\]
Let $b$ be supported in this interval. Set $\sigma:=\sgn f''(\xi_s)$ and
\[
 w:=(\xi-\xi_s)\left[2\sigma\int_0^1(1-r)
            f''(\xi_s+r(\xi-\xi_s))\,dr\right]^{1/2},
 \qquad B(w):=b(\xi)\frac{d\xi}{dw}.
\]
Then $f(\xi)=f(\xi_s)+\sigma w^2/2$ and
$B(0)=b(\xi_s)/\sqrt{|f''(\xi_s)|}$. Extend $B$ by zero.
Subtracting the Gaussian term and using the Fresnel integral gives
\begin{equation}\label{disp:eq:gaussian}
 \begin{aligned}
 &\frac1{2\pi}\int_\R e^{itf(\xi)}b(\xi)\,d\xi
 -\frac{e^{itf(\xi_s)+i\pi\sigma/4}}{\sqrt{2\pi t|f''(\xi_s)|}}b(\xi_s)\\
 &\qquad=\frac{e^{itf(\xi_s)}}{2\pi}
 \int_\R e^{it\sigma w^2/2}\big[B(w)-B(0)\big]\,dw .
 \end{aligned}
\end{equation}
Since $|B(w)-B(0)|\le |w|^{1/2}\|B'\|_2$, the part with
$|w|\le t^{-1/2}$ is $O(t^{-3/4}\|B'\|_2)$. On the complement,
integration by parts gives the same bound,
\[
 \begin{aligned}
 \left|\int_{|w|>t^{-1/2}}e^{it\sigma w^2/2}[B(w)-B(0)]\,dw\right|
 &\lesssim t^{-3/4}\|B'\|_2\\
 &\quad+t^{-1}\int_{|w|>t^{-1/2}}
 \left(\frac{|B'(w)|}{|w|}+\frac{\|B'\|_2}{|w|^{3/2}}\right)dw\\
 &\lesssim t^{-3/4}\|B'\|_2 .
 \end{aligned}
\]
Dividing $\sigma ww'=f'(\xi)$ by $\xi-\xi_s$ gives
\[
 w'=\frac{\sigma\int_0^1 f''(\xi_s+r(\xi-\xi_s))\,dr}
 {\left[2\sigma\int_0^1(1-r)f''(\xi_s+r(\xi-\xi_s))\,dr\right]^{1/2}} .
\]
Consequently,
\[
 w'\asymp |f''(\xi_s)|^{1/2},\qquad |w''|\lesssim L^{-1}w',
 \qquad B'(w)=\frac{b'(\xi)}{(w')^2}-\frac{b(\xi)w''}{(w')^3}.
\]
Thus the error in \eqref{disp:eq:gaussian} is bounded by
\begin{equation}\label{disp:eq:gaussian-error}
 Ct^{-3/4}\|B'\|_2
 \lesssim (t|f''(\xi_s)|)^{-3/4}
       \big(\|b'\|_2+L^{-1}\|b\|_2\big).
\end{equation}

We now apply \eqref{disp:eq:gaussian} with $f=\varphi$ to the first term
of \eqref{disp:eq:split}, writing $b$ for the amplitude localized by each cutoff.
On bounded frequency intervals the support of this term satisfies
\[
 |v_j(\xi)+\nu|+|\omega_j''(\xi)|\gtrsim1 .
\]
For some fixed $\delta>0$, if $|v_j(\xi)+\nu|$ is sufficiently small,
then $|v_j'|\gtrsim1$ on $[\xi-8\delta,\xi+8\delta]$ and
$v_j(\xi_s)=-\nu$ has a unique solution with $|\xi_s-\xi|\le\delta$.
Use smooth cutoffs with pairwise disjoint supports, each supported in $|\xi-\xi_s|<2\delta$
and equal to one on $|\xi-\xi_s|\le\delta$.
By \eqref{disp:eq:amplitude} and \eqref{disp:eq:gaussian-error},
each Gaussian term is $O(t^{-1/2})$ with error $O(t^{-3/4})$.
On the remaining bounded set $|v_j+\nu|\gtrsim1$, so one integration
by parts gives $O(t^{-1})$.

It remains to consider the case $|\xi_s|\to\infty$. By the oddness of $\varphi$, it
suffices to treat $\xi>0$. For $M$ sufficiently large, choose a smooth cutoff supported in $\{\xi\ge M\}$
and equal to one for $\xi\ge2M$. On $\xi>M/4$,
\eqref{disp:eq:curvature} gives
\[
 j\omega_j''(\xi)\asymp\xi^{-3},\qquad
 |\omega_j'''(\xi)|\lesssim\xi^{-4}.
\]
There is at most one root $\xi_s>M/2$. If it exists, localize to
$|\xi-\xi_s|<\xi_s/4$ by a smooth cutoff equal to one for
$|\xi-\xi_s|\le\xi_s/8$, with derivative $O(\xi_s^{-1})$.
For the localized amplitude, \eqref{disp:eq:amplitude} gives
\[
 \|b\|_\infty+\|b\|_2+\|b'\|_2\lesssim\xi_s^{-2}.
\]
The Gaussian term is $O(t^{-1/2}\xi_s^{-1/2})$. For
$\xi_s\le t^{1/3}$, \eqref{disp:eq:gaussian-error} with $L=\xi_s/4$
bounds the error by
\[
 C(t\xi_s^{-3})^{-3/4}\xi_s^{-2}
 =Ct^{-3/4}\xi_s^{1/4}\le Ct^{-2/3}.
\]
For $\xi_s>t^{1/3}$ the Gaussian term itself is $O(t^{-2/3})$.
Set $d:=\xi_s^3/t$. On $|\xi-\xi_s|\le d$ the integral is bounded by
$C\sqrt d\,\|b\|_2$. Elsewhere on the support of the cutoff,
$|\varphi'|\asymp\xi_s^{-3}|\xi-\xi_s|$. Integrating by parts
there and including the boundary terms gives
\[
 \begin{aligned}
 \left|\int e^{it\varphi}b\,d\xi\right|
 &\lesssim\sqrt d\,\|b\|_2+
 \frac{\xi_s^3}{t}\left(d^{-1/2}\|b'\|_2+d^{-1}\|b\|_\infty\right)\\
 &\lesssim t^{-1/2}\xi_s^{-1/2}+\xi_s^{-2}\lesssim t^{-2/3}.
 \end{aligned}
\]

On the remaining high frequencies,
\[
 |\varphi'|\gtrsim\xi^{-2},\qquad
 |(1/\varphi')'|\lesssim\xi .
\]
Indeed, if the root exists, then
$|\varphi'|\asymp|\xi^{-2}-\xi_s^{-2}|$ and
$|\xi-\xi_s|\ge\xi_s/8$. Otherwise $-\nu$ lies outside the range of
$v_j$ on $(M/2,\infty)$, and
\[
 |\varphi'|\gtrsim
 \min\left\{\int_{M/2}^\xi r^{-3}\,dr,\int_\xi^\infty r^{-3}\,dr\right\}
 \gtrsim\xi^{-2}, \quad \xi\ge M.
\]
Integrating by parts below $\sqrt t$ with a smooth cutoff and using
\eqref{disp:eq:amplitude} above it, we obtain
\[
 \begin{aligned}
 \left|\int_0^\infty e^{it\varphi}b\,d\xi\right|
 &\lesssim t^{-1}\int_0^{2\sqrt t}
     (\xi^2|b'|+\xi|b|)\,d\xi+\int_{\sqrt t}^\infty|b|\,d\xi\\
 &\lesssim t^{-1}t^{1/4}
       +\left(\int_{\sqrt t}^\infty \xi^{-4}\,d\xi\right)^{1/2}
 \lesssim t^{-3/4}.
 \end{aligned}
\]

\subsection{The Airy profiles}
\label{disp:sec:airy}

We first construct the coordinate in \eqref{disp:eq:cubic} near a
second-order stationary point $\xi_0\in\mathcal C$.
Let $d:=-\sigma(\nu+v_j(\xi_0))$ and set
\[
 y:=(\xi-\xi_0)
 \left[\sigma\int_0^1(1-r)\omega_j'''(\xi_0+r(\xi-\xi_0))\,dr\right]^{1/2}.
\]
Then $v_j(\xi)-v_j(\xi_0)=\sigma y^2$. The inverse $\xi=\xi(y)$
is real analytic with $\xi'(0)>0$. For
$P(y,d):=\varphi(\xi(y);-v_j(\xi_0)-\sigma d)$,
\[
 P_y(y,d)=\sigma(y^2-d)\xi'(y),\qquad
 \frac{d}{dy}P(y,y^2)=-2\sigma y\xi(y).
\]
Separating the even and odd powers in the Taylor series gives
\[
 P(y,y^2)=\gamma-\frac{2\sigma}{3}y^3\ell(y^2)^3,\qquad
 \gamma:=\frac{P(y,y^2)+P(-y,y^2)}2,\qquad \ell(0)^3=\xi'(0).
\]
Here the even part defines $\gamma$ as a function of $d=y^2$,
and both $\gamma$ and $\ell$ extend analytically to small negative $d$.
The difference
\[
 P(y,d)-\gamma-\sigma\ell(d)^3(y^3/3-dy)
\]
and its $y$-derivative vanish for $d=y^2$. Differentiating along
$d=y^2$ shows that its $d$-derivative vanishes there as well, first
for $y\ne0$ and then by continuity. Taylor's formula in $d$ gives
\[
 P(y,d)=\gamma+\sigma\ell(d)^3(y^3/3-dy)+\sigma(y^2-d)^2H(y,d)
\]
with $H$ analytic. Put $a:=d\ell(d)^2$ and
$u:=\ell(d)y+(y^2-d)h$. Expanding $u^3/3-au$ gives
\eqref{disp:eq:cubic} provided
\[
 \ell(d)^2h+\ell(d)yh^2+\tfrac13(y^2-d)h^3=H(y,d).
\]
At $(y,d)=(0,0)$ this equation is linear in $h$ with coefficient
$\ell(0)^2>0$. The implicit function theorem gives $h=h(y,d)$.
Since $u_y(0,0)=\ell(0)>0$, we can solve locally for $y=y(u,d)$
at fixed $d$. Define
\begin{equation}\label{disp:eq:cubic-inverse}
 \mathsf K(u,\nu):=\xi(y(u,d)),\qquad d=-\sigma(\nu+v_j(\xi_0)).
\end{equation}
Then \eqref{disp:eq:cubic} holds and
$\mathsf K_u=\xi'(y)/u_y(y,d)\asymp1$.

We now estimate the integral with amplitude $\eta_{\xi_0}b$ in
\eqref{disp:eq:split}. By \eqref{disp:eq:amplitude} and the smoothness
of $\mathsf K$,
\[
 \|B\|_\infty+\|B'\|_\infty\lesssim\|B\|_{H^2}\lesssim1 .
\]
When $\nu=-v_j(\xi_0)$,
we have $a=0$ and $\mathsf K(0,\nu)=\xi_0$. Differentiating
\eqref{disp:eq:cubic} three times at $u=0$ gives
\[
 \omega_j'''(\xi_0)\mathsf K_u(0,\nu)^3=2\sigma,\qquad
 B(0)=\left(\frac2{|\omega_j'''(\xi_0)|}\right)^{1/3}b(x,\xi_0).
\]
Using $\operatorname{Ai}(z):=\frac1{2\pi}\int_\R e^{i(w^3/3+zw)}\,dw$
and $w:=\sigma t^{1/3}u$, we obtain
\begin{equation}\label{disp:eq:airy}
 \begin{aligned}
 &\frac1{2\pi}\int_\R e^{it\varphi}\eta_{\xi_0}b\,d\xi
   -e^{it\gamma}t^{-1/3}\operatorname{Ai}(-t^{2/3}a)B(0)\\
 &\qquad=\frac{e^{it\gamma}}{2\pi}
    \int_\R e^{it\sigma(u^3/3-au)}[B(u)-B(0)]\,du .
 \end{aligned}
\end{equation}
Each term in \eqref{disp:eq:airy-profile} is $O(t^{-1/3})$. Indeed, the set $\{|w^2+z|\le1\}$
has length at most $2\sqrt{2}$ for every $z\in\R$. On each connected component of
$\{|w^2+z|>1\}\cap[0,\infty)$ or $\{|w^2+z|>1\}\cap(-\infty,0]$,
$1/(w^2+z)$ is monotone and bounded by one in absolute value. One integration by parts on each component gives
$|\operatorname{Ai}(z)|\lesssim1$.

The amplitude on the right of \eqref{disp:eq:airy} satisfies
\[
 |B(u)-B(0)|\lesssim |u|,\qquad |B'(u)|\lesssim1 .
\]
At the first-order stationary points $u_s=\pm\sqrt a$ for $a>0$,
\[
 u_s^3/3-au_s=-2u_s^3/3,\qquad
 |B(u_s)-B(0)|=\left|\int_0^{u_s}B'(r)\,dr\right|\lesssim |u_s|.
\]
Hence each term in the second sum of \eqref{disp:eq:gaussian-profile}
is $O(t^{-1/2}|u_s|^{1/2})$ and tends to zero as the roots merge.

For $a\le t^{-2/3}$ the contribution of these roots is $O(t^{-2/3})$. On $|u|\ge2t^{-1/3}$ we have $|u^2-a|\gtrsim u^2$.
Integrating by parts there gives
\[
 \begin{aligned}
 &\left|\int_\R e^{it\sigma(u^3/3-au)}[B(u)-B(0)]\,du\right|\\
 &\qquad\lesssim \int_0^{2t^{-1/3}}u\,du+
 \frac1t\left(t^{1/3}+\int_{2t^{-1/3}}^\infty u^{-2}\,du\right)
 \lesssim t^{-2/3}.
 \end{aligned}
\]

Now let $s:=\sqrt a>t^{-1/3}$.
Take smooth cutoffs $\theta_\pm$ supported on $|u\mp s|<s/2$,
equal to one on $|u\mp s|\le s/4$, with $|\theta_\pm'|\lesssim s^{-1}$.
Then
\[
 \|\theta_\pm[B-B(0)]\|_2\lesssim s^{3/2},\qquad
 \|(\theta_\pm[B-B(0)])'\|_2\lesssim s^{1/2}.
\]
The absolute value of the second derivative of the phase is $2|u|\asymp s$ on the support of each cutoff $\theta_\pm$.
By \eqref{disp:eq:gaussian} and \eqref{disp:eq:gaussian-error}
with $L=s/2$, the error after subtracting the two Gaussian terms is
bounded by
\[
 C(ts)^{-3/4}s^{1/2}=Ct^{-3/4}s^{-1/4}\lesssim t^{-2/3}.
\]
On the remaining support $|u^2-a|\gtrsim u^2+s^2$. The derivative of
$(1-\theta_+-\theta_-)[B(u)-B(0)]$ is bounded, so integration by parts
bounds the remaining integral by
\[
 \frac Ct\int_\R\left(\frac1{u^2+s^2}
             +\frac{u^2}{(u^2+s^2)^2}\right)du
 \lesssim (ts)^{-1}\lesssim t^{-2/3}.
\]

Summing the contributions of \eqref{disp:eq:split} over the two
branches in \eqref{disp:eq:projected-inversion} gives
\eqref{disp:eq:full}. Since each branch has at most four stationary
frequencies, the bounds above prove Proposition~\ref{disp:prop:pointwise}.
\qed

\section*{Acknowledgements}

\section*{Statements of AI assistance}

The authors declare that the main ideas and the key arguments of this paper were developed by the authors themselves in July and August 2026.
During the subsequent preparation of the manuscript, the authors used AI tools, including ChatGPT 6, ChatGPT 6.2 and DeepSeek V4.1 flash, to help with manuscript review and language polishing. All mathematical arguments and proofs were independently verified by the authors, who take full responsibility for the mathematical results and the final text.

\appendix

\section{Proof of Proposition~\ref{prop:profile-c-derivatives}}
\label{app:profile-c-derivatives}

By \cite[(2.4)]{Bae-Kwon2022}, the first integral of \eqref{eq:stat-system} is
\[
 \frac12(\partial_x\phi_c)^2=g(n_c,c),\qquad
 g(n,c):=e^{H_c(n)}-1-\frac{c^2n}{1+n}+Kn.
\]
Using $\phi_c=H_c(n_c)$ and the rescaling in Section~\ref{sec:solitary-waves}, we obtain
\begin{equation}\label{eq:app-profile-first-integral}
 (\ch n_\epsilon')^2=F(\epsilon,\ch n_\epsilon),\qquad
 F(\epsilon,z):=\frac{2g(\epsilon z,V+\epsilon)}
                   {\epsilon^3 H_{V+\epsilon}'(\epsilon z)^2}.
\end{equation}
Here $\ch n_\epsilon':=\partial_X\ch n_\epsilon$.
We have $g(0,c)=\partial_n g(0,c)=0$ and, by
\cite[(3.5a)--(3.5b)]{Bae-Kwon2019} with density $1+n$, $\sigma=K$
and $\gamma=1$,
\[
 \partial_n^2g(0,V+\epsilon)=2V\epsilon+O(\epsilon^2),\qquad
 \partial_n^3g(0,V)=-2V^2.
\]
Since $g$ is analytic and $H_V'(0)=1$, a Taylor expansion for bounded $z$ gives
\begin{equation}\label{eq:app-profile-expansion}
 \frac{F(\epsilon,z)}{z^2}
 =\frac{\epsilon^{-1}\partial_n^2g(0,c)
        +\frac z3\partial_n^3g(0,c)+O(\epsilon z^2)}
       {H_c'(\epsilon z)^2}
 =2V-\frac23V^2z+O(\epsilon).
\end{equation}
In particular, $F(\epsilon,z)/z^2$ extends analytically across $\epsilon z=0$.

By evenness, \eqref{eq:KdV-limit} and
\eqref{eq:app-profile-first-integral}--\eqref{eq:app-profile-expansion},
\[
 F(\epsilon,\ch n_\epsilon(0))=0,\qquad
 \ch n_\epsilon(0)\longrightarrow\frac3V,\qquad
 \partial_zF(0,3/V)=-6.
\]
The implicit function theorem gives smooth dependence of $\ch n_\epsilon(0)$
on $\epsilon$ up to $\epsilon=0$. By
Proposition~\ref{thm-existence-of-solitary-waves}, $\ch n_\epsilon'\ne0$
for $X\ne0$. Differentiating \eqref{eq:app-profile-first-integral} there
and extending by continuity to $X=0$, we obtain
\[
 \ch n_\epsilon''=\frac12\partial_zF(\epsilon,\ch n_\epsilon),
 \qquad \ch n_\epsilon'(0)=0.
\]
Smooth dependence on the initial data and the parameter gives
\[
 \sup_{|X|\le R}\left|\partial_X^j\partial_\epsilon\ch n_\epsilon(X)\right|
 \le C_{j,R},\qquad R>0,\quad j\in\N.
\]

For $X>0$, differentiating \eqref{eq:app-profile-first-integral} at fixed $X$
yields
\begin{equation}\label{eq:app-profile-quotient}
 \partial_X\left(\frac{\partial_\epsilon\ch n_\epsilon}{\ch n_\epsilon'}\right)
 =\frac{2\ch n_\epsilon'\partial_\epsilon\ch n_\epsilon'
        -2\ch n_\epsilon''\partial_\epsilon\ch n_\epsilon}
       {2(\ch n_\epsilon')^2}
 =\frac{(\partial_\epsilon F)(\epsilon,\ch n_\epsilon)}
       {2F(\epsilon,\ch n_\epsilon)}.
\end{equation}
For $X\ge1$, monotonicity and \eqref{eq:KdV-limit} give
\[
 0<\ch n_\epsilon(X)\le\ch n_\epsilon(1)
 \longrightarrow\Psi_{KdV}(1)<\frac3V,\qquad
 \ch n_\epsilon'(1)\longrightarrow\Psi_{KdV}'(1)<0.
\]
By \eqref{eq:app-profile-expansion}, for $0\le z\le\ch n_\epsilon(1)$,
\[
 \frac{F(\epsilon,z)}{z^2}\ge V-\frac{V^2}{3}\Psi_{KdV}(1)>0.
\]
Thus $(\partial_\epsilon F)/F=\partial_\epsilon\log(F/z^2)$ extends
smoothly to $z=0$ with uniformly bounded derivatives. Integrating
\eqref{eq:app-profile-quotient} from $1$ to $X$ for $j=0$ and
differentiating it $j-1$ times for $j\ge1$, we obtain by
\eqref{eq:localized-solitary-wave}
\[
 \left|\partial_X^j\left(\frac{\partial_\epsilon\ch n_\epsilon}
                              {\ch n_\epsilon'}\right)\right|
 \le\begin{cases}
 C(1+X),& j=0,\\
 C_j,& j\ge1.
 \end{cases}
\]
Multiplication by $\ch n_\epsilon'$, \eqref{eq:localized-solitary-wave}
and evenness give
\[
 |\partial_X^j\partial_\epsilon\ch n_\epsilon(X)|
 \le C_j(1+|X|)e^{-C_*|X|},\qquad j\in\N.
\]
The same estimate holds for $\ch u_\epsilon$ and $\ch\phi_\epsilon$. Indeed,
\[
 \ch u_\epsilon=\frac{(V+\epsilon)\ch n_\epsilon}{1+\epsilon\ch n_\epsilon},
 \qquad
 \ch\phi_\epsilon=\frac{H_{V+\epsilon}(\epsilon\ch n_\epsilon)}{\epsilon}.
\]
Both right-hand sides are smooth functions of $(\epsilon,\ch n_\epsilon)$ that vanish at $\ch n_\epsilon=0$.

At fixed $x$,
\[
 \partial_c(n_c,u_c,\phi_c)(x)
 =\left(1+\frac X2\partial_X+\epsilon\partial_\epsilon\right)
   (\ch n_\epsilon,\ch u_\epsilon,\ch\phi_\epsilon)(X).
\]
Thus \eqref{eq:KdV-limit} and $\partial_x=\sqrt\epsilon\,\partial_X$
give, for $0<b<C_*$ and $j\in\N$,
\[
 \left|\partial_x^j\left[\partial_c(n_c,u_c,\phi_c)(x)
       -(1,V,1)\Psi_1(\sqrt\epsilon x)\right]\right|
 \le C_j\epsilon^{1+j/2}e^{-b\sqrt\epsilon|x|}.
\]
This proves \eqref{eq:profile-c-derivative-limit} and
\eqref{eq:profile-c-derivative-bound}.

Finally, the exponential bounds justify differentiation under the integral.
Changing variables and using \eqref{eq:KdV-limit}, we obtain
\[
\begin{aligned}
 \partial_c\int_\R n_cu_c\,dx
 &=\partial_\epsilon\left(\epsilon^{3/2}
     \int_\R\ch n_\epsilon\ch u_\epsilon\,dX\right)\\
 &=\frac32\epsilon^{1/2}\int_\R\ch n_\epsilon\ch u_\epsilon\,dX
   +\epsilon^{3/2}\int_\R\partial_\epsilon
                     (\ch n_\epsilon\ch u_\epsilon)\,dX\\
 &=\frac{3V}{2}\epsilon^{1/2}\int_\R\Psi_{KdV}^2\,dX
   +O(\epsilon^{3/2})>0
\end{aligned}
\]
for sufficiently small $\epsilon$, proving \eqref{eq:profile-momentum-derivative}.

\bibliographystyle{plain}
\bibliography{ref}

\end{document}